\documentclass[11pt]{article}
\usepackage[letterpaper,margin=1in]{geometry}
\usepackage[T1]{fontenc}
\usepackage[utf8]{inputenc}
\usepackage{amsmath,amssymb,amsthm}
\usepackage{newtxtext,newtxmath}
\usepackage{microtype}
\usepackage{aliascnt}
\usepackage{hyperref}
\usepackage[nameinlink,capitalize,noabbrev]{cleveref}
\hypersetup{colorlinks=true,linkcolor=black,citecolor=black,urlcolor=black,
 pdftitle={Chromatic Number of Graphs Excluding a Subdivision of a Complete Graph},pdfsubject={},pdfauthor={}}
\usepackage{mathtools,bm,enumitem} 

\newtheorem{theorem}{Theorem}[section]
\newaliascnt{lemma}{theorem}
\newtheorem{lemma}[lemma]{Lemma}
\aliascntresetthe{lemma}
\newaliascnt{corollary}{theorem}
\newtheorem{corollary}[corollary]{Corollary}
\aliascntresetthe{corollary}
\newaliascnt{proposition}{theorem}

\aliascntresetthe{proposition}
\crefname{theorem}{Theorem}{Theorems}
\crefname{lemma}{Lemma}{Lemmas}
\crefname{corollary}{Corollary}{Corollaries}
\crefname{proposition}{Proposition}{Propositions} 
\numberwithin{equation}{section}
\usepackage{tikz,tabularx}

\newcommand{\tw}{\operatorname{tw}}

\newcommand{\EE}{\mathbb{E}}
\newcommand{\PP}{\mathbb{P}}

\newcommand{\lplus}{\log_+}

\newcommand{\dist}{{{\rm dist}}}

\newcommand{\YY}{\mathcal{Y}}
\newcommand{\G}{\mathcal{G}}
\newcommand{\CC}{\mathcal{C}}
\newcommand{\LL}{\mathcal{L}}
\newcommand{\FF}{\mathcal{F}}
\newcommand{\UU}{\mathcal{U}}
\newcommand{\polylog}{{\rm polylog}}
\newcommand{\out}{{\rm out}}
\setlist[itemize]{itemsep=2pt,topsep=4pt}
\setlist[enumerate]{itemsep=2pt,topsep=4pt}

\title{Chromatic Number of Graphs Excluding a Subdivision of a Complete Graph}
\author{Chun-Hung Liu\thanks{chliu@tamu.edu. Department of Mathematics, Texas A\&M University, College Station, TX, USA. Partially supported by NSF under CAREER award DMS-2144042.}
\and 
Jason Luo\thanks{luojason@mit.edu. Massachusetts Institute of Technology, Cambridge, MA, USA.}}
\date{}

\begin{document}
\maketitle
\vspace{-1.7em}

\begin{abstract}
Haj\'{o}s in the 1940s conjectured that every graph with no subdivision of $K_t$ is properly $(t-1)$-colorable.
Erd\H{o}s and Fajtlowicz disproved this conjecture by showing that some graph with no subdivision of $K_t$ requires $\Omega(t^2/\log t)$ colors.
In this paper we prove the matching upper bound by showing that every graph with no subdivision of $K_t$ is $O(t^2/\log t)$-colorable.
It improves the $O(t^2)$ upper bound of Bollob\'{a}s and Thomason and of Koml\'{o}s and Szemer\'{e}di and confirms a conjecture of Fox, Lee and Sudakov.
\end{abstract}

\section{Introduction}\label{sec:intro}

Graph coloring is a central topic in graph theory.
In this paper, a {\it coloring} of a graph\footnote{In this paper, graphs are nonnull, finite and simple unless otherwise specified.} is a function that assigns each vertex an element, called a color.
A coloring of a graph is {\it proper} if no two adjacent vertices receive the same color.
For a positive integer $k$, a $k$-coloring is a coloring with at most $k$ colors.
For a graph $G$, the {\it chromatic number} of $G$, denoted by $\chi(G)$, is the minimum $k$ such that $G$ has a proper $k$-coloring.
Clearly, if a graph $G$ contains $K_t$ as a subgraph, then $\chi(G) \geq t$ since the $t$ pairwise adjacent vertices require different colors.
On the other hand, for $t\geq 3$, forbidding $K_t$ as a subgraph does not bound the chromatic number: for every $k$, there exists a graph that does not contain $K_3$ as a subgraph having chromatic number greater than $k$.
A line of research is to remedy this issue by asking whether every graph that does not contain $K_t$ as a ``certain structure'' has chromatic number at most $t-1$.

One of the most famous examples is Hadwiger's conjecture \cite{Had43}: for every positive integer $t$, every $K_{t}$-minor-free graph has chromatic number at most $t-1$.
We say that a graph $G$ contains another graph $H$ as a {\it minor} if $H$ is isomorphic to a graph that can be obtained from a subgraph of $G$ by contracting edges.
Wagner proved that the $t=5$ case is equivalent to the Four Color Theorem \cite{W37}.
Robertson, Seymour, and Thomas~\cite{RST93} further proved the $t=6$ case. 
However, OpenAI~\cite{OAI26a} disproved the conjecture, with counterexamples for sufficiently large $t$.
On the other hand, Norin and Steiner~\cite{NS26} and OpenAI~\cite{OAI26b} independently proved that every graph that does not contain $K_t$ as a minor has chromatic number $O(t)$, improving several earlier results~\cite{DP25,Kos82,Kos84,Lin26,LL26,NPS23,Tho84}.
Postle and Wood \cite{pw} further refined the arguments in \cite{OAI26b} to show that every $K_t$-minor-free graph has chromatic number at most $200(t-1)$.

Another famous example was due to Haj\'{o}s in terms of subdivisions.
For a graph $H$, a {\it subdivision} of $H$ is a graph that is obtained from $H$ by repeatedly subdividing an edge, where by {\it subdividing an edge} we mean that we replace this edge by a vertex adjacent to its ends.
We say that a graph $G$ {\it contains a subdivision} of a graph $H$ if some subgraph of $G$ is isomorphic to a subdivision of $H$.
The vertices of a subdivision of $H$ that are also vertices of $H$ are called the {\it branch vertices}.

Haj\'{o}s in the 1940s (see \cite{s_hajos}) conjectured that for every positive integer $t$, every graph that does not contain a subdivision of $K_t$ has chromatic number at most $t-1$. 
Haj\'{o}s' conjecture is stronger than Hadwiger's conjecture.
Dirac \cite{d_hajos} proved the cases $t \leq 4$, and K\"{u}hn and Osthus \cite{ko} proved this conjecture for graphs with girth at least 186.
On the other hand, Catlin \cite{c_hajos} disproved the cases $t \geq 7$, and Thomassen \cite{t_hajos} and Mohar \cite{m_hajos} discovered more counterexamples.
The cases $t \in \{5,6\}$ remain open and imply the Four Color Theorem.

In fact, Erd\H{o}s and Fajtlowicz \cite{ef} showed that almost all graphs are counterexamples to Haj\'{o}s' conjecture: almost every graph on $n$ vertices has chromatic number $\Omega(n/\log n)$ and contains no subdivision of $K_{\Omega(\sqrt n)}$. 
It implies that for every sufficiently large $t$, some graph with no subdivision of $K_t$ has chromatic number $\Omega(\frac{t^2}{\log t})$.

The main result of this paper is an upper bound for the chromatic number of graphs with no subdivision of $K_t$ matching the aforementioned lower bound of Erd\H{o}s and Fajtlowicz \cite{ef} and improving the only known earlier upper bound $O(t^2)$ independently proved by Bollob\'{a}s and Thomason \cite{bt} and Koml\'{o}s and Szemer\'{e}di \cite{ks}.

\begin{theorem} \label{thm:main}
There exists an absolute constant $C>1$ such that for every integer $t \geq 2$, every graph that does not contain a subdivision of $K_t$ has chromatic number at most $C\frac{t^2}{\log t}$.
\end{theorem}

\cref{thm:main} confirms the following conjecture of Fox, Lee and Sudakov \cite[Conjecture 5.1]{fls}. 

\begin{corollary}\label{cor:chrom}
There is an absolute constant $c>0$ such that every graph of chromatic number $k \geq 2$ contains a subdivision of $K_t$ for some $t \geq c \sqrt{k\log k}$.
\end{corollary}

\begin{proof}
Let $G$ be a graph with $\chi(G)=k$.
Let $t$ be the smallest integer such that $G$ does not contain a subdivision of $K_t$.
So $k=O(t^2/\log t)$ by Theorem~\ref{thm:main}. 
Inverting this bound gives $t=\Omega(\sqrt{k\log k})$ for large $k$.
By the choice of $t$, $G$ contains a subdivision of $K_{t-1}$, and the result follows after adjusting the constant $c$ for the finitely many remaining values of $k$. 
\end{proof}

We remark that, even though there exists an almost quadratic lower bound for the chromatic number of graphs with no subdivision of $K_t$, the first author and Wood \cite{lw_hajos} proved a linear upper bound for clustered coloring: for every integer $t \geq 3$, there exists $N$ such that every graph that does not contain a subdivision of $K_t$ has a $(4t-9)$-coloring with clustering at most $N$.
Here, the {\it clustering} of a coloring is the maximum number of vertices of a monochromatic component; note that a coloring is proper if and only if it has clustering 1.
The machinery developed for clustered coloring is important in our proof of \cref{thm:main}.

We sketch the proof of \cref{thm:main} in \cref{sec:outline}.

\section{Outline of the proof} \label{sec:outline}

Our proof of \cref{thm:main} follows the same high level strategy used in the recent proofs of the linear upper bound for Hadwiger's conjecture: We first reduce the problem to small graphs and then color small graphs.
But how the strategy is implemented is significantly different from those proofs, and new machinery is developed in this paper. 

We explain how to reduce the problem to small graphs in \cref{subsec:outline_reduction} and how to color small graphs in \cref{subsec:outline_color_small}.

\subsection{Notation}

Before we start the proof sketch, we introduce the notations that are used in this paper.
Let $G$ be a graph.
Let $S \subseteq V(G)$.
Then we define $G[S]$ to be the subgraph of $G$ induced by $S$.
We define $N_G(S) = \{v \in V(G)-S: vw \in E(G)$ for some $w \in S\}$ and define $N_G[S]=N_G(S) \cup S$.
For every $v \in V(G)$, we define $N_G(v)=N_G(\{v\})$ and $N_G[v]=N_G[\{v\}]$.
For every $k \geq 0$, we define $N_G^{\geq k}(S)$ to be the set of vertices in $V(G)-S$ adjacent in $G$ to at least $k$ vertices in $S$.
Note that $N_G(S)=N_G^{\geq 1}(S)$.
For any vertices $u,v$ of $G$, we define the {\it distance} between them, denoted by $\dist_G(u,v)$, to be the length of a shortest path in $G$ between $u$ and $v$.
The {\it degree} of a vertex $v$ in $G$, denoted by $\deg_G(v)$ or simply $\deg(v)$, is the number of edges of $G$ incident with $v$.
Define $\Delta(G) = \max_{v \in V(G)}\deg_G(v)$.

For every real number $x\geq 0$, let $[x]=\{j\in\mathbb{Z}:1\leq j\leq x\}$. For any set $W$ and positive integer $k$, we define $\binom{W}{k}$ to be the collection of all subsets of $W$ of size $k$.

A {\it rooted tree} is a directed graph whose underlying graph is a tree, and all except one node, called the {\it root}, have in-degree 1.
Let $T$ be a rooted tree, and let $t \in V(T)$.
A node $t'$ of $T$ is an {\it ancestor} of $t$ if $t' \neq t$ and there exists a directed path in $T$ from $t'$ to $t$; $t'$ is a {\it descendant} of $t$ if $t' \neq t$ and there exists a directed path in $T$ from $t$ to $t'$.
Every neighbor of $t$ that is an ancestor or a descendant of $t$ is called the {\it parent} and {\it child} of $t$, respectively.

A {\it stable set} in a graph $G$ is a set of pairwise non-adjacent vertices in $G$.
We denote the largest size of a stable set in $G$ by $\alpha(G)$.

For a graph $G$, the {\it complement} of $G$, denoted by $\overline{G}$, is the graph that has the same vertex-set as $G$, and two distinct vertices are adjacent in $\overline{G}$ if and only if they are non-adjacent in $G$.

For a graph class $\G$, the {\it chromatic number} of $\G$ is defined to be $\sup_{G \in \G}\chi(G)$.
For a positive integer $t$ and real number $n\geq 0$, we define $\G_{t, \leq n}$ to be the set of all graphs on at most $n$ vertices with no subdivision of $K_t$.

Logarithms in this paper are of base $e$, unless otherwise specified.
For every $x>0$, $\lplus x$ is defined to be $\max\{\log x,0\}$, and $\lplus 0=0$.

\subsection{Outline for reducing to small graphs} \label{subsec:outline_reduction}

Our method for coloring small graphs, described in \cref{subsec:outline_color_small} below, applies to graphs with no subdivision of $K_t$ on $O(t^2 \cdot \log^\epsilon t)$ vertices for small $\epsilon$.
In this subsection we describe how to reduce \cref{thm:main} (i.e.\ the problem for coloring graphs with no subdivision of $K_t$) to the problem for coloring graphs with no subdivision of $K_t$ on $O(t^2 \cdot \log^\epsilon t)$ vertices.

A naive approach is to find an $O(1)$-coloring of a graph with no subdivision of $K_t$ with clustering $O(t^2\log^\epsilon t)$.
But it is known to be impossible due to the well-known standard example (see \cite{w_survey}).
Our starting point for the proof is quasi-tree-partition, which was introduced by the first author and Wood in \cite{lw_quasi} by extracting ideas and tools from their earlier work on clustered coloring of graphs with forbidden subgraphs \cite{lw_minor,lw_ltw,lw_hajos}.

Intuitively, a quasi-tree-partition of a graph $G$ consists of a rooted tree $T$ and a partition of $V(G)$ indexed by $V(T)$ such that the edges not contained in a part or a union of parts of adjacent nodes are restricted in a certain way.
Quasi-tree-partition is a relaxation of a classical notion called tree-partition where no exceptional edges mentioned above are allowed.

Formally, for a nonnegative integer $k$, a \emph{$k$-quasi-tree-partition} of a graph $G$ is a pair $(T,(X_t: t\in V(T)))$ where:
\begin{itemize}
    \item $T$ is a rooted tree,
    \item $(X_t: t\in V(T))$ is a partition of $V(G)$ into (possibly empty) sets, 
    \item for every $v \in V(G)$, there exists a set $E_v$ of edges of $G$ incident with $v$ with $|E_v| \leq k$ such that for every $vw \in E_v$, $w \in X_b$ for some $b \in V(T)$ with $\dist_T(r,b)<\dist_T(r,t)$, where $r$ is the root of $T$ and $t$ is the node of $T$ with $v \in X_t$, and
    \item $w \in \bigcup_{t' \in N_T[t]}X_{t'}$ for any $t \in V(T)$, $v\in X_t$ and $vw \in E(G)-\bigcup_{x \in V(G)}E_x$; 
\end{itemize}
This quasi-tree-partition is \emph{clean} if for any $v \in V(G)$ and $vw\in E_v$, if $v\in X_x$ and $w\in X_y$ then $y$ is a non-parent ancestor of $x$ in $T$.
For every $t \in V(T)$, the set $X_t$ is called the {\it bag} at $t$.
The \emph{width} of $(T,(X_t: t\in V(T)))$ is $\max\{|X_t|: t\in V(T)\}$. 
Note that the classical tree-partitions are exactly $0$-quasi-tree-partitions.

Quasi-tree-partition gives a simple framework for coloring graphs while avoiding forbidden colors.
For any real number $c>0$ and integer $k \geq 0$, we say that a graph $G$ is {\it $(c,-k)$-colorable} if for every collection $\{F_v: v \in V(G)\}$ of sets with $|F_v| \leq k$ for every $v \in V(G)$, there exists a proper coloring $\phi: V(G) \rightarrow [c]$ of $G$ such that $\phi(v) \in [c]-F_v$ for every $v \in V(G)$.

\begin{lemma} \label{easy_col_qt}
Let $k,k' \geq 0$ be integers and let $c>0$ be a real number.
Let $(T,(X_t: t \in V(T)))$ be a $k$-quasi-tree-partition of a graph $G$.
If $G[X_t]$ is $(c,-k-k')$-colorable for every $t \in V(T)$, then $G$ is $(2c,-k')$-colorable and hence $\chi(G) \leq 2c$.
\end{lemma}

\begin{proof}
For every $v \in V(G)$, let $F(v)$ be a subset of size at most $k'$.
Fix a breadth-first-search ordering of $V(T)$, where the root $r$ of $T$ is the first node.
We color the vertices of $G$ bag-by-bag according to this ordering of $V(T)$.
And for every $t \in V(T)$, we color the vertices in $X_t$ by using a color in $[c]$ if $\dist_T(t,r)$ is even, and by using a color in $[2c]-[c]$ if $\dist_T(t,r)$ is odd.
In particular, for every $t \in V(T)$, the set of colors used in $X_t$ is disjoint from the set of colors used in $X_{t'}$ for every $tt' \in E(T)$.
When we color vertices in $X_t$, the $k$-quasi-tree-partition property ensures that every vertex in $X_t$ has at most $k$ colored neighbors outside of $X_p$, where $p$ is the parent of $t$ in $T$ (if it exists). Since $G[X_t]$ is $(c,-k-k')$-colorable and each $F(v)$ has size at most $k'$, we can extend the current proper coloring to include $X_t$ so that no vertex $v$ in $X_t$ uses a color in $F(v)$.
This produces a proper coloring of $G$ with at most $2c$ colors such that no vertex $v \in V(G)$ uses a color in $F(v)$.
In particular, it implies $\chi(G) \leq 2c$.
\end{proof}

Note that \cref{easy_col_qt} requires $G[X_t]$ to be $(c,-k)$-colorable, which is stronger than requiring $\chi(G[X_t]) \leq c$.
But in our applications, $G[X_t]$ will have extra properties so that proper colorability can be transformed into $(c,-k)$-colorability without using too many additional colors.
(See \cref{sec:forbid_color} for details.)
For example, if $H$ is a graph of maximum degree $\Delta$, then the greedy coloring shows that $H$ is properly $(\Delta+1)$-colorable and is $(\Delta+k+1,-k)$-colorable.

Indeed, the first step in our process for reducing the coloring problem to small graphs is the following lemma (proved in \cref{sec:reduce_to_bdd_max_degree}) that reduces to graphs of maximum degree polynomial in $t$.

\begin{lemma} \label{lem:reduce_to_bdd_max_degree_outline}
There exists an absolute constant $C$ such that for every positive integer $t$, every graph $G$ that does not contain a subdivision of $K_t$ has a $(t-1)$-quasi-tree-partition $(T,(X_z: z \in V(T)))$ such that $G[X_z]$ has maximum degree at most $Ct^4$ for every $z \in V(T)$.
\end{lemma}

The next ingredient of our proof is a structure theorem for excluding a subdivision of $K_t$ in terms of quasi-tree-partitions.
Such theorems in terms of tree-decompositions or tangles are known in the literature \cite{ew,d,gm,lt}.
All of them roughly state that we can decompose the graph into graphs that are either of ``nearly bounded maximum degree'' or in a minor-closed family, but the quantitative bounds in those results are not good enough for our applications to proving \cref{thm:main}.
We prove the following analogous result for quasi-tree-partitions in \cref{sec:str_exclu_subdiv_qtp}; it fits our use of quasi-tree-partitions and has bounds strong enough to prove \cref{thm:main}.

\begin{theorem} \label{stru_qtp_outline}
There exists an absolute constant $C>0$ such that for any positive integer $t$ and graph $G$ that does not contain a subdivision of $K_t$, there exists a clean $(t-1)$-quasi-tree-partition $(T,(X_z: z \in V(T)))$ of $G$ such that for every $z \in V(T)$, there exists $W_z \subseteq X_z$ with $|W_z| \leq Ct^6$ such that for every component $C$ of $G[X_z]-W_z$, 
    \begin{enumerate}
        \item there exists $S_C \subseteq V(C)$ with $|S_C| \leq (t-1)^2$ such that $C-S_C$ has maximum degree at most $t-2$, or 
        \item $C$ does not contain $K_{\lfloor \frac{3}{2}t(t-1) \rfloor}$ as a minor.
    \end{enumerate}
\end{theorem}

Combining \cref{easy_col_qt} and \cref{lem:reduce_to_bdd_max_degree_outline} allows us to focus on graphs of maximum degree $O(t^4)$.
Further, combining \cref{lem:reduce_to_bdd_max_degree_outline} and \cref{stru_qtp_outline} allows us to focus on graphs whose maximum degree is $O(t)$ after deleting a small set of vertices from each component and on graphs with maximum degree $O(t^4)$ and with no $K_{O(t^2)}$-minor.
In \cref{sec:reduce_to_poly_size}, we show how to use known results about clustered coloring for those graphs and the machinery that transforms proper colorability to colorability with forbidden colors in \cref{sec:forbid_color} to prove the following lemma that reduces the coloring problem for \cref{thm:main} to graphs with polynomial size.

\begin{lemma} \label{reduce_to_poly_size_overview}
There exist integers $C \geq 100$ and $t_0 \geq 6$ such that for any integer $t \geq t_0$, if $G$ is a graph not containing a subdivision of $K_t$, then $\chi(G) \leq C \cdot (\chi(\G_{t, \leq t^{C}})+\frac{t^2}{\log t})$.
\end{lemma}

Note that every minimum counterexample to \cref{thm:main} has minimum degree $\Omega(t^2/\log t)$.
So \cref{reduce_to_poly_size} allows us to focus on dense graphs in the sense that the minimum degree of those graphs is polynomial in their number of vertices.

By a result of Im, Kim, Kim and Liu \cite{ikkl}, we can find a small but dense subgraph in a dense graph with no subdivision of $K_t$.
As each dense graph contains a ``highly linked'' subgraph (\cref{tw_linked}), we can repeatedly peel off small but highly linked subgraphs until the graph is sparse.
It gives us a partition of a graph with no subdivision of $K_t$ into a sparse graph and a number of small but dense graphs (\cref{partition_sparser_linked_outline}, which will be proved in \cref{sec:partition_sparser_small_linked}).

Formally, for a positive integer $k$, we say that a graph $G$ is {\it $k$-linked} if $|V(G)| \geq 2k$ and for any sequence $(s_1,s_2,...,s_k,t_1,t_2,...,t_k)$ of $2k$ distinct vertices of $G$, there exist $k$ disjoint paths $P_1,P_2,...,P_k$ in $G$ such that $P_i$ is between $s_i$ and $t_i$ for every $i \in [k]$.
The following result is folklore.

\begin{lemma} \label{tw_linked}
For every positive integer $k$, every graph with average degree at least $40k$ contains a $k$-linked subgraph.
\end{lemma}

\begin{proof}
Thomas and Wollan \cite[Corollary 1.3]{tw} proved that every $10k$-connected graph is $k$-linked.
A classical theorem of Mader \cite{m} implies that every graph with average degree at least $4k$ contains a $k$-connected subgraph.
Hence the lemma holds.
\end{proof}

For a graph $G$, the {\it average degree} of $G$ is $2|E(G)|/|V(G)|$, and the {\it maximum average degree} of $G$ is the maximum of the average degree of the subgraphs of $G$.

\begin{lemma}\label{partition_sparser_linked_outline}
There exist absolute constants $C\geq 2$ and $t_0 \geq 3$ such that for any integer $t \geq t_0$ and real number $d>t\log^{61}t$, if $G$ is a graph that does not contain a subdivision of $K_t$, then $V(G)$ is a union of $N+1$ pairwise disjoint sets $V_0,V_1,...,V_N$ for some integer $N$ with $0 \leq N \leq \frac{|V(G)|}{2b}$, where $b=\lfloor \frac{d}{4000}\rfloor$, such that
    \begin{enumerate}
        \item $G[V_0]$ has maximum average degree less than $d$, and
        \item for every $i \in [N]$, $G[V_i]$ is $b$-linked and $2b \leq |V_i| \leq Ct^2(1+\lplus(t^2/d))^{22}$.
    \end{enumerate}
\end{lemma}

Note that every graph with maximum average degree less than $d$ is properly $\lceil d\rceil$-colorable.
So by taking $d=t^2/\log t$ in \cref{partition_sparser_linked_outline}, we can focus on graphs $G$ that can be partitioned into highly linked induced subgraphs.
Intuitively, if we construct an auxiliary multigraph $H$ obtained from $G$ by first restricting the edges between different parts to a matching and then identifying each of those highly linked induced subgraphs into a single vertex, and if $H$ contains $t$ vertices and a path between each pair of those $t$ vertices, such that those paths are edge-disjoint, and no vertex is contained in too many of those paths, then we can construct a subdivision of $K_t$ in $G$ using those paths and the linkedness of each subgraph.
As $G$ does not contain a subdivision of $K_t$, this intuition allows us to show that, after coloring the sparse part with $O(t^2/\log t)$ colors, we can 3-color all but at most $t^{-c}|V(G)|$ of the remaining vertices, with clustering at most $t^{2.1}$, for some absolute constant $c>0$.
Recall that we now focus on graphs on $t^{O(1)}$ vertices by \cref{reduce_to_poly_size_overview}. 
By repeating this argument $O(1)$ times, we further reduce \cref{thm:main} to graphs on at most $t^{2.1}$ vertices in \cref{sec:reduce_to_small_poly}. 

So now we can focus on graphs on at most $t^{2.1}$ vertices.
In this regime, the number $N$ of the parts in the partition in \cref{partition_sparser_linked_outline} is $O(t^{0.1}\log t)$ when taking $d=t^2/\log t$.
In \cref{sec:bounding_tw}, we show that if $G-V_0$ has tree-width larger than $\Omega(t^2 \polylog (t))$, then there exist concurrent flows between pairs of vertices in a large well-linked set contained in a union of $O(t^{0.1}\log t)$ disjoint highly linked subgraphs, and we can construct a subdivision of $K_t$ to lead to a contradiction.
This allows us to use machinery developed for proving \cref{stru_qtp_outline} to obtain a quasi-tree-partition of $G-V_0$ in which deleting $O(t^2 \polylog (t))$ vertices from each bag leaves components on $O(t^2 \polylog (t))$ vertices. Using the coloring lemmas in \cref{sec:forbid_color} and then \cref{easy_col_qt}, we reduce \cref{thm:main} to graphs on $O(t^2 \polylog (t))$ vertices in \cref{sec:reduce_to_polylog}.

In \cref{sec:reduce_to_very_small}, we further reduce \cref{thm:main} from graphs on $O(t^2 \polylog (t))$ vertices to graphs on $O(t^2 \log^\epsilon t)$ vertices for any $\epsilon>0$.
Again using \cref{partition_sparser_linked_outline}, we can partition the graph $G$ on $O(t^2 \polylog (t))$ vertices into a graph $G[V_0]$ of maximum average degree at most $d$ and a graph $G-V_0$ of small tree-width $w$.
Then we repeatedly use the bags of a tree-decomposition of width $w$ of $G-V_0$ to find separators of size $kw$, where $k \leq (t^2\log^\epsilon t)/w$, to reduce the size of the components of the remaining graph until every component of the remaining graph has at most $t^2\log^{\epsilon}t$ vertices.
Hence the price to pay for coloring $G-V_0$ in this reduction is the number of rounds for finding separators times the number of colors for coloring graphs on $kw \leq t^2\log^\epsilon t$ vertices.
In order for this strategy to use $O(t^2/\log t)$ colors when the small graphs can be colored with that many colors, we should choose $d=t^2/(\log\log t)^2$.
The remaining task is to color $G[V_0]$, which is a graph on $O(t^2 \polylog (t))$ vertices with maximum average degree at most $t^2/(\log\log t)^2$.
Such a graph can be colored by using $O(t^2/\log t)$ colors by repeatedly coloring large stable sets, where the existence of such stable sets was proved by Fox, Lee and Sudakov \cite{fls}.
This finishes the outline of the proof of the following lemma, which is the last step for reducing \cref{thm:main} to small graphs.

\begin{lemma} \label{reduction_final_outline}
For every $\epsilon>0$, there exist real numbers $C \geq 2$ and $t_0 \geq 3$ such that for every integer $t \geq t_0$, if $G$ is a graph that does not contain a subdivision of $K_t$, then $\chi(G) \leq C \cdot (\chi(\G_{t, \leq t^2\log^\epsilon t})+\frac{t^2}{\log t})$.
\end{lemma}

\subsection{Outline for coloring small graphs} \label{subsec:outline_color_small}

Now we outline how to color small graphs to finish the proof of \cref{thm:main}.

We can focus on graphs on at most $t^2\log^{1/200}t$ vertices due to \cref{reduction_final_outline}.
In this regime, we can further refine the partition given in \cref{partition_sparser_linked_outline}.
Assume that $L$ is a subset of $V(G)$ inducing a $b$-linked subgraph with $b\geq t+1$.
Then for any set $S$ of $t$ vertices in $L$, $G[S]$ must have sufficiently many pairs of non-adjacent vertices, for otherwise the $b$-linkedness can create a subdivision of $K_t$; moreover, there exists no injection that maps pairs $\{x,y\}$ of non-adjacent vertices in $S$ to common neighbors of $x$ and $y$ outside $L$, for otherwise we again obtain a subdivision of $K_t$.
It follows that $L$ contains many pairs of non-adjacent vertices, and for every such set $S$, there are many non-adjacent pairs in $S$ whose common neighbors outside $L$ are all contained in a fairly small subset of $V(G)-L$.
These properties allow us to show that for every sufficiently large subset $S$ of $L$, there exist a small subset $Y$ of $V(G)-L$ and a large subset $S'$ of $S$ such that every vertex in $S'$ is adjacent to only few vertices in $V(G)-(L \cup Y)$.
By repeatedly applying this result, we can partition all but a small exceptional set of each part $V_i$ in \cref{partition_sparser_linked_outline}, for $i\geq1$, into sets $C$. For each $C$, we find a set $Y_C$, and we group the sets $C$ according to how large $Y_C$ is allowed to be. Each vertex of $C$ has few neighbors outside $V_i\cup Y_C$, where $V_i$ contains $C$, and every sufficiently large subset of $C$ contains a large stable set.
See \cref{refined_partition} for a precise statement, and we will prove it in \cref{sec:refining_partition}.

We color the groups with disjoint sets of colors, treating the sparse part and the exceptional vertices separately.
Inside each group, we partition the parts further and set aside a small exceptional set. Parts with many edges between them use disjoint sets of colors.
The properties of the partition let us bound the total number of vertices in a part $C$ and in all parts that have many edges to $C$. This limits how many colors a part must avoid, while large stable sets let us color many of its vertices at once.
These properties give the following result, proved in \cref{sec:color_small_graphs}.

\begin{lemma} \label{color_very_small_graphs_outline}
There exist absolute constants $C \geq 1$ and $t_0 \geq 3$ such that for every integer $t \geq t_0$, if $G$ is a graph on at most $t^2\log^{1/200}t$ vertices not containing a subdivision of $K_t$, then $\chi(G) \leq Ct^2/\log t$.
\end{lemma}

\cref{color_very_small_graphs_outline} implies $\chi(\G_{t, \leq t^2\log^{1/200}t}) = O(t^2/\log t)$.
This together with \cref{reduction_final_outline} immediately implies \cref{thm:main}.

\section{Reducing graphs to have maximum degree polynomial in $t$} \label{sec:reduce_to_bdd_max_degree}

Recall that $N_G^{\ge k}(X)$ denotes the set of vertices not in $X$ adjacent in $G$ to at least $k$ vertices in $X$.
We will use the following lemma, which is qualitatively weaker than but quantitatively better than a result in \cite{lw_ltw} that was implicitly improved in \cite{oow}, with a very similar proof.
We use a maximal matching as the first author and Wood do in the proof of \cite[Lemma~11]{lw_quasi}. 
An earlier form of the argument appears in \cite[(2.2)]{ekkos} and in the proof of \cite[Lemma~2.2]{oow}.

\begin{lemma} \label{lem:size_large_neighbors}
There exists an absolute constant $C>0$ such that the following holds.
Let $t$ be a positive integer. 
Let $G$ be a graph that does not contain a subdivision of $K_t$.
Then for every $X\subseteq V(G)$, $|N_G^{\geq t}(X)| \leq \min\{Ct^2|X|,\binom{|X|}2\}$.
\end{lemma}

\begin{proof}
By \cite{bt,ks}, there exists an absolute constant $C>0$ such that every graph with average degree at least $2Ct^2$ contains a subdivision of $K_t$.

Let $G$ be a graph that does not contain a subdivision of $K_t$, and let $X \subseteq V(G)$.
Let $H_0$ be the bipartite graph with a bipartition $\{N_G^{\geq t}(X), \binom{X}{2}\}$ such that for any $v\in N_G^{\geq t}(X)$ and $\{x,y\}\in\binom{X}{2}$, $v$ is adjacent in $H_0$ to $\{x,y\}$ if and only if $v$ is adjacent in $G$ to both $x$ and $y$.
Let $M$ be a maximal matching in $H_0$.

Let $H$ be the graph with $V(H)=X$ such that for any $u,v \in V(H)=X$, we have that $uv \in E(H)$ if and only if $\{u,v\}$ is incident with an edge in $M$.
Note that subdividing every edge of $H$ exactly once leads to a graph that is isomorphic to a subgraph of $G$.
So $H$ does not contain a subdivision of $K_t$.
Hence $|M| = |E(H)| \leq Ct^2|V(H)| = Ct^2|X|$.
Moreover, $|M| = |E(H)| \leq \binom{|V(H)|}{2} = \binom{|X|}{2}$.

If some vertex $v \in N_G^{\geq t}(X)$ is not incident with an edge in $M$, then $N_G(v) \cap X$ forms a clique in $H$ by the maximality of $M$, so $H$ contains a clique of size $|N_G(v) \cap X| \geq t$, contradicting that $H$ does not contain a subdivision of $K_t$.
Hence $|N_G^{\geq t}(X)| \leq |M| \leq \min\{Ct^2|X|,\binom{|X|}{2}\}$.
\end{proof}

\begin{lemma} \label{reduce_to_bdd_max_deg} 
There exists an absolute constant $C>0$ such that for any positive integer $t$ and graph $G$ that does not contain a subdivision of $K_t$, there exists a clean $(t-1)$-quasi-tree-partition $(T,(X_z: z \in V(T)))$ of $G$ such that $T$ is a directed path, and $G[X_z]$ has maximum degree at most $Ct^4$ for every $z \in V(T)$.
\end{lemma}

\begin{proof}
Let $C_1>0$ be a constant mentioned in \cref{lem:size_large_neighbors}, and let $C_2>0$ be a constant such that every graph with average degree at least $C_2t^2$ contains a subdivision of $K_t$.
Define $C=8C_2(C_1+1)$.

Let $t$ be a positive integer, and let $G$ be a graph that does not contain a subdivision of $K_t$.
Let $\eta = C_1t^2+1$, and let $\Delta_0=Ct^4$.
For every $W \subseteq V(G)$, let $B(W)=\{v \in W: \deg_{G[W]}(v) >\Delta_0\}$; since $G[W]$ does not contain a subdivision of $K_t$, we know $|B(W)| \leq \frac{2|E(G[W])|}{\Delta_0} \leq \frac{2C_2t^2|W|}{\Delta_0} \leq \frac{|W|}{4\eta}$.
Moreover, by \cref{lem:size_large_neighbors}, $|N_G^{\geq t}(W)| \leq C_1t^2|W|$ for every $W \subseteq V(G)$.

Let $Y_0^{(0)}=V(G)$, and let $Y^{(0)}_i=\emptyset$ for every positive integer $i$.
For every nonnegative integer $j$, let $Y^{(j+1)}_0=V(G)$, and let $Y^{(j+1)}_i = B(Y^{(j)}_{i-1}) \cup Y^{(j)}_{i+1} \cup N_G^{\geq t}(Y^{(j)}_{i+1})$ for every $i \geq 1$.

\medskip

\noindent{\bf Claim 1:} For every $j \geq 0$, $Y^{(j)}_0 \supseteq Y^{(j)}_1 \supseteq Y^{(j)}_2 \supseteq \cdots$.

\noindent{\bf Proof of Claim 1:}
We shall prove this claim by induction on $j$.
The case $j=0$ is obvious.
Assume that $Y^{(j)}_0 \supseteq Y^{(j)}_1 \supseteq Y^{(j)}_2 \supseteq \cdots $.
Clearly, $Y^{(j+1)}_0=V(G) \supseteq Y^{(j+1)}_1$. 
For every $i \geq 1$, the inductive hypothesis, the monotonicity of $B$, and the monotonicity of $W\cup N_G^{\geq t}(W)$ imply $Y^{(j+1)}_i\supseteq Y^{(j+1)}_{i+1}$.
$\Box$

\medskip

\noindent{\bf Claim 2:} $Y^{(j+1)}_{i} \supseteq Y^{(j)}_i$ for any $j \geq 0$ and $i \geq 0$.

\noindent{\bf Proof of Claim 2:}
We shall prove this claim by induction on $j$.
Note that $Y^{(1)}_{0} =V(G)= Y^{(0)}_0$ and $Y^{(1)}_{i} \supseteq \emptyset = Y^{(0)}_i$ for every $i \geq 1$.
So the case $j=0$ holds.
Fix $j \geq 1$.
Assume that $Y^{(j)}_{i} \supseteq Y^{(j-1)}_i$ for every $i \geq 0$.
Clearly, $Y^{(j+1)}_0=V(G) \supseteq Y^{(j)}_0$. 
For every $i \geq 1$, we know $Y^{(j+1)}_i = B(Y^{(j)}_{i-1}) \cup Y^{(j)}_{i+1} \cup N_G^{\geq t}(Y^{(j)}_{i+1}) \supseteq B(Y^{(j-1)}_{i-1}) \cup Y^{(j-1)}_{i+1} \cup N_G^{\geq t}(Y^{(j-1)}_{i+1}) = Y^{(j)}_{i}$ by the inductive hypothesis and the monotonicity of $B$ and of $W\cup N_G^{\geq t}(W)$.
$\Box$

\medskip

\noindent{\bf Claim 3:} $|Y^{(j)}_i| \leq (2\eta)^{-i}|V(G)|$ for any $j \geq 0$ and $i \geq 0$. 

\noindent{\bf Proof of Claim 3:}
We shall prove this claim by induction on $j$.
The case $j=0$ is obvious.
Fix $j \geq 0$ and assume that $|Y^{(j)}_i| \leq (2\eta)^{-i}|V(G)|$ for every $i \geq 0$.

Note that $|Y^{(j+1)}_0| = |V(G)| \leq (2\eta)^{0}|V(G)|$.
Let $i \geq 1$.
Then the inductive hypothesis implies
    \begin{align*}
        |Y^{(j+1)}_i| \leq & |B(Y^{(j)}_{i-1})| + |Y^{(j)}_{i+1}| + |N_G^{\geq t}(Y^{(j)}_{i+1})| \\
        \leq & \frac{|Y^{(j)}_{i-1}|}{4\eta} + |Y^{(j)}_{i+1}| + C_1t^2|Y^{(j)}_{i+1}| \\
        \leq & \frac{(2\eta)^{-i+1}|V(G)|}{4\eta} + (C_1t^2+1)(2\eta)^{-i-1}|V(G)| \\
        = & \frac{(2\eta)^{-i}|V(G)|}{2} + \eta(2\eta)^{-i-1}|V(G)| = (2\eta)^{-i}|V(G)|.
    \end{align*}
$\Box$

\medskip

By Claim 3, there exists $i^*$ such that $Y^{(j)}_{i}=\emptyset$ for every $j \geq 0$ and $i \geq i^*$.
By Claim 2, there exists $j^* \geq 0$ such that $Y^{(j^*+1)}_i=Y^{(j^*)}_i$ for every $i \geq 0$.

Let $P$ be a directed path with $V(P)=\{0,1,...,i^*\}$ such that there exists an arc from $i+1$ to $i$ for every $0 \leq i < i^*$.
So $P$ is a rooted tree with root $i^*$.
For every $i \in V(P)$, let $X_i = Y^{(j^*)}_{i}-Y^{(j^*)}_{i+1}$.
By Claim 1, $(X_i: i \in V(P))$ is a partition of $V(G)$.

By the definition of $j^*$, for every $i \geq 0$, $B(Y^{(j^*+1)}_{i}) = B(Y^{(j^*)}_{i}) \subseteq Y^{(j^*+1)}_{i+1}$, so $G[X_i] = G[Y^{(j^*+1)}_{i} - Y^{(j^*+1)}_{i+1}]$ has maximum degree at most $\Delta_0$.
And for every $i \geq 0$, if there exists $v \in (Y^{(j^*)}_i-Y^{(j^*)}_{i+1}) \cap N_G^{\geq t}(Y^{(j^*)}_{i+2})$, then the definition of $Y^{(j^*+1)}_{i+1}$ implies $v \in Y^{(j^*+1)}_{i+1}=Y^{(j^*)}_{i+1}$, a contradiction; so $(Y^{(j^*)}_i-Y^{(j^*)}_{i+1}) \cap N_G^{\geq t}(Y^{(j^*)}_{i+2})=\emptyset$.
Hence $X_i \cap N_G^{\geq t}(\bigcup_{\beta=i+2}^{i^*}X_\beta) = \emptyset$.
Therefore, $(P,(X_i: i \in V(P)))$ is a $(t-1)$-quasi-tree-partition of $G$.
Since $P$ is a directed path, $(P,(X_i: i \in V(P)))$ is clean.
\end{proof}

Note that \cref{lem:reduce_to_bdd_max_degree_outline} follows from \cref{reduce_to_bdd_max_deg}.

\section{A quasi-tree-partition structural theorem for excluding a subdivision} \label{sec:str_exclu_subdiv_qtp}

We prove \cref{stru_qtp_outline} in this section.

A {\it tree-decomposition} of a graph $G$ is a pair $(T,(X_t: t \in V(T)))$ such that 
    \begin{itemize}
        \item $T$ is a tree, $X_t$ is a subset of $V(G)$ for every $t \in V(T)$, 
        \item for every $uv \in E(G)$, there exists $t \in V(T)$ with $\{u,v\} \subseteq X_t$, and
        \item for every $v \in V(G)$, the set $\{t \in V(T): v \in X_t\}$ is a non-empty subset of $V(T)$ that induces a subtree of $T$.
    \end{itemize}
The set $X_t$ is called the {\it bag} at $t$.
The {\it adhesion} of a tree-decomposition $(T,(X_t: t \in V(T)))$ is $\sup_{tt' \in E(T)}|X_t \cap X_{t'}|$.
The {\it width} of a tree-decomposition $(T,(X_t: t \in V(T)))$ is $\max_{t \in V(T)}|X_t|-1$.
The {\it tree-width} of $G$, denoted by $\tw(G)$, is the minimum width of a tree-decomposition.

The first goal is to prove a structure theorem for excluding a subdivision in terms of tree-decompositions.
Such theorems are known in the literature, such as the ones in \cite{ew,d,gm,lt}, but their quantitative bounds are not good enough for our applications here.
We will prove a qualitatively weaker structure theorem (\cref{stru_td}) whose quantitative bounds are good enough in this paper.

A tree-decomposition $(T,(X_t: t \in V(T)))$ is {\it lean} if for any (not necessarily distinct) $t_1,t_2 \in V(T)$, $Z_1 \subseteq X_{t_1}$ and $Z_2 \subseteq X_{t_2}$ with $|Z_1|=|Z_2|$, either there exist $|Z_1|=|Z_2|$ disjoint paths in $G$ from $Z_1$ to $Z_2$, or there exists an edge $tt'$ of $T$ contained in the path in $T$ between $t_1$ and $t_2$ with $|X_t \cap X_{t'}|<|Z_1|$.
Similarly, for a positive integer $k$, a tree-decomposition $(T,(X_t: t \in V(T)))$ is {\it $k$-lean} if it has adhesion at most $k$, and for any (not necessarily distinct) $t_1,t_2 \in V(T)$, $Z_1 \subseteq X_{t_1}$ and $Z_2 \subseteq X_{t_2}$ with $|Z_1|=|Z_2| \leq k+1$, either there exist $|Z_1|=|Z_2|$ disjoint paths in $G$ from $Z_1$ to $Z_2$, or there exists an edge $tt'$ of $T$ contained in the path in $T$ between $t_1$ and $t_2$ with $|X_t \cap X_{t'}|<|Z_1|$.

Thomas \cite{t} proved the following result on the existence of a lean tree-decomposition.

\begin{theorem}[{{\cite[Theorem 5]{t}}}] \label{lean}
Every graph has a lean tree-decomposition of width equal to its tree-width.
\end{theorem}

Bellenbaum and Diestel \cite{bd} gave a short proof of \cref{lean}.
Carmesin, Diestel, Hamann and Hundertmark \cite{cdhh} further observed that the proof of Bellenbaum and Diestel \cite{bd} can be slightly revised to prove the existence of a $k$-lean tree-decomposition.

\begin{theorem}[{{\cite[Theorem 2.3]{cdhh}}}] \label{k_lean}
For every positive integer $k$, every graph has a $k$-lean tree-decomposition.
\end{theorem}

Let $G$ be a graph.
A {\it separation} of $G$ is an ordered pair $(A,B)$ of subsets of $V(G)$ such that $A \cup B=V(G)$ and there exists no edge of $G$ between $A-B$ and $B-A$; the {\it order} of $(A,B)$ is defined to be $|A \cap B|$.
For a positive integer $k$, a {\it $K_k$-minor} in $G$ is a function $\alpha$ that maps each vertex of $K_k$ to a connected subgraph of $G$ such that for any distinct $u,v \in V(K_k)$, $V(\alpha(u)) \cap V(\alpha(v))=\emptyset$ and there exists an edge of $G$ between $V(\alpha(u))$ and $V(\alpha(v))$.
We will use the following result of Robertson and Seymour \cite{rs13}.

\begin{theorem}[{{\cite[(5.4)]{rs13}}}] \label{minor_link}
Let $G$ be a graph, and let $Z \subseteq V(G)$ with $|Z|=\xi$.
Let $k \geq \lfloor \frac{3}{2}\xi \rfloor$ be an integer, and let $\alpha$ be a $K_k$-minor in $G$.
If there exists no separation $(A,B)$ of $G$ of order less than $|Z|$ such that $Z \subseteq A$ and $A \cap V(\alpha(h))=\emptyset$ for some $h \in V(K_k)$, then for every partition $(Z_1,Z_2,...,Z_n)$ of $Z$ into non-empty sets, there exist pairwise disjoint connected subgraphs $T_1,T_2,...,T_n$ of $G$ such that $V(T_i) \cap Z=Z_i$ for every $i \in [n]$.
\end{theorem}

\begin{theorem} \label{stru_td}
Let $d \geq 2$ be a positive integer, and let $H$ be a graph with $\Delta(H) \leq d$.
If $G$ is a graph that does not contain a subdivision of $H$, then there exists a tree-decomposition $(T,(X_t: t \in V(T)))$ of $G$ of adhesion at most $d|V(H)|-1$ such that for every $t \in V(T)$, either
    \begin{enumerate}
        \item there exists $S_t \subseteq X_t$ with $|S_t| \leq d(|V(H)|-1)$ such that $G[X_t]-S_t$ has maximum degree at most $d-2$, or
        \item $G[X_t]$ does not contain $K_{\lfloor \frac{3}{2}d|V(H)| \rfloor}$ as a minor.
    \end{enumerate}
\end{theorem}

\begin{proof}
Let $k=d|V(H)|-1$.
By \cref{k_lean}, there exists a $k$-lean tree-decomposition $(T,(X_t: t \in V(T)))$ of $G$.
So the adhesion of $(T,(X_t: t \in V(T)))$ is at most $k$.
Let $t \in V(T)$ such that $G[X_t]$ contains $K_{\lfloor \frac{3}{2}d|V(H)| \rfloor}$ as a minor.
It suffices to show that Statement 1 of this theorem holds.

Let $\CC$ be a maximal collection of pairwise disjoint $d$-vertex subsets $S$ of $X_t$ such that $G[S]$ contains a copy of $K_{1,d-1}$.
If $|\CC| \leq |V(H)|-1$, then the maximality of $\CC$ implies that $G[X_t]-\bigcup_{S \in \CC}S$ does not contain any vertex of degree at least $d-1$, so Statement 1 of this theorem holds by taking $S_t=\bigcup_{S \in \CC}S$ since $|\bigcup_{S \in \CC}S|=|\CC|d \leq d(|V(H)|-1)$.

So we may assume $|\CC| \geq |V(H)|$.
Let $\CC'$ be a subset of $\CC$ of size $|V(H)|$.
Let $Z=\bigcup_{S \in \CC'}S$.
So $|Z|=d|V(H)|=k+1$ and $Z \subseteq X_t$.

Since $G[X_t]$ contains $K_{\lfloor \frac{3}{2}d|V(H)| \rfloor}$ as a minor, there exists a $K_{\lfloor \frac{3}{2}(k+1) \rfloor}$-minor $\alpha$ in $G[X_t]$.
Suppose that there exists a separation $(A,B)$ of $G$ of order less than $|Z|=k+1$ such that $Z \subseteq A$ and $A \cap V(\alpha(h))=\emptyset$ for some $h \in V(K_{\lfloor \frac{3}{2}(k+1) \rfloor})$.
For every $v \in V(K_{\lfloor \frac{3}{2}(k+1) \rfloor})-\{h\}$, since $A \cap V(\alpha(h))=\emptyset$ and there exists an edge of $G[X_t] \subseteq G$ between $V(\alpha(h))$ and $V(\alpha(v))$, we know $V(\alpha(v)) \cap B \neq \emptyset$.
Since $\lfloor \frac{3}{2}(k+1) \rfloor \geq k+1$, there exists $W \subseteq B \cap \bigcup_{v \in V(K_{\lfloor \frac{3}{2}(k+1) \rfloor})}V(\alpha(v)) \subseteq B \cap X_t$ with $|W|=k+1$.
Hence $Z \subseteq X_t$, $W \subseteq X_t$, and $|Z|=|W|=k+1$.
Note that there exists no edge of $T$ contained in the path in $T$ between $t$ and $t$.
Since $(T,(X_t: t \in V(T)))$ is a $k$-lean tree-decomposition, there exist $|Z|=|W|=k+1$ disjoint paths in $G$ between $Z$ and $W$.
But $Z \subseteq A$ and $W \subseteq B$, so there exists $k+1>|A \cap B|$ paths in $G$ from $A$ to $B$, a contradiction.

Hence there exists no separation $(A,B)$ of $G$ of order less than $|Z|=k+1$ such that $Z \subseteq A$ and $A \cap V(\alpha(h))=\emptyset$ for some $h \in V(K_{\lfloor \frac{3}{2}(k+1) \rfloor})$.
By \cref{minor_link}, for every positive integer $\beta$ and every partition of $Z$ into sets $(Z_1,Z_2,...,Z_{\beta})$ of size 1 or 2, there exist pairwise disjoint connected subgraphs $T_1,T_2,...,T_{\beta}$ of $G$ such that $V(T_i) \cap Z=Z_i$ for every $i \in [\beta]$.

Let $H'$ be the graph obtained from $H$ by subdividing every edge exactly twice.
So there exist $|V(H)|$ pairwise disjoint subgraphs of $H'$ each isomorphic to a star on at most $d$ vertices centered at a vertex in $V(H)$ such that the edges of $H'$ not contained in the union of those $|V(H)|$ stars form $|E(H)|$ disjoint paths.
For each $v \in V(H)$ of degree $d$, use $v$ as an endpoint of one such path and the $d-1$ leaves of the star centered at $v$ as endpoints of the others.
Hence there exists a partition $(Z_1,Z_2,...,Z_{|Z|-|E(H)|})$ of $Z$ into $|E(H)|$ sets of size 2 and $|Z|-2|E(H)|$ sets of size 1 such that if there exist $|Z|-|E(H)|$ disjoint paths $P_1,P_2,...,P_{|Z|-|E(H)|}$ in $G$ such that $V(P_i) \cap Z=Z_i$ for every $i \in [|Z|-|E(H)|]$, then $G$ contains a subdivision of $H$.
Such disjoint paths $P_1,...,P_{|Z|-|E(H)|}$ exist by \cref{minor_link}, so $G$ contains a subdivision of $H$, a contradiction.
This proves the theorem.
\end{proof}

The next goal is to turn \cref{stru_td} into a theorem in terms of quasi-tree-partition.

The following result, stating that balanced separators can be bounded by using bags of a tree-decomposition, is well-known.
We include a proof for completeness.

\begin{lemma} \label{easy_td_sep}
Let $(T,(X_t: t \in V(T)))$ be a tree-decomposition of a graph $G$.
Let $k>1$ be a real number.
Then for every $S \subseteq V(G)$, there exists $B \subseteq V(T)$ with $|B| \leq \lceil k \rceil-1$ such that every component of $G-\bigcup_{t \in B}X_t$ contains at most $|S|/k$ vertices in $S$.
\end{lemma}

\begin{proof}
We shall prove this lemma by induction on $\lfloor k \rfloor$.
If $S=\emptyset$, take $B=\emptyset$. So we may assume $S\neq\emptyset$.
Fix a root to make $T$ a rooted tree.
For every $t \in V(T)$, let $T_t$ be the maximal subtree of $T$ rooted at $t$, and let $s_t = |S \cap \bigcup_{z \in V(T_t)}X_z|$.
Let $t_1 \in V(T)$ such that $s_{t_1} \geq |S|/k$ and no proper descendant $t$ of $t_1$ satisfies $s_t \geq |S|/k$.
Since $(T,(X_t: t \in V(T)))$ is a tree-decomposition of $G$, for every component $C$ of $G-X_{t_1}$, there exists a component $T_C$ of $T-t_1$ such that $V(C) \subseteq \bigcup_{z \in V(T_C)}X_z$.
For every component $C$ of $G-X_{t_1}$, if $V(T_C) \subseteq V(T_{t_1})$, then $C$ contains less than $|S|/k$ vertices of $S$ by the definition of $t_1$; otherwise, $C$ contains at most $|S|-s_{t_1} \leq (1-\frac{1}{k})|S|$ vertices of $S$, by the tree-decomposition property.

When $1<k\leq 2$, we know $(1-\frac{1}{k})|S| \leq \frac{|S|}{k}$ and hence the lemma holds by taking $B=\{t_1\}$.
Hence we may assume $k>2$ and the lemma holds when $\lfloor k \rfloor$ is smaller.
Note that the lemma holds when every component of $T-t_1$ is contained in $T_{t_1}$.
So we may assume that there exists the unique component $D$ of $T-t_1$ not contained in $T_{t_1}$.
Let $W=(\bigcup_{t \in V(D)}X_t)-X_{t_1}$, $G'=G[W]$, and $S'=S \cap W$.
Note that $|S'| \leq |S|-s_{t_1} \leq (1-\frac{1}{k})|S| = \frac{k-1}{k}|S|$.
Moreover, $(D,(X_t\cap W:t\in V(D)))$ is a tree-decomposition of $G'$.

By the inductive hypothesis applied with parameter $k-1$, there exists $B' \subseteq V(D)$ with $|B'| \leq \lceil k-1 \rceil-1$ such that every component of $G'-\bigcup_{t \in B'}X_t$ contains at most $|S'|/(k-1)\leq |S|/k$ vertices of $S'$.
Let $B=B' \cup \{t_1\}$.
Then $|B| \leq \lceil k \rceil-1$; every component of $G-\bigcup_{t \in B}X_t$ contains at most $\max\{|S|/k,|S'|/(k-1)\}\leq |S|/k$ vertices of $S$.
\end{proof}

The next lemma turns a tree-decomposition of bounded adhesion into a quasi-tree-partition.
It is a variant of \cite[Theorem 13]{lw_quasi}. 

\begin{lemma} \label{td_to_qtp}
Let $k,\gamma,\eta \geq 1$ be integers.
Let $G$ be a graph such that $|N_G^{\geq k}(Y)| \leq \gamma |Y|$ for every $Y \subseteq V(G)$.
If $G$ has a tree-decomposition $(T^0,\YY^0)$ of adhesion at most $\eta$, then for every $S \subseteq V(G)$ with $|S| \leq 8\gamma\eta$, there exists a clean $(k-1)$-quasi-tree-partition $(T,(X_t: t \in V(T)))$ of $G$ such that 
    \begin{enumerate}
        \item for every $t \in V(T)$, there exists $W_t \subseteq X_t$ with $|W_t| \leq 12\gamma^2\eta$ such that $X_t-W_t$ is a union of subsets of bags of $(T^0,\YY^0)$, where these subsets are pairwise disjoint and non-adjacent in $G$, and
        \item $S = W_r=X_r$, where $r$ is the root of $T$. 
    \end{enumerate}
\end{lemma}

\begin{proof}
Suppose to the contrary that this lemma does not hold.
We choose $G,S$ and $(T^0,\YY^0)$ such that $(|V(G)|,|V(G)-S|,|V(T^0)|)$ is lexicographically minimal among all counterexamples.
Clearly, $|V(G)| \geq 2$.

Denote $\YY^0$ by $(Y_t: t \in V(T^0))$.

\medskip

\noindent{\bf Claim 1:} $G$ is connected.

\noindent{\bf Proof of Claim 1:}
Suppose to the contrary that $G$ is not connected.
Then $|V(C)|<|V(G)|$ for every component $C$ of $G$.
By the choice of $G$, for every component $C$ of $G$, there exists a clean $(k-1)$-quasi-tree-partition $(T^C,(X^C_t: t \in V(T^C)))$ of $C$ such that 
    \begin{itemize}
        \item for every $t \in V(T^C)$, there exists $W^C_t \subseteq X^C_t$ with $|W^C_t| \leq 12\gamma^2\eta$ such that $X^C_t-W^C_t$ is a union of subsets of bags of $(T^0,(Y_t \cap V(C): t \in V(T^0)))$, where these subsets are pairwise disjoint and non-adjacent in $C$, and
        \item $S \cap V(C) = W^C_{r^C}=X^C_{r^C}$, where $r^C$ is the root of $T^C$.
    \end{itemize}
Let $T$ be the rooted tree obtained from $\bigcup_C T^C$ by identifying the roots of all $T^C$ into a single node $r$, where the union is over all components $C$ of $G$.
Let $X_r=S$ and $W_r=S$.
For every $t \in V(T)-\{r\}$, there exists a component $C$ of $G$ such that $t \in V(T^C)$, and we let $X_t=X^C_t$.
Then $(T,(X_t: t \in V(T)))$ is a clean $(k-1)$-quasi-tree-partition of $G$ satisfying the conclusions of this lemma, a contradiction.
$\Box$

\medskip

Note that $S \neq V(G)$, for otherwise the desired quasi-tree-partition exists by taking a tree with a single node and taking $S$ to be the bag.

\medskip

\noindent{\bf Claim 2:} $|S| > 4\eta$.

\noindent{\bf Proof of Claim 2:}
Suppose to the contrary that $|S| \leq 4\eta$.
If $N_G^{\geq k}(S) \neq \emptyset$, then let $S_1=N_G^{\geq k}(S)$; otherwise, let $S_1$ be a set consisting of one vertex in $V(G)-S$.
Note that $|S_1| \leq \max\{\gamma|S|,1\} \leq 4\gamma\eta$.
Let $S_2 = S \cup S_1$.
So $|S_2| \leq |S|+|S_1| \leq 4\eta(1+\gamma) \leq 8\eta\gamma$.
Since $S_2 \supset S$, our choice of $(G,S)$ implies that there exists a clean $(k-1)$-quasi-tree-partition $(T',(X'_t: t \in V(T')))$ of $G$ such that 
    \begin{itemize}
        \item[(i)] for every $t \in V(T')$, there exists $W_{t}' \subseteq X'_t$ with $|W'_t| \leq 12\gamma^2\eta$ such that $X'_t-W'_t$ is a union of subsets of bags of $(T^0,\YY^0)$, where these subsets are pairwise disjoint and non-adjacent in $G$, and
        \item[(ii)] $S_2=W'_{r'}=X'_{r'}$, where $r'$ is the root of $T'$.
    \end{itemize}

Let $T$ be the rooted tree obtained from $T'$ by adding a new node $r$ and an edge from $r$ to $r'$.
Note that $r$ is the root of $T$.
Let $X_r=S$, $W_r=S$, $X_{r'}=X'_{r'}-S$ and $W_{r'}=W_{r'}'-S$.
For every $t \in V(T')-\{r'\}$, let $X_t = X'_t$ and $W_t=W'_t$.
Since $N_G^{\geq k}(S) \subseteq S_1 \subseteq X'_{r'}$ (by (ii)) and $(T',(X'_t: t \in V(T')))$ is a $(k-1)$-quasi-tree-partition of $G$ satisfying (i), we know that $(T,(X_t: t \in V(T)))$ is a clean $(k-1)$-quasi-tree-partition satisfying the first conclusion of this lemma.
Moreover, $X_r=W_r=S$, so the second conclusion of this lemma also holds, a contradiction.
$\Box$

\medskip

Let $S_3=N_G^{\geq k}(S)$.
Let $S_4=S \cup S_3$.
Then $|S_4| \leq (1+\gamma)|S| \leq 16\gamma^2\eta$. 

By \cref{easy_td_sep}, there exists $B \subseteq V(T^0)$ with $|B| \leq 4\gamma$ such that every component of $G-\bigcup_{t \in B}Y_{t}$ contains at most $\frac{|S_4|}{4\gamma}$ vertices in $S_4$.
For every $Z \subseteq V(T^0)$, let $Y_Z = \bigcup_{t \in Z}Y_t$.

For every component $C$ of $G-Y_B$, there exists a component $T^0_C$ of $T^0-B$ such that $V(C) \subseteq Y_{V(T^0_C)}-Y_B$.
For every component $C$ of $G-Y_B$, let $S_C = (V(C) \cap S_4) \cup (Y_{V(T^0_C)} \cap Y_B)$; note that $$|S_C| \leq |V(C) \cap S_4| +|Y_{V(T^0_C)} \cap Y_B| \leq \frac{|S_4|}{4\gamma} + |B| \cdot \eta \leq 4\gamma\eta+4\gamma\eta \leq 8\gamma\eta.$$

If $B=\emptyset$, then since $G$ is connected by Claim 1, $G=G-Y_B$ contains at most $\frac{|S_4|}{4\gamma}$ vertices in $S_4$, contradicting $S_4 \neq \emptyset$ by Claim 2.
Hence $B \neq \emptyset$.
So $|V(T^0_C)|<|V(T^0)|$ for every component $C$ of $G-Y_B$.

For every component $C$ of $G-Y_B$, $(T^0_C,(Y_t \cap (V(C) \cup S_C): t \in V(T^0_C)))$ is a tree-decomposition of $G[V(C) \cup S_C]$ with $|V(T^0_C)|<|V(T^0)|$, and our choice of $(G,S,(T^0,\YY^0))$ implies that there exists a clean $(k-1)$-quasi-tree-partition $(T^C,(X^C_t: t \in V(T^C)))$ of $G[V(C) \cup S_C]$ such that 
    \begin{itemize}
        \item[(iii)] for every $t \in V(T^C)$, there exists $W^C_t \subseteq X^C_t$ with $|W^C_t| \leq 12\gamma^2\eta$ such that $X^C_t-W^C_t$ is a union of subsets of bags of $(T^0_C,(Y_z \cap (V(C) \cup S_C): z \in V(T^0_C)))$, where these subsets are pairwise disjoint and non-adjacent in $G[V(C) \cup S_C]$, and
        \item[(iv)] $S_C = W^C_{r^C} = X^C_{r^C}$, where $r^C$ is the root of $T^C$.
    \end{itemize}
Let $T'$ be the rooted tree obtained by adding a node $r'$ to $\bigcup_C T^C$ and identifying each root $r^C$ with $r'$, where the union is over all components $C$ of $G-Y_B$.
Let $T$ be the rooted tree obtained from $T'$ by adding a new root $r$ and the edge from $r$ to $r'$.

Let $X_r=S$ and $W_r=S$.
Let $X_{r'}=(Y_B \cup \bigcup_C X^C_{r^C})-S$, where the union is over all components $C$ of $G-Y_B$.

Let $b_0\in B$, and root $T^0$ at $b_0$.
For every $b\in B-\{b_0\}$, let $e_b$ be the edge of $T^0$ between $b$ and its parent.
Let $J=\{e_b:b\in B-\{b_0\}\}$.
For every $zz'\in E(T^0)$, let $Y_{zz'}=Y_z\cap Y_{z'}$.
Let $W_{r'}=(S_4 \cup \bigcup_{e \in J} Y_e)-S$. 

For every $t \in V(T)-\{r,r'\}$, there exists a component $C_t$ of $G-Y_B$ such that $t \in V(T^{C_t})$, and we let $X_t=X^{C_t}_t$ and $W_t=W^{C_t}_t$.

Note that for any distinct components $C_1,C_2$ of $G-Y_B$, we have $(V(C_1) \cup S_{C_1}) \cap (V(C_2) \cup S_{C_2}) \subseteq Y_B \subseteq X_r \cup X_{r'}$.
So $(X_t: t \in V(T))$ is a partition of $V(G)$ by (iv).
By (iv), $N_G^{\geq k}(S) \subseteq X_{r'}$.
So $(T,(X_t: t \in V(T)))$ is a clean $(k-1)$-quasi-tree-partition of $G$ since each $(T^C,(X^C_t: t \in V(T^C)))$ is a clean $(k-1)$-quasi-tree-partition of $G[V(C) \cup S_C]$.

Note that Statement 2 of this lemma follows from the definition of $X_r$ and $W_r$, and it implies Statement 1 of this lemma for $t=r$.
Moreover, (iii) implies that Statement 1 of this lemma holds for $t \in V(T)-\{r,r'\}$.
So it suffices to verify Statement 1 for $t=r'$.

Note that $|J| \leq |B| \leq 4\gamma$.
So $|W_{r'}| = |(S_4 \cup \bigcup_{e \in J} Y_e)-S| \leq |N_G^{\geq k}(S)|+|\bigcup_{e \in J} Y_e| \leq 8\gamma^2\eta+|J|\eta \leq 12\gamma^2\eta$.
By (iv), $X_{r'}-W_{r'} = (Y_B \cup \bigcup_C S_C)-(S_4 \cup \bigcup_{e \in J} Y_e) \subseteq Y_B-\bigcup_{e \in J} Y_e$, so $X_{r'}-W_{r'}$ is the union of the members of $\{Y_b': b \in B\}$, where each $Y_b'$ is a subset of $Y_b-\bigcup_{e \in J} Y_e$; by the definition of $J$, the members of $\{Y_b-\bigcup_{e \in J} Y_e: b \in B\}$ are pairwise disjoint and pairwise non-adjacent in $G$.
Hence Statement 1 of this lemma holds.
\end{proof}

Now we prove the structure theorem for excluding subdivisions in terms of quasi-tree-partition.

\begin{theorem} \label{stru_qtp}
There exists an absolute constant $C>0$ such that for any positive integer $t$ and graph $G$ that does not contain a subdivision of $K_t$, there exists a clean $(t-1)$-quasi-tree-partition $(T,(X_z: z \in V(T)))$ of $G$ such that for every $z \in V(T)$, there exists $W_z \subseteq X_z$ with $|W_z| \leq Ct^6$ such that for every component $C$ of $G[X_z]-W_z$, 
    \begin{enumerate}
        \item there exists $S_C \subseteq V(C)$ with $|S_C| \leq (t-1)^2$ such that $C-S_C$ has maximum degree at most $t-2$, or 
        \item $C$ does not contain $K_{\lfloor \frac{3}{2}t(t-1) \rfloor}$ as a minor.
    \end{enumerate}
\end{theorem}

\begin{proof}
Let $C_1\geq 1$ be an integer for which the conclusion of \cref{lem:size_large_neighbors} holds with $C=C_1$.
Define $C=12C_1^2$.

Let $t$ be a positive integer, and let $G$ be a graph that does not contain a subdivision of $K_t$.
The theorem holds obviously when $t \leq 2$.
So we may assume $t \geq 3$.

By \cref{stru_td}, there exists a tree-decomposition $(T^0,(Y_z: z \in V(T^0)))$ of $G$ of adhesion at most $t(t-1)-1$ such that for every $z \in V(T^0)$, either
    \begin{itemize}
        \item[(i)] there exists $S_z \subseteq Y_z$ with $|S_z| \leq (t-1)^2$ such that $G[Y_z]-S_z$ has maximum degree at most $t-2$, or
        \item[(ii)] $G[Y_z]$ does not contain $K_{\lfloor \frac{3}{2}t(t-1) \rfloor}$ as a minor.
    \end{itemize}
Let $\gamma = C_1t^2$.
By \cref{lem:size_large_neighbors}, $|N_G^{\geq t}(S)| \leq \gamma|S|$ for every $S \subseteq V(G)$.
Let $\eta=t(t-1)-1$.
Taking $S=\emptyset$ in \cref{td_to_qtp}, we obtain a clean $(t-1)$-quasi-tree-partition $(T,(X_z: z \in V(T)))$ of $G$ such that for every $z \in V(T)$, there exists $W_z \subseteq X_z$ with $|W_z| \leq 12\gamma^2\eta \leq 12C_1^2t^6=Ct^6$ such that $X_z-W_z$ is a union of subsets of bags of $(T^0,(Y_z: z \in V(T^0)))$, where these subsets are pairwise disjoint and non-adjacent in $G$.
Hence, for any $z \in V(T)$ and component $C$ of $G[X_z]-W_z$, $V(C)$ is contained in a subset of a bag of $(T^0,(Y_y: y \in V(T^0)))$, so by (i) and (ii), either there exists $S_C$ with $|S_C| \leq (t-1)^2$ such that $C-S_C$ has maximum degree at most $t-2$, or $C$ does not contain $K_{\lfloor \frac{3}{2}t(t-1) \rfloor}$ as a minor.
\end{proof}

\section{Coloring with forbidden colors} \label{sec:forbid_color}

\begin{lemma} \label{forbid_color_partition}
Let $r,c_1,c_2,...,c_r \geq 1$ and $k \geq 0$ be integers.
If $G$ is a graph such that $V(G)$ can be partitioned into at most $r$ sets $V_1,V_2,...,V_r$ such that $G[V_i]$ is $(c_i,-k)$-colorable for every $i \in [r]$, then $G$ is $(\sum_{i=1}^rc_i,-k)$-colorable.
\end{lemma}

\begin{proof}
For every $v \in V(G)$, let $F(v)$ be a subset of $[\sum_{i=1}^rc_i]$ of size at most $k$.
For every $i \in [r]$, since $G[V_i]$ is $(c_i,-k)$-colorable, there exists a proper coloring $\phi_i: V_i \rightarrow [\sum_{j=1}^ic_j]-[\sum_{j=1}^{i-1}c_j]$ such that $\phi_i(v) \not \in F(v)$.
Define $\phi: V(G) \rightarrow [\sum_{i=1}^r c_i]$ by $\phi(v)=\phi_{i_v}(v)$, where $i_v$ is the element of $[r]$ such that $v \in V_{i_v}$.
Then $\phi$ is a proper coloring of $G$ such that $\phi(v) \not \in F(v)$.
Hence $G$ is $(\sum_{i=1}^rc_i,-k)$-colorable.
\end{proof}

\begin{lemma} \label{forbid_color_deg}
Let $k$ be a nonnegative integer.
Then every graph $G$ is $(\Delta(G)+k+1,-k)$-colorable.
\end{lemma}

\begin{proof}
Let $v_1,v_2,...,v_{|V(G)|}$ be a linear ordering of $V(G)$.
For every $v \in V(G)$, let $F(v)$ be a subset of $[\Delta(G)+k+1]$ with size at most $k$.
We greedily construct a proper coloring of $V(G)$ according to the ordering $v_1,v_2,...,v_{|V(G)|}$: if $v_1,v_2,...,v_{i-1}$ are properly colored such that no vertex $v$ uses a color in $F(v)$, then we can further color $v_i$ by using a color in $[\Delta(G)+k+1]-F(v_i)$ different from its colored neighbors.
This shows that $G$ is $(\Delta(G)+k+1,-k)$-colorable.
\end{proof}

Now we show that proper colorability can be strengthened to colorability with forbidden colors without requiring too many additional colors when the graph is small.

\begin{lemma}\label{forbid_color_small} 
Let $k \geq 0$ and $r \geq 1$ be integers, and let $R>0$ be a real number.
If $G$ is a graph such that $(\frac{k}{R})^r |V(G)| \leq R$, then $G$ is $(r \cdot \max\{\chi(G),\lceil R\rceil\}+k+\lfloor R\rfloor, -k)$-colorable.
\end{lemma}

\begin{proof}
Let $w=\max\{\chi(G),\lceil R\rceil\}$.
For every $v \in V(G)$, let $F(v)$ be a subset of $[rw+k+\lfloor R\rfloor]$ of size at most $k$.
It suffices to show that $G$ has a proper coloring $\phi:V(G) \rightarrow [rw+k+\lfloor R\rfloor]$ such that $\phi(v) \not \in F(v)$ for every $v \in V(G)$.

Let $(c_1,c_2,...,c_{rw})$ be a permutation of $[rw]$ chosen uniformly at random.
For every $i \in [\chi(G)]$, let $A_i = \{c_j: j \in [ir]-[(i-1)r]\}$.

Let $\{V_1,V_2,...,V_{\chi(G)}\}$ be a partition of $V(G)$ into stable sets in $G$.
For every $v \in V(G)$, let $i_v$ be the element of $[\chi(G)]$ such that $v \in V_{i_v}$.
Then for every $v \in V(G)$, the probability that $A_{i_v} \subseteq F(v)$ is at most $(\frac{|F(v)|}{rw})^r \leq (\frac{k}{R})^r$.
So the expectation of the number of vertices $v \in V(G)$ with $A_{i_v} \subseteq F(v)$ is at most $(\frac{k}{R})^r|V(G)| \leq R$.
Hence there are pairwise disjoint $r$-element subsets $B_1,B_2,...,B_{\chi(G)}$ of $[rw]$ and a set $X \subseteq V(G)$ with $|X| \leq R$ such that $B_{i_v} \not \subseteq F(v)$ for every $v \in V(G)-X$.
Since each $V_i$ is a stable set, there exists a proper coloring $\phi_1:V(G)-X \rightarrow [rw]$ of $G-X$ such that $\phi_1(v) \in B_{i_v}-F(v)$ for every $v \in V(G)-X$.

Since $G[X]$ has maximum degree at most $|X|-1 \leq \lfloor R \rfloor -1$, by \cref{forbid_color_deg}, there exists a proper coloring $\phi_2: X \rightarrow [rw+k+\lfloor R\rfloor]-[rw]$ of $G[X]$ such that $\phi_2(v) \not \in F(v)$ for every $v \in X$.
Since the codomains of $\phi_1$ and $\phi_2$ are disjoint, there exists a proper coloring $\phi:V(G) \rightarrow [rw+k+\lfloor R\rfloor]$ such that $\phi(v) \not \in F(v)$ for every $v \in V(G)$.
\end{proof}

\section{Reducing to graphs with polynomial size} \label{sec:reduce_to_poly_size}

In this section, we shall reduce the problem of coloring graphs with no subdivision of $K_t$ to graphs with polynomial size via clustered coloring.

The first author and Oum \cite{lo} proved that every $K_t$-minor-free graph of bounded maximum degree has a 3-coloring with bounded clustering.
This result has been improved in several directions:  Dujmovi\'{c}, Esperet, Morin, Walczak and Wood \cite{demww} proved a qualitatively better bound on the clustering, and Bonamy, Bousquet, Esperet, Groenland, the first author, Pirot and Scott \cite{bbeglps} and Crouch and the first author \cite{cl} generalized it to stronger results.
The bounds in the aforementioned results rely on a real number $c_t$ in the structural theorem of Robertson and Seymour \cite{rs16} for excluding minors.
Recently, Gorsky, Seweryn and Wiederrecht \cite{gsw} improved this $c_t$ to be polynomial in $t$.
Brada\v{c}, Fox, Steiner, Sudakov and Zhang \cite{bfssz} observed that this improvement makes the bound on clustering in \cite{demww} polynomial in $t$ and the maximum degree, as stated below.

\begin{theorem}[{\cite[Lemma~5.1]{bfssz}}] \label{poly_clu_3_minor_deg}
There is an integer $C \geq 1$ such that for any integers $t \geq 2$ and $\Delta \geq 1$, every $K_t$-minor-free graph of maximum degree at most $\Delta$ has a $3$-coloring with clustering at most $C(t\Delta)^C$.
\end{theorem}

\begin{lemma} \label{max_deg_reduce_to_poly_size}
For every $C_0>0$, there exist integers $C \geq 72$ and $t_0 \geq 6$ such that for any integer $t \geq t_0$, if $G$ is a graph of maximum degree at most $C_0t^4$ not containing a subdivision of $K_t$, then $G$ is $(C \cdot (\chi(\G_{t, \leq t^{C}})+\frac{t^2}{\log t}),-(t-1))$-colorable.
\end{lemma}

\begin{proof}
Let $C_0>0$ be a real number.
Let $C_1$ be the constant $C$ mentioned in \cref{stru_qtp}.
Let $C_2$ be the constant $C$ mentioned in \cref{poly_clu_3_minor_deg}.
Let $C_3=C_2(2C_0)^{C_2}$.
Define $C=\lceil 72C_2+C_1+C_3\rceil$. 
Define $t_0$ to be an integer with $t_0 \geq 6C_2+C_1+C_3$ such that $C_0x^4 \geq 1$, $C_3x^{6C_2} \geq x^2$, $2\log^2 x \leq x$ and $(2\log x)^{6C_2}C_3 \leq \frac{x^2}{\log x}$ and $(2\log x)^6C_1 \leq \frac{x^2}{\log x}$ for every $x \geq t_0$.

Let $t \geq t_0$ be an integer.
Let $G$ be a graph of maximum degree at most $C_0t^4$ not containing a subdivision of $K_t$.
By \cref{stru_qtp}, there exists a clean $(t-1)$-quasi-tree-partition $(T,(X_z: z \in V(T)))$ of $G$ such that for every $z \in V(T)$, there exists $W_z \subseteq X_z$ with $|W_z| \leq C_1t^6$ such that for every component $Q$ of $G[X_z]-W_z$, 
    \begin{itemize}
        \item[(i)] there exists $S_Q \subseteq V(Q)$ with $|S_Q| \leq (t-1)^2$ such that $Q-S_Q$ has maximum degree at most $t-2$, or 
        \item[(ii)] $Q$ does not contain $K_{2t^2}$ as a minor.
    \end{itemize}

\medskip

\noindent{\bf Claim 1:} For every $z \in V(T)$, if $Q$ is a component of $G[X_z]-W_z$ satisfying (i), then $Q$ is $(\max\{\chi(\G_{t,\leq (t-1)^2}),\lceil \frac{t^2}{\log t} \rceil\}+5(t-1)+\lfloor \frac{t^2}{\log t} \rfloor, -2(t-1))$-colorable.

\noindent{\bf Proof of Claim 1:} 
Since $Q-S_Q$ has maximum degree at most $t-2$, we know that $Q-S_Q$ is $(t-2+2(t-1)+1,-2(t-1))$-colorable by \cref{forbid_color_deg}.
Since $\frac{2(t-1)}{t^2/\log t} \cdot |S_Q| \leq \frac{2(t-1)}{t^2/\log t} \cdot (t-1)^2 \leq \frac{t^2}{\log t}$, $S_Q$ is $(\max\{\chi(\G_{t,\leq (t-1)^2}),\lceil \frac{t^2}{\log t} \rceil\}+2(t-1)+\lfloor \frac{t^2}{\log t} \rfloor, -2(t-1))$-colorable by \cref{forbid_color_small}.
By \cref{forbid_color_partition}, $Q$ is $(\max\{\chi(\G_{t,\leq (t-1)^2}),\lceil \frac{t^2}{\log t} \rceil\}+5(t-1)+\lfloor \frac{t^2}{\log t} \rfloor, -2(t-1))$-colorable.
$\Box$

\medskip

\noindent{\bf Claim 2:} For every $z \in V(T)$, if $Q$ is a component of $G[X_z]-W_z$ satisfying (ii), then $Q$ is $(18C_2 \cdot \max\{\chi(\G_{t, \leq C_3t^{6C_2}}), \lceil \frac{t^2}{\log t} \rceil\}+6(t-1)+3\lfloor \frac{t^2}{\log t} \rfloor,-2(t-1))$-colorable.

\noindent{\bf Proof of Claim 2:} 
Since $\lfloor C_0t^4\rfloor\geq1$ and $Q$ has maximum degree at most $\lfloor C_0t^4\rfloor$ but does not contain $K_{2t^2}$ as a minor, \cref{poly_clu_3_minor_deg} implies that $V(Q)$ can be partitioned into sets $V_1,V_2,V_3$ such that for every $i \in [3]$, every component of $Q[V_i]$ has at most $C_2(2t^2 \cdot C_0t^4)^{C_2}=C_2(2C_0)^{C_2}t^{6C_2}$ vertices. Each such component is $(6C_2 \cdot \max\{\chi(\G_{t, \leq C_2(2C_0)^{C_2}t^{6C_2}}), \lceil \frac{t^2}{\log t} \rceil\}+2(t-1)+\lfloor \frac{t^2}{\log t} \rfloor,-2(t-1))$-colorable since $(\frac{2(t-1)}{t^2/\log t})^{6C_2} \cdot C_2(2C_0)^{C_2}t^{6C_2} \leq \frac{t^2}{\log t}$ by \cref{forbid_color_small}.
So $Q$ is $(18C_2 \cdot \max\{\chi(\G_{t, \leq C_2(2C_0)^{C_2}t^{6C_2}}), \lceil \frac{t^2}{\log t} \rceil\}+6(t-1)+3\lfloor \frac{t^2}{\log t} \rfloor,-2(t-1))$-colorable by \cref{forbid_color_partition}.
$\Box$

\medskip

\noindent{\bf Claim 3:} For every $z \in V(T)$, $G[X_z]$ is $(24C_2 \cdot \max\{\chi(\G_{t, \leq (C_1+C_3)t^{6C_2}}), \lceil \frac{t^2}{\log t} \rceil\}+12\lfloor \frac{t^2}{\log t} \rfloor,-2(t-1))$-colorable.

\noindent{\bf Proof of Claim 3:} 
By Claims 1 and 2, for every $z \in V(T)$, $G[X_z]-W_z$ is $(18C_2 \cdot \max\{\chi(\G_{t, \leq C_3t^{6C_2}}), \lceil \frac{t^2}{\log t} \rceil\}+6(t-1)+3\lfloor \frac{t^2}{\log t} \rfloor,-2(t-1))$-colorable.
Since $|W_z| \leq C_1t^6$ and $(\frac{2(t-1)}{t^2/\log t})^{6} \cdot C_1t^6 \leq \frac{t^2}{\log t}$, \cref{forbid_color_small} implies that $G[W_z]$ is $(6 \max\{\chi(\G_{t, \leq C_1t^6}),\lceil \frac{t^2}{\log t} \rceil\}+2(t-1)+\lfloor \frac{t^2}{\log t} \rfloor,-2(t-1))$-colorable.
Hence, by \cref{forbid_color_partition}, $G[X_z]$ is $(24C_2 \cdot \max\{\chi(\G_{t, \leq (C_1+C_3)t^{6C_2}}), \lceil \frac{t^2}{\log t} \rceil\}+8(t-1)+4\lfloor \frac{t^2}{\log t} \rfloor,-2(t-1))$-colorable.
Note that $8(t-1)+4\lfloor \frac{t^2}{\log t} \rfloor \leq 12\lfloor \frac{t^2}{\log t} \rfloor$.
$\Box$

\medskip

By Claim 3 and \cref{easy_col_qt}, $G$ is $(48C_2 \cdot \max\{\chi(\G_{t, \leq (C_1+C_3)t^{6C_2}}), \lceil \frac{t^2}{\log t} \rceil\}+24\lfloor \frac{t^2}{\log t} \rfloor,-(t-1))$-colorable.
Note that $48C_2 \cdot \max\{\chi(\G_{t, \leq (C_1+C_3)t^{6C_2}}), \lceil \frac{t^2}{\log t} \rceil\}+24\lfloor \frac{t^2}{\log t} \rfloor \leq 72C_2 \cdot (\chi(\G_{t, \leq (C_1+C_3)t^{6C_2}})+\frac{t^2}{\log t}) \leq C \cdot (\chi(\G_{t, \leq t^{C}})+\frac{t^2}{\log t})$.
This proves the lemma.
\end{proof}

Now we are ready to prove \cref{reduce_to_poly_size_overview}.

\begin{lemma} \label{reduce_to_poly_size}
There exist integers $C \geq 100$ and $t_0 \geq 6$ such that for any integer $t \geq t_0$, if $G$ is a graph not containing a subdivision of $K_t$, then $\chi(G) \leq C \cdot (\chi(\G_{t, \leq t^{C}})+\frac{t^2}{\log t})$.
\end{lemma}

\begin{proof}
Let $C_1$ be the constant $C$ mentioned in \cref{reduce_to_bdd_max_deg}.
Let $C_2$ be the constant $C$ mentioned in \cref{max_deg_reduce_to_poly_size} by taking $C_0=C_1$.
Define $C=2C_2$.
Define $t_0$ to be the integer $t_0$ mentioned in \cref{max_deg_reduce_to_poly_size} by taking $C_0=C_1$.

Let $t \geq t_0$ be an integer, and let $G$ be a graph that does not contain a subdivision of $K_t$.
By \cref{reduce_to_bdd_max_deg}, there exists a $(t-1)$-quasi-tree-partition $(T,(X_z: z \in V(T)))$ of $G$ such that $G[X_z]$ has maximum degree at most $C_1t^4$ for every $z \in V(T)$.
For every $z \in V(T)$, \cref{max_deg_reduce_to_poly_size} implies that $G[X_z]$ is $(C_2 \cdot (\chi(\G_{t, \leq t^{C_2}})+\frac{t^2}{\log t}),-(t-1))$-colorable.
By \cref{easy_col_qt}, $\chi(G) \leq 2C_2 \cdot (\chi(\G_{t, \leq t^{C_2}})+\frac{t^2}{\log t}) \leq C \cdot (\chi(\G_{t, \leq t^{C}})+\frac{t^2}{\log t})$.
\end{proof}

\section{Partition into small highly linked subgraphs} \label{sec:partition_sparser_small_linked}

The goal of this section is to prove \cref{partition_sparser_linked_outline}, which is a decomposition of a dense graph with no subdivision of $K_t$ into a sparser graph and some small but highly linked subgraphs.
We will use the following result implicitly proved in \cite{ikkl}.
The proof of this result is largely identical to the proof of \cite[Theorem~1.4]{ikkl}. 

\begin{lemma}[{Essentially \cite[Theorem~1.4]{ikkl}}] \label{crux_1}
There exist absolute constants $b,T>0$ and $d_0 \geq 200$ such that for any real numbers $d \geq d_0$ and $x>d$ with $Tx \geq e^{22} d$, if $G$ is a graph with average degree $d$ such that every subgraph of $G$ of average degree at least $d/100$ has at least $x$ vertices, then $G$ contains a subdivision of $K_r$ for every positive integer $r$ with
$$
 r\leq \min\Bigl\{\frac{bd}{\log^{60} d}, \frac{\sqrt{x}}{\log^{11}_2(Tx/d)}\Bigr\}.
$$
\end{lemma}

\begin{proof}
Let $\epsilon=1/200$, and choose real numbers $T \geq 1$, $b$ and $n_0$ with $0<b<1$, $0<1/n_0 \ll 1/T$ and $b \ll \epsilon$ so that whenever $n \ge n_0$, \cite[Lemma 3.1]{ikkl} and \cite[Lemma 3.2]{ikkl} hold.
Define $d_0=\max\{n_0,1/\epsilon\}$. 
Note that $\epsilon<1/(8\log3)$.

Let $d,x,G$ be as in the lemma, and let $r$ be a positive integer with $r\leq \min\Bigl\{\frac{bd}{\log^{60} d}, \frac{\sqrt{x}}{\log^{11}_2(Tx/d)}\Bigr\}$. 
For every graph $H$, let $d(H)$ and $\delta(H)$ be the average degree and the minimum degree of $H$, respectively.
By \cite[Theorem 2.2]{ikkl}, there exists an $(\epsilon,\epsilon d)$-robust expander $H \subseteq G$ with $d(H) \geq d/2$ and $\delta(H) \geq d(H)/2 \geq d/4$. 
Since $d(H) \geq d/100$, we have $|V(H)| \geq x$.
So $|V(H)| > d \geq d_0 \geq n_0$. 

If $d \leq \exp(\log^{1/6} |V(H)|)$, then by \cite[Lemma 3.2]{ikkl}, $H$ contains a subdivision of $K_{\lfloor bd\rfloor}$. 
Since $d \geq 1/\epsilon = 200$, we have $(\log d)^{60}>1$, so $r<bd$, and $r \leq \lfloor bd\rfloor$ as $r$ is an integer.

So we may assume $d > \exp(\log^{1/6} |V(H)|)$.
Then by \cite[Lemma 3.1]{ikkl}, $H$ contains a subdivision of $K_{\lfloor s\rfloor}$, where $s=\min\{\frac{d}{\log^{60}{d}},\frac{\sqrt{|V(H)|}}{\log^{11}(T|V(H)|/d)}\}$.
It suffices to show $\lfloor s \rfloor \geq r$.

Note that $d>1$ and $T|V(H)|/d \geq Tx/d \geq e^{22}>1$. 
Since $b<1$, we have $s \geq \min\Bigl\{\frac{bd}{\log^{60} d},\allowbreak\frac{\sqrt{|V(H)|}}{\log^{11}_2(T|V(H)|/d)}\Bigr\}$.
Note that if $y \geq x$, then $\log(Ty/d) \geq \log(Tx/d) \geq 22$.
So the function $f(y)=\log(\frac{\sqrt{y}}{\log^{11}_2(Ty/d)})$ is non-decreasing when $y \geq x$ by considering its derivative. 
Hence $s \geq \min\Bigl\{\frac{bd}{\log^{60} d},\frac{\sqrt{|V(H)|}}{\log^{11}_2(T|V(H)|/d)}\Bigr\} \geq \min\Bigl\{\frac{bd}{\log^{60} d},\frac{\sqrt{x}}{\log^{11}_2(Tx/d)}\Bigr\} \geq r$.
Therefore, $\lfloor s \rfloor \geq \lfloor r \rfloor =r$.
\end{proof}

Using \cref{crux_1}, we can show that every graph with no subdivision of $K_t$ contains a small but dense subgraph.

\begin{lemma} \label{small_dense}
There exist absolute constants $C \geq 2$ and $t_0 \geq 3$ such that for any integer $t \geq t_0$ and real number $d>t\log^{61}t$, if $G$ is a graph with average degree $d$ not containing a subdivision of $K_t$, then $G$ contains a subgraph on at most $Ct^2(1+\lplus(t^2/d))^{22}$ vertices with average degree at least $d/100$.
\end{lemma}

\begin{proof}
Let $b,T,d_0$ be the constants mentioned in \cref{crux_1}.
Let $C_1\geq 1$ be an absolute constant such that every graph with average degree at least $C_1t^2$ contains a subdivision of $K_t$.
Define $C$ to be an absolute constant such that $C\geq \max\{2,C_1\max\{2,e^{22}/T\}\}$ and $\sqrt C\geq 2\left(\frac{\log(TC)+23}{\log 2}\right)^{11}$.
Define $t_0 \geq 3$ to be an integer such that for every real number $y\geq t_0$, $y\log^{61}y\geq\max\{d_0,4000\}$ and $\frac{b\log^{61}y}{\log^{60}(C_1y^2)}\geq 2$.

Let $t\geq t_0$ be an integer, let $d>t\log^{61}t$ be a real number, and let $G$ be a graph with average degree $d$ not containing a subdivision of $K_t$.
So $d<C_1t^2$.
Let $\ell=1+\lplus(t^2/d)$ and $x=Ct^2\ell^{22}$.
Suppose that $G$ does not contain a subgraph on at most $x$ vertices with average degree at least $d/100$.
By the definitions of $C$ and $t_0$, we have $x>d\geq d_0$ and $Tx\geq e^{22}d$.
Since $C_1t^2>d>t\log^{61}t$, by the definition of $t_0$,
$$\frac{bd}{\log^{60}d}> \frac{bt\log^{61}t}{\log^{60}(C_1t^2)}\geq 2t.$$
Since $\log(t^2/d)\leq \ell-1$, $\log \ell\leq \ell-1$, and $\log(TC)\geq 0$,
$$\log(Tx/d)=\log(TC)+\log(t^2/d)+22\log \ell \leq (\log(TC)+23)\ell.$$
Consequently,
$$\frac{\sqrt{x}}{\log_2^{11}(Tx/d)} \geq \frac{\sqrt C\,t\,(\log 2)^{11}}{(\log(TC)+23)^{11}} \geq 2t.$$
By \cref{crux_1} with $r=t$, $G$ contains a subdivision of $K_t$, a contradiction.
\end{proof}

Now we are ready to prove \cref{partition_sparser_linked_outline}.
The following is a restatement.

\begin{lemma}\label{partition_sparser_linked}
There exist absolute constants $C\geq 2$ and $t_0 \geq 3$ such that for any integer $t \geq t_0$ and real number $d>t\log^{61}t$, if $G$ is a graph that does not contain a subdivision of $K_t$, then $V(G)$ is a union of $N+1$ pairwise disjoint sets $V_0,V_1,...,V_N$ for some integer $N$ with $0 \leq N \leq \frac{|V(G)|}{2b}$, where $b=\lfloor \frac{d}{4000}\rfloor$, such that
    \begin{enumerate}
        \item $G[V_0]$ has maximum average degree less than $d$, and
        \item for every $i \in [N]$, $G[V_i]$ is $b$-linked and $2b \leq |V_i| \leq Ct^2(1+\lplus(t^2/d))^{22}$.
    \end{enumerate}
\end{lemma}

\begin{proof}
Define $C$ and $t_0$ to be the constants $C$ and $t_0$ mentioned in \cref{small_dense}.

Let $t \geq t_0$ be an integer, and let $d>t\log^{61}t$ be a real number.
Let $b=\lfloor \frac{d}{4000}\rfloor$.
Let $G$ be a graph that does not contain a subdivision of $K_t$.
Let $d_G$ be the maximum average degree of $G$.
If $d_G <d$, then the lemma holds by taking $V_0=V(G)$.

So we may assume $d_G \geq d$.
Let $G_1$ be a subgraph of $G$ with average degree $d_G$.
By \cref{small_dense}, there exists $Y \subseteq V(G_1) \subseteq V(G)$ with $|Y| \leq Ct^2(1+\lplus(t^2/d_G))^{22} \leq Ct^2(1+\lplus(t^2/d))^{22}$ such that $G[Y]$ has average degree at least $d_G/100 \geq d/100 \geq 40b$.
Hence \cref{tw_linked} implies that there exists $Y' \subseteq Y$ such that $G[Y']$ is $b$-linked.

So there exist disjoint subsets $V_1,V_2,...,V_N$ of $V(G)$ for some integer $N \geq 1$ such that $G[V_i]$ is $b$-linked and $|V_i| \leq Ct^2(1+\lplus(t^2/d))^{22}$ for every $i \in [N]$, since $N=1$ is a candidate.
We choose $N$ to be as large as possible.
Let $V_0=V(G)-\bigcup_{i=1}^NV_i$.
Let $d'$ be the maximum average degree of $G[V_0]$.
If $d' \geq d$, then \cref{small_dense} and \cref{tw_linked} imply that there exists $V_{N+1} \subseteq V_0$ (and hence disjoint from $V_1,V_2,...,V_N$) with $|V_{N+1}| \leq Ct^2(1+\lplus(t^2/d'))^{22} \leq Ct^2(1+\lplus(t^2/d))^{22}$ such that $G[V_{N+1}]$ is $b$-linked, contradicting the maximality of $N$.
So $d'<d$.
That is, $G[V_0]$ has maximum average degree less than $d$.

For every $i \in [N]$, $|V_i| \geq 2b$ since $G[V_i]$ is $b$-linked.
So $2bN \leq |V(G)|$.
This proves the lemma.
\end{proof}

\section{Reducing to graphs of order at most $t^{2.1}$} \label{sec:reduce_to_small_poly}

Recall that we reduced \cref{thm:main} to graphs on at most $t^C$ vertices for some large absolute constant $C \geq 1$ in \cref{reduce_to_poly_size}.
In this section, we further reduce it to graphs on at most $O(t^{2.1})$ vertices.
We exploit the linked subgraphs in \cref{partition_sparser_linked} to show that, for a graph with no subdivision of $K_t$, after setting aside a sparse part and a small fraction of the vertices, the remaining graph has a 3-coloring with clustering at most $t^{2.1}$. Repeating this step on the exceptional set gives the desired reduction.

We first prove two simple lemmas that construct disjoint paths in a union of linked graphs.

\begin{lemma} \label{disjoint_paths_single_linked}
Let $b$ be a positive integer.
Let $G$ be a $b$-linked graph.
Let $\Pi$ be a set of 2-element subsets of $V(G)$ with $|\Pi| \leq b$.
Then there exists a set $\{P_A: A \in \Pi\}$ of pairwise internally disjoint paths such that for every $A \in \Pi$, $P_A$ is between the two elements of $A$ and is disjoint from $\bigcup_{Z \in \Pi}Z-A$.
\end{lemma}

\begin{proof}
If there exists $v \in V(G)$ with $\deg_G(v) \leq 2b-2$, then we can let $s_1=v$, let $t_1$ be a vertex in $V(G)-N_G[v]$, and let $s_2,t_2,s_3,t_3,...,s_b,t_b$ be distinct vertices of $V(G)-\{s_1,t_1\}$ such that $N(v) \subseteq \{s_i,t_i: 2 \leq i \leq b\}$, to show that there exists no path in $G$ from $s_1$ to $t_1$ disjoint from $\{s_i,t_i: 2 \leq i \leq b\}$, contradicting that $G$ is $b$-linked.
So every vertex has degree at least $2b-1$.

Let $S=\bigcup_{Z \in \Pi}Z$.
For every $v \in V(G)$, let $w(v)=|\{A \in \Pi: v \in A\}|$.
Since $|\Pi|\leq b$ and $S \subseteq \bigcup_{A \in \Pi}A$, we know that for every $v \in S$, $1 \leq w(v) \leq b$ and $\sum_{x \in V(G)}w(x) \leq 2b \leq |N_G[v]|$.
Hence we can greedily construct a set $\{S_v: v \in S\}$ of pairwise disjoint subsets of $V(G)$ such that for every $v \in S$, $S_v$ is a subset of $N_G[v]$ with $|S_v|=w(v)$ and $S \cap S_v=\{v\}$. 

For every $v \in S$, assign the vertices of $S_v$ bijectively to the members of $\Pi$ containing $v$.
Since $\sum_{v \in S}|S_v|=\sum_{v \in S}w(v)=2|\Pi| \leq 2b$ and $G$ is $b$-linked, there exist pairwise disjoint paths $P_A^*$, $A \in \Pi$, such that for every $A=\{x,y\} \in \Pi$, $P_A^*$ joins the vertices assigned to $A$ in $S_x$ and $S_y$.
Since $S \subseteq \bigcup_{v \in S}S_v$, we know $V(P_A^*) \cap S \subseteq A$ for every $A \in \Pi$.
For every $A=\{x,y\} \in \Pi$, let $P_A$ be obtained from $P_A^*$ by adding the edge from $x$ to its assigned vertex if they are distinct, and similarly at $y$.
Then $\{P_A: A \in \Pi\}$ is a set of pairwise internally disjoint paths such that for every $A \in \Pi$, $P_A$ is between the two elements of $A$ and is disjoint from $S-A$.
\end{proof}

\begin{lemma} \label{disjoint_paths_many_linked}
Let $N,b_1,b_2,...,b_N$ be positive integers.
Let $G$ be a graph such that $V(G)$ can be partitioned into $N$ sets $V_1,V_2,...,V_N$, where $G[V_i]$ is $b_i$-linked for every $i \in [N]$.
Let $\Pi$ be a set of 2-element subsets of $V(G)$.
For every $A \in \Pi$, let $P_A$ be a path in $G$ between the two elements of $A$.
For every $i \in [N]$, let $D_i = \{v \in V_i: v$ is incident with an edge of $\bigcup_{A \in \Pi}P_A$ between $V_i$ and $\bigcup_{j \in [N]-\{i\}}V_j\}$.
For every $v \in V(G)$, let $w(v)=|\{A \in \Pi: v \in A\}|$. 
If 
    \begin{enumerate}
        \item every edge in $E(G)-\bigcup_{i=1}^NE(G[V_i])$ is contained in at most one path in $\{P_A: A \in \Pi\}$,
        \item $E(\bigcup_{A \in \Pi}P_A)-\bigcup_{i=1}^NE(G[V_i])$ is a matching in $G$, and
        \item $D_i \cap \bigcup_{Z \in \Pi}Z=\emptyset$ and $|D_i|+\sum_{v \in V_i}w(v) \leq 2b_i$ for every $i \in [N]$, 
    \end{enumerate}
then there exists a set $\{P^*_A: A \in \Pi\}$ of pairwise internally disjoint paths in $G$ such that for every $A \in \Pi$, $P^*_A$ is between the two elements of $A$ and is disjoint from $\bigcup_{Z \in \Pi}Z-A$.
\end{lemma}

\begin{proof}
Let $I=\bigcup_{i=1}^NE(G[V_i])$, and let $O=E(G)-I$.
Note that $I$ is the set of edges whose ends are in the same part of the partition $\{V_i: i \in [N]\}$, and $O$ is the set of edges between different parts of the partition $\{V_i: i \in [N]\}$.
Let $S=\bigcup_{Z \in \Pi}Z$.

For every $A \in \Pi$, let $\CC_A$ be the set of the components of $P_A-O$.
Since $E(\bigcup_{A \in \Pi}P_A)-I$ is a matching in $G$ and $D_i \cap S=\emptyset$ for every $i \in [N]$, each member of $\CC_A$, for every $A \in \Pi$, is a path with at least one edge contained in some part of $\{G[V_i]: i \in [N]\}$, with both ends in $S \cup \bigcup_{i=1}^ND_i$.
For every $v \in \bigcup_{i=1}^ND_i$, the unique edge in $E(\bigcup_{A \in \Pi}P_A)-I$ incident with $v$ belongs to exactly one path $P_A$, and $v$ is an end of exactly one component among the components in $\{\CC_A:A\in\Pi\}$.
For every $A \in \Pi$, let $\Pi_A=\{W: W$ is the set of the ends of some path in $\CC_A\}$, so for every $W \in \Pi_A$, $W$ is a 2-element subset of $S \cup \bigcup_{i=1}^ND_i$ and there exists $i_W \in [N]$ such that $W \subseteq V_{i_W}$.
Let $\Pi^*=\bigcup_{A \in \Pi}\Pi_A$.
Thus every vertex in $\bigcup_{i=1}^ND_i$ is contained in exactly one member of $\Pi^*$, and every vertex $v$ in $S$ is contained in exactly $w(v)$ members of $\Pi^*$.

For every $v \in V(G)$, let $w^*(v) = |\{W \in \Pi^*: v \in W\}|$.
So $w^*(v)=1$ for every $v \in \bigcup_{i=1}^{N}D_i$; $w^*(v)=w(v)$ for every $v \in S$; $w^*(v)=0$ for every $v \in V(G)-(S \cup \bigcup_{i=1}^{N}D_i)$.
For every $i \in [N]$, let $\Pi^*_i = \{W \in \Pi^*: W \subseteq V_i\}$; note that $2|\Pi_i^*|=\sum_{v \in V_i}w^*(v) = |D_i|+\sum_{v \in S \cap V_i}w(v) \leq 2b_i$ by the assumption of this lemma.
Hence for every $i \in [N]$, by \cref{disjoint_paths_single_linked}, there exists a set $\{P_W^*: W \in \Pi^*_i\}$ of pairwise internally disjoint paths in $G[V_i]$ such that for every $W \in \Pi^*_i$, $P_W^*$ is between the two elements of $W$ and is disjoint from $(D_i \cup (S \cap V_i))-W$.
Note that there exists a bijection $\iota$ between $\bigcup_{A \in \Pi}\CC_A$ and $\bigcup_{i=1}^N\{P_W^*: W \in \Pi^*_i\}$ such that $P$ and $\iota(P)$ have the same ends for every $P \in \bigcup_{A \in \Pi}\CC_A$.

By the first assumption of this lemma, for every $e \in E(\bigcup_{A \in \Pi}P_A) \cap O$, there exists a unique $A_e \in \Pi$ such that $e \in E(P_{A_e})$.
For every $A \in \Pi$, adding all edges $e$ with $A_e=A$ into $\bigcup_{P \in \CC_A}\iota(P)$ gives a path $P_A^*$ in $G$ between the two elements of $A$ with $E(P_A^*) \cap O = E(P_A) \cap O$.
Hence $\{P^*_A: A \in \Pi\}$ is a set of pairwise internally disjoint paths in $G$ such that for every $A \in \Pi$, $P^*_A$ is between the two elements of $A$ and is disjoint from $S-A$.
\end{proof}

Now we use \cref{disjoint_paths_many_linked} for a graph partitioned into linked subgraphs as in \cref{partition_sparser_linked}. A sufficiently large matching between different parts forces a subdivision of $K_t$, provided that no pair of parts is joined by too many edges of the matching.

\begin{lemma} \label{matching_between_linked}
Let $t,N,b,k,s,r$ be positive integers with $r=\lceil \sqrt s \rceil$ and $2rt \leq b$. 
Let $G$ be a graph that does not contain a subdivision of $K_t$ such that $V(G)$ can be partitioned into $N$ sets $V_1,V_2,...,V_N$, where $|V_i| \leq k$ and $G[V_i]$ is $b$-linked for every $i \in [N]$.
If $M$ is a matching in $G-\bigcup_{i=1}^NE(G[V_i])$ such that for any $1 \leq i < j \leq N$, there are at most $s$ edges in $M$ between $V_i$ and $V_j$, then $|M| \leq 800trNk/b$.
\end{lemma}

\begin{proof}
Suppose to the contrary that $|M|>800trNk/b$.

Let $G_M$ be the graph with $V(G_M)=V(G)$ and $E(G_M)=M$.
Let $Q$ be the multigraph obtained from $G_M$ by identifying each $V_i$ into a vertex $q_i$ and deleting resulting loops but keeping parallel edges.
Since $M$ is a matching in $G$, we know $\deg_Q(q_i) \leq |V_i| \leq k$ for every $i \in [N]$.
So $Q$ is a multigraph of maximum degree at most $k$.
Hence every edge of $Q$ is incident with at most $2k-2$ other edges.
So there exists a coloring $\phi: E(Q) \rightarrow [2k-1]$ of the edges of $Q$ with at most $2k-1$ colors such that no two edges with the same color share an end.

Since $|V_i| \geq 2b$ for every $i \in [N]$, we have $k \geq 2b$.
Let $Q_0$ be the subgraph of $Q$ with $V(Q_0)=V(Q)$ whose edges are those in $\lceil b/2 \rceil$ largest color classes of $\phi$ (including empty classes if necessary).
Since $\phi$ uses at most $2k-1$ colors, we have
\[
|E(Q_0)| \geq \frac{\lceil b/2 \rceil}{2k-1}|M| > \frac{b}{4k}|M| > 200trN = 200tr|V(Q_0)|.
\]
By repeatedly deleting vertices of degree less than $200tr$ from $Q_0$ until no such vertex exists, we obtain a nonempty subgraph $Q'_0$ of $Q_0$ of minimum degree at least $200tr$.

Since for any $1 \leq i < j \leq N$, there are at most $s$ edges in $M$ between $V_i$ and $V_j$, we know that there are at most $s \leq r^2$ parallel edges between any pair of vertices of $Q \supseteq Q'_0$. 
So we can construct a (simple) graph $H$ obtained from $Q'_0$ by splitting each vertex $v$ of $Q'_0$ into $r$ pairwise non-adjacent vertices $v^1,v^2,...,v^r$, and distributing the edges between $q_i$ and $q_j$ in $Q'_0$ (for $1 \leq i < j \leq N$) to edges between $\{q_i^1,q_i^2,...,q_i^r\}$ and $\{q_j^1,q_j^2,...,q_j^r\}$. 
We further choose such $H$ such that $\sum_{x \in V(H)}(\deg_H(x))^2$ is as small as possible.

\medskip

\noindent{\bf Claim 1:} Every vertex of $H$ has degree at least $200t$.

\noindent{\bf Proof of Claim 1:}
Let $v \in V(Q'_0)$.
It suffices to show that $\deg_H(v^i) \geq 200t$ for every $i \in [r]$.

Suppose that there exist $i,j \in [r]$ such that $\deg_H(v^i) \geq \deg_H(v^j)+2$.
Since $H$ is simple, there exists $z \in N_H(v^i)-N_H(v^j)$.
Let $H' = (H-v^iz)+v^jz$.
Then $H'$ is also a simple graph obtained from $Q'_0$ by splitting each vertex into $r$ pairwise non-adjacent vertices, but
\[
\sum_{x \in V(H')}(\deg_{H'}(x))^2-\sum_{x \in V(H)}(\deg_H(x))^2
= -2(\deg_H(v^i)-\deg_H(v^j))+2 < 0,
\]
contradicting the choice of $H$.

So the degrees of $v^1,\ldots,v^r$ differ by at most one. Since their sum is $\deg_{Q'_0}(v) \geq 200tr$, each of them has degree at least $200t$.
$\Box$

\medskip

Since every vertex of $H$ has degree at least $200t$ by Claim 1, \cite[Theorem~1.3]{imm} implies that $H$ contains a strong $K_t$-immersion.
That is, there exist $W=\{w_i: i \in [t]\} \subseteq V(H)$ and a set $\{P_{i,j}: 1 \leq i < j \leq t\}$ of pairwise edge-disjoint paths in $H$ such that for any $1 \leq i < j \leq t$, $P_{i,j}$ is between $w_i$ and $w_j$ and $V(P_{i,j}) \cap W = \{w_i,w_j\}$.

Since $H$ is obtained from $Q'_0$ by splitting vertices, there exists a bijection $\iota_E$ from $E(H)$ to $E(Q'_0) \subseteq M$ such that for any $q_i^aq_j^b \in E(H)$, $\iota_E(q_i^aq_j^b)$ is an edge in $M$ between $V_i$ and $V_j$.

Note that $\Delta(Q_0) \leq \lceil b/2 \rceil$ since $E(Q_0)$ is a union of at most $\lceil b/2 \rceil$ color classes of $\phi$.
So for every $i \in [N]$, there exist at most $2 \cdot \lceil \frac{b}{2} \rceil \leq b+1$ vertices in $V_i$ incident with an edge in the image of $\iota_E$.
Since each $G[V_i]$ is $b$-linked, we know $|V_i| \geq 2b \geq b+1+r$.
So there exists an injection $\iota_V: V(H) \rightarrow V(G)$ such that for every $q_i^j \in V(H)$, $\iota_V(q_i^j)$ is a vertex in $V_i$ not incident with an edge in the image of $\iota_E$. 

\medskip

\noindent{\bf Claim 2:} For any $1 \leq i < j \leq t$, there exists a path $R_{i,j}$ in $G$ between $\iota_V(w_i)$ and $\iota_V(w_j)$ such that $E(R_{i,j}) \cap E(G)-\bigcup_{i=1}^NE(G[V_i]) \subseteq \{\iota_E(e): e \in E(P_{i,j})\} \subseteq M$.

\noindent{\bf Proof of Claim 2:}
Fix $i,j$ with $1 \leq i <j \leq t$.
Note that $\{\iota_E(e): e \in E(P_{i,j})\}$ is a subset of $M$.
For any distinct edges $e,e' \in E(P_{i,j})$ sharing an end, say $q_a^b$ for some $a \in [N]$ and $b \in [r]$, there exists a path in $G[V_a]$ between the end of $\iota_E(e)$ in $V_a$ and the end of $\iota_E(e')$ in $V_a$. 
Similarly, for any edge $e$ of $P_{i,j}$ incident with an end of $P_{i,j}$, say $q_a^b$ for some $a \in [N]$ and $b \in [r]$, there exists a path in $G[V_a]$ from $\iota_V(q_a^b)$ to the end of $\iota_E(e)$ in $V_a$. 
Hence there exists a walk $A_{i,j}$ from $\iota_V(w_i)$ to $\iota_V(w_j)$ such that $E(A_{i,j}) \cap E(G)-\bigcup_{i=1}^NE(G[V_i]) = \{\iota_E(e): e \in E(P_{i,j})\} \subseteq M$.
Therefore, there exists a path $R_{i,j}$ from $\iota_V(w_i)$ to $\iota_V(w_j)$ contained in $A_{i,j}$ such that $E(R_{i,j}) \cap E(G)-\bigcup_{i=1}^NE(G[V_i]) \subseteq \{\iota_E(e): e \in E(P_{i,j})\} \subseteq M$.
$\Box$

\medskip

Let $\Pi=\{\{\iota_V(w_i),\iota_V(w_j)\}: 1 \leq i < j \leq t\}$.
For every $A=\{\iota_V(w_i),\iota_V(w_j)\}$, let $P_A=R_{i,j}$.
For every $i \in [N]$, let $D_i = \{v \in V_i: v$ is incident with an edge of $\bigcup_{A \in \Pi}P_A$ between $V_i$ and $\bigcup_{j \in [N]-\{i\}}V_j\}$.
For every $v \in V(G)$, let $w(v)=|\{A \in \Pi: v \in A\}|$. 

Note that if $e$ is an edge in $E(G)-\bigcup_{i=1}^NE(G[V_i])$ contained in some path in $\{P_A: A \in \Pi\}$, then $e=\iota_E(e') \in M$ for some $e' \in \bigcup_{1 \leq i <j \leq t}E(P_{i,j})$ and hence $e$ belongs to the edge-set of at most one member of $\{P_A: A \in \Pi\}$ since the paths in $\{P_{i,j}: 1 \leq i <j \leq t\}$ are edge-disjoint.
Similarly, $E(\bigcup_{A \in \Pi}P_A)-\bigcup_{i=1}^NE(G[V_i])$ is contained in $M$ and hence is a matching in $G$.

For every $i \in [N]$, every vertex in $D_i$ is incident with an edge in the image of $\iota_E$, but no vertex in the image of $\iota_V$ is incident with an edge in the image of $\iota_E$, so $D_i \cap \bigcup_{A \in \Pi}A = \emptyset$.
For every $i \in [N]$, $|D_i| \leq 2\Delta(Q'_0) \leq 2\Delta(Q_0) \leq 2 \cdot \lceil b/2 \rceil \leq b+1$. 
For every $i \in [N]$, since there are at most $r$ vertices of $H$ corresponding to $V_i$, and each vertex $v \in V_i$ belongs to at most $\Delta(K_t)=t-1$ members of $\Pi$, we know $\sum_{v \in V_i}w(v) \leq r(t-1)$, so $|D_i|+\sum_{v \in V_i}w(v) \leq b+1+r(t-1) \leq b+rt < 2b$.
Hence \cref{disjoint_paths_many_linked} implies that there exists a set $\{P^*_A: A \in \Pi\}$ of pairwise internally disjoint paths in $G$ such that for every $A \in \Pi$, $P^*_A$ is between the two elements of $A$ and is disjoint from $\bigcup_{Z \in \Pi}Z-A$.
This implies that there exists a subdivision of $K_t$ in $G$, where the set of branch vertices is $\{\iota_V(w_i): i \in [t]\}$, a contradiction.
\end{proof}

Now we prove a key step toward reducing \cref{thm:main} to graphs on $t^{2.1}$ vertices.

\begin{lemma} \label{toward_reduce_small_poly}
There exist absolute constants $0<C<1$ and $t_0 \geq 3$ such that for every integer $t \geq t_0$, if $G$ is a graph that does not contain a subdivision of $K_t$, then there exist disjoint subsets $V_0$ and $X$ of $V(G)$ with $\chi(G[V_0]) \leq \frac{t^2}{\log t}+1$ and $|X| \leq t^{-C}|V(G)|$ such that $G-(V_0 \cup X)$ has a 3-coloring of clustering at most $t^{2.1}$.
\end{lemma}

\begin{proof}
Let $C_1 \geq 1$ be the constant $C$ mentioned in \cref{poly_clu_3_minor_deg}.
Let $C_2= 1/(40C_1)$.
Let $C_3 \geq 1$ be the constant $C$ mentioned in \cref{partition_sparser_linked}.
Define $C=C_2/4$.
Define $t_0$ to be an integer larger than the constant $t_0$ mentioned in \cref{partition_sparser_linked}, and sufficiently large that, for every $x \geq t_0$, all the inequalities below hold, including
\[
\frac{x^2}{\log x}>x\log^{61}x,\quad
\left\lfloor\frac{x^2}{4000\log x}\right\rfloor\geq \frac{x^2}{8000\log x}>4x^{2-C_2/2},
\]
\[
800\cdot 2^{22}\cdot 8000^2 C_3 x^{-C_2/2}(\log x)^2(\log\log x)^{22}\leq x^{-C}/2,
\]
and
\[
C_1C_3^{C_1+1}(80\cdot 2^{22})^{C_1}2^{22}x^{2+2C_1C_2}(\log\log x)^{22C_1+22}\leq x^{2.1}.
\]

Let $t \geq t_0$ be an integer, and let $G$ be a graph that does not contain a subdivision of $K_t$.

Let $d=t^2/\log t$, and let $b=\lfloor \frac{d}{4000}\rfloor$.
By the definition of $t_0$, we know $d>t \log^{61}t$.
So by \cref{partition_sparser_linked}, $V(G)$ is a union of $N+1$ pairwise disjoint sets $V_0,V_1,...,V_N$ for some integer $N$ with $0 \leq N \leq \frac{|V(G)|}{2b}$ such that
    \begin{itemize}
        \item $G[V_0]$ has maximum average degree less than $d$, and
        \item for every $i \in [N]$, $G[V_i]$ is $b$-linked and $2b \leq |V_i| \leq C_3t^2(1+\lplus(t^2/d))^{22}$.
    \end{itemize}
Since $G[V_0]$ has maximum average degree less than $d$, we know $\chi(G[V_0]) \leq d+1$.
If $N=0$, take $X=\emptyset$; then $G-V_0$ is empty and the lemma holds. So we may assume $N\geq1$.

Let $s=\lceil t^{2-C_2}\rceil$ and $r=\lceil\sqrt s \rceil$.
So $r \leq 2t^{1-C_2/2}$. 

Let $M$ be a matching in $(G-V_0)-\bigcup_{i=1}^NE(G[V_i])$ such that for any $1 \leq i < j \leq N$, there are at most $s$ edges in $M$ between $V_i$ and $V_j$, and subject to this, $|V(M)|$ is maximal.
By the definition of $t_0$, we know $b \geq \frac{t^2}{8000\log t} > 2rt$.
So \cref{matching_between_linked} implies that 
    \begin{align*}
        |M| & \leq 800trN \cdot \frac{C_3t^2(1+\lplus(t^2/d))^{22}}{b} \\
        & \leq 800t \cdot 2t^{1-C_2/2} \cdot \frac{|V(G)|}{2b} \cdot \frac{2^{22}C_3t^2(\log\log t)^{22}}{b} \\
        & \leq 800\cdot 2^{22}\cdot 8000^2 C_3 t^{-C_2/2}\log^2 t \cdot (\log\log t)^{22} \cdot |V(G)| \\
        & \leq t^{-C}|V(G)|/2.
    \end{align*}
Let $X$ be the ends of the edges in $M$.
Then $|X| \leq t^{-C}|V(G)|$.

So to prove this lemma, it suffices to show $G-(V_0 \cup X)$ has a 3-coloring of clustering at most $t^{2.1}$.

Let $Q$ be the graph with $V(Q)=\{q_i: i \in [N]\}$ and for any distinct vertices $q_i,q_j$, they are adjacent if and only if there exists an edge between $V_i-X$ and $V_j-X$.

For any distinct $i,j \in [N]$, let $M_{i,j}$ be the set of edges in $M$ between $V_i$ and $V_j$.
Note that for every distinct $i,j \in [N]$, if $q_iq_j \in E(Q)$, then $|M_{i,j}|=s$ by the maximality of $M$.

\medskip

\noindent{\bf Claim 1:} $Q$ has maximum degree at most $\frac{C_3t^2(1+\lplus(t^2/d))^{22}}{s}$.

\noindent{\bf Proof of Claim 1:}
If $q_i$ is adjacent to $k$ vertices in $Q$, then there exist $k$ indices $j \in [N]$ such that $|M_{i,j}|=s$; since $M$ is a matching, $sk \leq |V_i| \leq C_3t^2(1+\lplus(t^2/d))^{22}$.
This proves the claim.
$\Box$

\medskip

Let $\theta= \lceil 40t^2/s \rceil$.
Note that $\theta \leq 80t^{C_2}$.

\medskip

\noindent{\bf Claim 2:} $Q$ does not contain $K_\theta$ as a minor.

\noindent{\bf Proof of Claim 2:}
Suppose to the contrary that $Q$ contains $K_\theta$ as a minor. 
Then there exist pairwise disjoint but pairwise adjacent in $Q$ subsets $Y_1,Y_2,...,Y_\theta$ of $V(Q)$ each inducing a connected subgraph of $Q$.
Hence for any $1 \leq  i<j \leq \theta$, there exist $y_{i,j} \in Y_i$ and $y_{j,i} \in Y_j$ such that $y_{i,j}y_{j,i} \in E(Q)$, and we let $Z_{i,j} = M_{\alpha,\beta}$, where $\alpha,\beta$ are the elements of $[N]$ such that $y_{i,j}=q_\alpha$ and $y_{j,i}=q_\beta$.
Let $q=\lceil t/\theta\rceil$. For sufficiently large $t$, $\theta\leq t$, $q\leq 2t/\theta$, and $q^2\leq qt\leq s/20$.
For any $1 \leq i < j \leq \theta$, let $Z_{i,j}^-$ be a subset of $Z_{i,j}$ with $|Z^-_{i,j}|=q^2$, and let $Z=\bigcup_{1 \leq i <j \leq \theta}Z^-_{i,j}$.

For every $i \in [\theta]$, let $y_i \in Y_i$, and let $\alpha_i$ be the element of $[N]$ such that $y_i=q_{\alpha_i}$.
Every $V_\alpha$ is incident with at most $(\theta-1)q^2\leq 2qt\leq s/10$ edges in $Z$.
For every $i \in [\theta]$, choose $U_i \subseteq V_{\alpha_i}$ with $|U_i|=q$ avoiding the ends of $Z$; this is possible since $|V_{\alpha_i}|\geq 2b>s/10+q$.
Let $U$ be a subset of $\bigcup_{i \in [\theta]}U_i$ with $|U|=t$, and let $\Pi$ be the set of all 2-element subsets of $U$.

Note that for every $A=\{u,u'\} \in \Pi$, there exists a path $P_A$ in $G$ between $u$ and $u'$ such that the following hold.
    \begin{itemize}
        \item[(i)] $E(\bigcup_{A \in \Pi}P_A)-\bigcup_{i=1}^NE(G[V_i]) \subseteq M$.
        \item[(ii)] $P_A[V(P_A) \cap V_i]$ is a path with at least one edge for any $i \in [N]$ and $A \in \Pi$ with $V(P_A) \cap V_i \neq \emptyset$.
        \item[(iii)] For every $A=\{u,u'\} \in \Pi$ with $u \in U_i$ and $u' \in U_j$ and $i<j$, we have that $P_A$ is contained in $G[\bigcup_{\alpha \in [N], q_\alpha \in Y_i \cup Y_j}V_\alpha]$ and is a union of a path in $G[\bigcup_{\alpha \in [N], q_\alpha \in Y_i}V_\alpha]$, an edge in $Z^-_{i,j}$, and a path in $G[\bigcup_{\alpha \in [N], q_\alpha \in Y_j}V_\alpha]$.
        \item[(iv)] For every $A=\{u,u'\} \in \Pi$ with $\{u,u'\} \subseteq U_i$ for some $i \in [\theta]$, $P_A$ is contained in $G[\bigcup_{\alpha \in [N], q_\alpha \in Y_i}V_\alpha]$.
        \item[(v)] No edge in $Z$ is contained in at least two members of $\{P_A: A \in \Pi\}$.
        (We can do so since at most $q^2=|Z^-_{i,j}|$ pairs have one vertex in $U_i$ and the other in $U_j$.)
        \item[(vi)] For every $i \in [\theta]$, every edge of $\bigcup_{A \in \Pi}P_A$ in $G[\bigcup_{\alpha \in [N], q_\alpha \in Y_i}V_\alpha]$ between different parts in $\{V_\alpha: \alpha \in [N]\}$ is in $M$, is contained in at most one member of $\{P_A: A \in \Pi\}$, and is not incident with any vertex in $U_i$.
        (We can do so since at most $q(t-1)\leq qt$ pairs have a vertex in $U_i$. For each edge of $Q[Y_i]$, there are $s>qt+t$ edges of $M$ between the corresponding parts, and at most $t$ of these have an end in $U$.)
    \end{itemize}

For every $i \in [N]$, let $D_i = \{v \in V_i: v$ is incident with an edge of $\bigcup_{A \in \Pi}P_A$ between $V_i$ and $\bigcup_{j \in [N]-\{i\}}V_j\}$.
For every $i \in [N]$, since no vertex of $U$ is incident with an edge of $Z$, (iii) and (vi) imply that $D_i\cap U=\emptyset$. By (iii) and (iv), at most $q(t-1)\leq qt$ of the paths $P_A$ meet $V_i$, and by (ii) each contributes at most two vertices to $D_i$. Thus $|D_i|\leq 2qt\leq s/10$.
For every $v \in V(G)$, let $w(v)=|\{A \in \Pi: v \in A\}|$.
By the choice of $U$, for every $i \in [N]$, $\sum_{v \in V_i}w(v)\leq q(t-1)\leq qt\leq s/20$.
So for every $i \in [N]$, $|D_i|+\sum_{v \in V_i}w(v)\leq 3s/20<2b$.
Hence \cref{disjoint_paths_many_linked} implies that there exists a set $\{P^*_A: A \in \Pi\}$ of pairwise internally disjoint paths in $G$ such that for every $A \in \Pi$, $P^*_A$ is between the two elements of $A$ and is disjoint from $\bigcup_{B \in \Pi}B-A$.
So there exists a subdivision of $K_t$ in $G$ with $U$ the set of branch vertices, a contradiction.
$\Box$

\medskip

By Claims 1 and 2, $Q$ is a graph of maximum degree at most $\frac{C_3t^2(1+\lplus(t^2/d))^{22}}{s}$ with no $K_\theta$-minor.
Applying \cref{poly_clu_3_minor_deg} with $\Delta=\lfloor C_3t^2(1+\lplus(t^2/d))^{22}/s\rfloor\geq1$ shows that $Q$ has a 3-coloring with clustering at most $C_1(\theta \cdot \frac{C_3t^2(1+\lplus(t^2/d))^{22}}{s})^{C_1}$.
Replacing each vertex of $Q$ by the corresponding $V_i-X$, we obtain a 3-coloring of $G-(V_0 \cup X)$ with clustering at most 
    \begin{align*}
        & C_1(\theta \cdot \frac{C_3t^2(1+\lplus(t^2/d))^{22}}{s})^{C_1} \cdot C_3t^2(1+\lplus(t^2/d))^{22} \\
        \leq & C_1C_3^{C_1+1}(80\cdot 2^{22})^{C_1}2^{22}t^{2+2C_1C_2}(\log\log t)^{22C_1+22} \leq t^{2.1}.
    \end{align*}
\end{proof}

Now we are ready to reduce \cref{thm:main} to graphs on at most $t^{2.1}$ vertices.

\begin{lemma} \label{reduce_to_small_poly}
There exist absolute constants $C>1$ and $t_0 \geq 3$ such that for every integer $t \geq t_0$, if $G$ does not contain a subdivision of $K_t$, then $\chi(G) \leq C(\chi(\G_{t, \leq t^{2.1}})+\frac{t^2}{\log t})$.
\end{lemma}

\begin{proof}
Let $C_1$ and $t_1$ be the constants $C$ and $t_0$ mentioned in \cref{reduce_to_poly_size}, respectively.
Let $C_2$ and $t_2$ be the constants $C$ and $t_0$ mentioned in \cref{toward_reduce_small_poly}, respectively.
Define $C=18C_1^2/C_2$, and define $t_0=\max\{t_1,t_2\}$.

Let $t \geq t_0$ be an integer, and let $G$ be a graph that does not contain a subdivision of $K_t$.
By \cref{reduce_to_poly_size}, $\chi(G) \leq C_1 \cdot (\chi(\G_{t, \leq t^{C_1}})+\frac{t^2}{\log t})$.

Let $H_0 \in \G_{t, \leq t^{C_1}}$.
For $i \geq 0$, if $H_i$ is defined and $|V(H_i)|>t^{2.1}$, then by \cref{toward_reduce_small_poly}, there exist disjoint subsets $V_{i,0}$ and $X_i$ of $V(H_i)$ with $\chi(H_i[V_{i,0}]) \leq \frac{t^2}{\log t}+1$ and $|X_i| \leq t^{-C_2}|V(H_i)|$ such that $H_i-(V_{i,0} \cup X_i)$ has a 3-coloring with clustering at most $t^{2.1}$, and we let $H_{i+1}=H_i[X_i]$.

Let $k=\lceil C_1/C_2\rceil$. Clearly, $|V(H_i)| \leq t^{-iC_2}|V(H_0)| \leq t^{C_1-iC_2}$ for every defined $i$, by induction on $i$. Thus the process stops after at most $k$ iterations.
Note that $C_1 \geq 100$ and $0<C_2<1$ by definition.
For each iteration let $Y_i=V(H_i)-(V_{i,0}\cup X_i)$. Hence $V(H_0)$ can be partitioned into at most $k$ sets $V_{0,0},V_{1,0},...$, each inducing a subgraph of $H_0$ with chromatic number at most $\frac{t^2}{\log t}+1$, and at most $k$ sets $Y_0,Y_1,...$, each inducing a subgraph of $H_0$ having a 3-coloring with clustering at most $t^{2.1}$, and at most one set $Z$ with $|Z| \leq t^{2.1}$.
It implies that there exists $V_0^* \subseteq V(H_0)$ with $\chi(H_0[V_0^*]) \leq k(\frac{t^2}{\log t}+1)$ such that $H_0-V_0^*$ has a $(3k+1)$-coloring with clustering at most $t^{2.1}$.
Therefore, $\chi(H_0) \leq k(\frac{t^2}{\log t}+1) + (3k+1)\chi(\G_{t, \leq t^{2.1}})$.

Since $C_1/C_2>100$, we have $k\leq 2C_1/C_2$ and $3k+1\leq 4C_1/C_2$. Hence, $\chi(\G_{t, \leq t^{C_1}}) \leq \frac{6C_1}{C_2}(\frac{t^2}{\log t}+1+\chi(\G_{t, \leq t^{2.1}}))$.
So $\chi(G) \leq \frac{18C_1^2}{C_2} \cdot (\frac{t^2}{\log t}+\chi(\G_{t, \leq t^{2.1}}))$.
\end{proof}

\section{Bounding the tree-width} \label{sec:bounding_tw}

The goal of this section is to prove \cref{width_linked_partition}, which bounds the tree-width of a graph $G$ that contains no subdivision of $K_t$ and whose vertices can be partitioned into a small number of highly linked sets. 
It will be applied to the graph $G-V_0$ in \cref{partition_sparser_linked}.

To prove \cref{width_linked_partition}, we need some machinery for concurrent flows and rainbow matchings in graphs in the literature, which will be discussed in \cref{subsec:flows} and \cref{subsec:rainbow_matchings}, respectively.

Those tools will be used to construct a subdivision of $K_t$ to obtain a contradiction.
A subdivision consists of internally disjoint paths between branch vertices.
Concurrent flows provide guidance for how to obtain paths between branch vertices, and rainbow matchings provide matchings between distinct linked subgraphs so that those paths between branch vertices can be chosen to be internally disjoint.

\subsection{Flows} \label{subsec:flows}

We use the following approximate flow-cut theorem for concurrent flows.

\begin{theorem}[{Special case of \cite[Theorem~4.1]{fhl}}] \label{concurrent_flow}
There is an absolute constant $C$ with $0<C \leq 1$ such that for any graph $G$, function $c$ that maps each vertex $v$ of $G$ to a nonnegative real number, a subset $S$ of $V(G)$ with $|S| \geq 2$, and real number $\epsilon>0$, if $\sum_{v \in A \cap B}c(v) \geq \epsilon |S \cap A| \cdot |S \cap B|$ for every separation $(A,B)$ of $G$, then there exists a function $\phi$ that maps each path in $G$ between two distinct vertices in $S$ to a nonnegative real number such that 
    \begin{enumerate}
        \item for any distinct vertices $u,v$ of $S$, $\sum_P \phi(P) \geq C\epsilon/\log |S|$, where the sum is over all paths $P$ in $G$ between $u$ and $v$, and 
        \item for every $v \in V(G)$, $\sum_P \phi(P) \leq c(v)$, where the sum is over all paths $P$ in $G$ between two distinct vertices in $S$ containing $v$ as an internal vertex.
    \end{enumerate}
\end{theorem}

The following lemma shows that fractional flows between given pairs of vertices in $K_N$ yield large multisets of paths between the same pairs, while controlling the number of paths using each edge.

\begin{lemma} \label{rounding_flows}
Let $N$ be a positive integer.
Denote $V(K_N)$ by $[N]$.
Let $\Pi$ be a set of 2-element subsets of $V(K_N)=[N]$.
For every $\{i,j\} \in \Pi$, let $f_{i,j}$ be a function that maps every path in $K_N$ between $i$ and $j$ to a nonnegative real number such that $\sum_P f_{i,j}(P)=r_{i,j}$, where the sum is over all paths in $K_N$ between $i$ and $j$.
If $c$ is a function that maps each edge $e$ of $K_N$ to a nonnegative real number with $\sum_{\{i,j\} \in \Pi}\sum_Pf_{i,j}(P) \leq c(e)$, where the second sum is over all paths in $K_N$ between $i$ and $j$ containing $e$, then for every $\{i,j\} \in \Pi$, there exists a multiset $S_{i,j}$ consisting of at least $r_{i,j}-N^2$ paths in $K_N$ between $i$ and $j$ such that every edge $e$ of $K_N$ belongs to at most $\lfloor c(e) \rfloor$ paths in $\bigcup_{\{\alpha,\beta\} \in \Pi}S_{\alpha,\beta}$. 
\end{lemma}

\begin{proof}
We first fix $\{i,j\} \in \Pi$ and construct the multiset $S_{i,j}$.
Let $D$ be the directed graph obtained from $K_N$ by replacing each edge of $K_N$ by two arcs with opposite directions.
Let ${\mathcal P}$ be the set of all paths in $K_N$ between $i$ and $j$.
For each path $P \in {\mathcal P}$, it gives a directed path $P_D$ in $D$ from $i$ to $j$ by replacing each $uv \in E(P)$ by the arc $(u,v)$ if $P$ visits $i,u,v,j$ in the order listed.
For every arc $(u,v) \in E(D)$, let $x(u,v) = \sum_{P_D}f_{i,j}(P)$, where the sum is over all paths $P$ in $K_N$ between $i$ and $j$ such that $P_D$ contains $(u,v)$.
Note that $x$ is an $i$-$j$-flow in $D$.
Hence we can obtain a set $B$ of directed paths in $D$ and a function $g$ that maps each path in $B$ to a nonnegative real number by repeatedly doing the following operations until there does not exist a directed path in $D$ from $i$ to $j$: pick a directed path $Q$ in the current $D$ from $i$ to $j$, let $g(Q)=\min_{(u,v) \in E(Q)}x(u,v)$, redefine $x(u,v)$ to be $x(u,v)-g(Q)$ for every $(u,v) \in E(Q)$, and then delete every arc $(u',v')$ with $x(u',v')=0$ from $D$.
Note that $|B| \leq N(N-1)$, since $D$ initially has $N(N-1)$ arcs and we delete at least one arc from $D$ whenever we add a path into $B$.
By the maximum-flow-minimum-cut theorem, $\sum_{Q \in B}g(Q)=\sum_{P \in {\mathcal P}}f_{i,j}(P)=r_{i,j}$.
Define $S_{i,j}$ to be the multiset consisting of $\lfloor g(Q) \rfloor$ copies of each $Q \in B$.
So $|S_{i,j}| = \sum_{Q \in B}\lfloor g(Q) \rfloor \geq \sum_{Q \in B}(g(Q)-1) = r_{i,j}-|B| \geq r_{i,j}-N^2$.

Now we show that every edge $e$ of $K_N$ belongs to at most $\lfloor c(e) \rfloor$ paths in $\bigcup_{\{\alpha,\beta\} \in \Pi}S_{\alpha,\beta}$. 
Fix an edge $e$ of $K_N$.
For each $\{\alpha,\beta\}\in\Pi$, the constructed paths have total weight on $e$ at most the sum of the initial flows on its two directed arcs, and rounding down the path weights cannot increase this total.
So the number of paths in $\bigcup_{\{\alpha,\beta\} \in \Pi}S_{\alpha,\beta}$ containing $e$ is at most $\sum_{\{\alpha,\beta\} \in \Pi}\sum_Pf_{\alpha,\beta}(P) \leq c(e)$, where the second sum is over all paths in $K_N$ between $\alpha$ and $\beta$ containing $e$.
And the number of paths in $\bigcup_{\{\alpha,\beta\} \in \Pi}S_{\alpha,\beta}$ containing $e$ is an integer, so it is at most $\lfloor c(e) \rfloor$.
\end{proof}

\subsection{Rainbow matchings} \label{subsec:rainbow_matchings}

We will also need the following theorem for a sufficient condition for the existence of a rainbow matching.

\begin{theorem}[{corollary of the $n=2$ case of \cite[Corollary~1.2]{ah}}] \label{rainbow_matching}
Let $k$ be a positive integer, and let $S_1,S_2,...,S_k$ be (not necessarily distinct) subsets of $E(G)$ for some graph $G$. 
If for every nonempty $I \subseteq [k]$, $\bigcup_{i \in I}S_i$ contains a matching with more than $2(|I|-1)$ edges, then there exist pairwise vertex-disjoint edges $e_1,e_2,...,e_k$ such that $e_i \in S_i$ for every $i \in [k]$. 
\end{theorem}

A {\it fractional matching} in a graph $G$ is a function $f$ that assigns each edge of $G$ a nonnegative real number such that $\sum_{e \ni v}f(e) \leq 1$ for every vertex $v$.

\begin{lemma} \label{mathcing_rainbow_fractional}
Let $G$ be a graph.
Let $k$ be a positive integer, and let $S_1,S_2,...,S_k$ be disjoint subsets of $E(G)$.
If $f$ is a fractional matching in $G$, then $G$ has a matching that contains exactly $\lfloor \sum_{e \in S_i}f(e)/4 \rfloor$ edges in $S_i$ for each $i \in [k]$.
\end{lemma}

\begin{proof}
We may assume that for every $i \in [k]$, $\sum_{e \in S_i}f(e) \geq 4$, since for otherwise we do not require any edge from this $S_i$ in the matching.
For any $i \in [k]$ and $j \in [\lfloor \sum_{e \in S_i}f(e)/4 \rfloor]$, let $S_{i,j}=S_i$.
It suffices to show that there exist pairwise vertex-disjoint edges $e_{i,j} \in S_{i,j}$ for all $i \in [k]$ and $j \in [\lfloor \sum_{e \in S_i}f(e)/4 \rfloor]$.
Indeed, these edges form a matching with exactly $\lfloor \sum_{e \in S_i}f(e)/4 \rfloor$ edges in $S_i$ for each $i$, since $S_1,S_2,...,S_k$ are disjoint.

Suppose that such edges do not exist.
Then \cref{rainbow_matching} implies that there exists $I \subseteq \{(i,j): i \in [k], j \in [\lfloor \sum_{e \in S_i}f(e)/4 \rfloor]\}$ such that every matching in $\bigcup_{(i,j) \in I}S_{i,j}$ contains at most $2(|I|-1)$ edges.
For every $i \in [k]$, let $J_i=\{j \in [\lfloor \sum_{e \in S_i}f(e)/4 \rfloor]: (i,j) \in I\}$.
Then $|J_i| \leq \sum_{e \in S_i}f(e)/4$ for every $i \in [k]$.
So $|I|=\sum_{i \in [k]}|J_i| \leq \sum_{i \in [k], J_i \neq \emptyset}\sum_{e \in S_i}f(e)/4$.
Together with the assumption that $S_1,S_2,...,S_k$ are disjoint, it implies $\sum_{e \in \bigcup_{(i,j) \in I}S_{i,j}}f(e) = \sum_{e \in \bigcup_{i \in [k], J_i \neq \emptyset}S_{i}}f(e) = \sum_{i \in [k], J_i \neq \emptyset}\sum_{e \in S_i}f(e) \geq 4|I|$.

Let $M$ be a maximal matching in $\bigcup_{(i,j) \in I}S_{i,j}$.
Let $V(M)$ be the set of the ends of the edges in $M$.
Since $M$ is a maximal matching, every edge in $\bigcup_{(i,j) \in I}S_{i,j}$ is incident with some vertex in $V(M)$. 
Hence $\sum_{e \in \bigcup_{(i,j) \in I}S_{i,j}}f(e) \leq \sum_{v \in V(M)}\sum_{e \ni v}f(e) \leq \sum_{v \in V(M)}1 = 2|M|$, since $f$ is a fractional matching.
Therefore, $4|I| \leq \sum_{e \in \bigcup_{(i,j) \in I}S_{i,j}}f(e) \leq 2|M|$.
So $M$ is a matching in $\bigcup_{(i,j) \in I}S_{i,j}$ with $|M| \geq 2|I|$, a contradiction.
\end{proof}

\subsection{Bounding the tree-width} \label{subsec:bounding_tw}

Now we are ready to prove the main result in this section.

\begin{lemma} \label{width_linked_partition}
For every real number $C_0 \geq 2$, there exist real numbers $C>0$ and $t_0 \geq 3$ such that for any integer $t \geq t_0$ and real number $d$ with $t^2 \geq d>t \log^{61}t$, if $G$ is a graph that does not contain a subdivision of $K_t$ such that $V(G)$ can be partitioned into $N$ sets $V_1,V_2,...,V_N$ of size at most $C_0t^2(1+\lplus(t^2/d))^{22}$ each inducing a $b$-linked subgraph of $G$ for some integer $1 \leq N \leq t^{1/9}$, where $b=\lfloor \frac{d}{4000} \rfloor$, then $$\tw(G)+1 \leq \frac{CC_0t^4(1+\lplus(t^2/d))^{22}}{b} \cdot \log(2N).$$
\end{lemma}

\begin{proof}
Let $C_0 \geq 2$ be a real number.
Let $C_1$ be the constant $C$ mentioned in \cref{concurrent_flow}.
Define $C=2 \cdot 10^4 C_0/C_1$.
Define $t_0 \geq 3$ to be a real number such that for every $x\geq t_0$, $CC_0x^{2} > 6C_1^{-1}x^{1/9}\log(6x^{1/9})$ and $\log^{61}x > 8000$, and
$$\frac{C_1C}{2400}\left(\frac{x}{3x^{1/9}}\right)^2-x^{2/9}\geq \left(\frac{x}{3x^{1/9}}+1\right)^2.$$ 

Let $t \geq t_0$ be an integer, and let $d$ be a real number with $t^2 \geq d>t \log^{61}t$.
Let $b=\lfloor \frac{d}{4000} \rfloor$.
Let $G$ be a graph that does not contain a subdivision of $K_t$ such that $V(G)$ can be partitioned into $N$ sets $V_1,V_2,...,V_N$ of size at most $C_0t^2(1+\lplus(t^2/d))^{22}$ each inducing a $b$-linked subgraph of $G$ for some integer $1 \leq N \leq t^{1/9}$.
Let $s=C_0t^2(1+\lplus(t^2/d))^{22}$.

Suppose that $\tw(G)+1 > \frac{CC_0t^4(1+\lplus(t^2/d))^{22}}{b} \cdot \log(2N) = Ct^2\frac{s}{b}\log(2N)$.
Let $w=\tw(G)+1$.
Note that $w \geq CC_0 \cdot \frac{t^4}{b} \cdot \log(2N) > CC_0\frac{t^4}{d} \geq CC_0t^{2} \geq \frac{6}{C_1}N \log(6N)$ since $N \leq t^{1/9}$.

By \cref{lean}, there exists a bag $U$ of a lean tree-decomposition of $G$ with $|U|=\tw(G)+1=w$.
Note that $U$ is a well-linked set; namely, for any subsets $U_1$ and $U_2$ of $U$ with $|U_1|=|U_2|$, there exist $|U_1|=|U_2|$ disjoint paths in $G$ between $U_1$ and $U_2$.

Let $g=\lfloor w/(2N)\rfloor$.
So $g \geq \frac{w}{3N}$.

For every $i \in [N]$, let $\ell_i = \lfloor |U \cap V_i|/g \rfloor$, and let $\LL_i$ be a collection of $\ell_i$ pairwise disjoint $g$-element subsets of $U \cap V_i$.
Let $\ell = \sum_{i=1}^N\ell_i$.
Since $\lfloor x\rfloor>x-1$ for every real $x$, we have
$$\ell>\frac{w}{g}-N\geq \frac{w}{2g}\geq N.$$
Also $\ell\leq w/g\leq 3N<t$. In particular,
$$N<\ell\leq 3N<t,\qquad \frac{w}{2}<g\ell\leq w.$$
Note that $g \geq \frac{w}{3N} \geq \frac{2}{C_1}\log(6N) \geq \frac{2}{C_1}\log(2\ell)$.

Let $G^+$ be the graph obtained from $G$, by for every $L \in \bigcup_{i=1}^N \LL_i$, adding a vertex $v_L$ adjacent to all vertices in $L$.

\medskip

\noindent{\bf Claim 1:} There exists a function $\phi$ that maps each path in $G^+$ between two distinct vertices in $V(G^+)-V(G)$ to a nonnegative real number such that 
    \begin{itemize}
        \item[(i)] $\sum_P \phi(P) \geq C_1\frac{g}{\ell\log (2\ell)}$ for any distinct vertices $u,v$ of $V(G^+)-V(G)$, where the sum is over all paths $P$ in $G^+$ between $u$ and $v$, and 
        \item[(ii)] $\sum_P \phi(P) \leq 1$ for every $v \in V(G)$, where the sum is over all paths $P$ in $G^+$ between two distinct vertices in $V(G^+)-V(G)$ containing $v$ as an internal vertex, 
    \end{itemize}

\noindent{\bf Proof of Claim 1:}
For every $v \in V(G^+)$, let $c(v)=1$ for every $v \in V(G)$, and let $c(v)=w$ for every $v \in V(G^+)-V(G)$.
Let $\epsilon=\frac{g}{\ell}$.
Note that $|V(G^+)-V(G)|=\ell$.
Suppose that this claim does not hold.
By \cref{concurrent_flow}, there exists a separation $(A,B)$ of $G^+$ such that $\sum_{v \in A \cap B}c(v) < \epsilon |A \cap (V(G^+)-V(G))| \cdot |B \cap (V(G^+)-V(G))|$.

If $A \cap B \cap (V(G^+)-V(G)) \neq \emptyset$, then $\sum_{v \in A \cap B}c(v) \geq w \geq \epsilon \ell^2 \geq \epsilon |A \cap (V(G^+)-V(G))| \cdot |B \cap (V(G^+)-V(G))|$, a contradiction.
So $A \cap B \cap (V(G^+)-V(G)) = \emptyset$.
Then $(A \cap V(G), B \cap V(G))$ is a separation of $G$ such that for any $C \in \{A,B\}$ and $v_L \in C \cap (V(G^+)-V(G))$, we know $L \subseteq C$.
For every $C \in \{A,B\}$, let $j_C = |C \cap (V(G^+)-V(G))|$, so $|U \cap C| \geq j_Cg$.
Without loss of generality, we may assume $j_A \leq j_B$ by symmetry.
Since $U$ is well-linked, there exist at least $\min\{|U \cap A|, |U \cap B|\} \geq j_Ag$ disjoint paths between $U \cap A$ and $U \cap B$, so $|A \cap B \cap V(G)| \geq j_Ag = j_A\epsilon\ell \geq j_A \epsilon j_B$.
Hence, $\sum_{v \in A \cap B}c(v) = |A \cap B \cap V(G)| \geq \epsilon j_A j_B = \epsilon |A \cap (V(G^+)-V(G))| \cdot |B \cap (V(G^+)-V(G))|$, a contradiction.
$\Box$

\medskip

For every edge $e$ of $G$ between different members of $\{V_i: i \in [N]\}$, let $x(e) = \frac{b}{100s}\sum_P \phi(P)$, where the sum is over all paths $P$ in $G^+$ between two distinct vertices in $V(G^+)-V(G)$ containing $e$; define $x(e)=0$ for other edges $e$ of $G$.

For any $1 \leq i < j \leq N$, let $C_{i,j}$ be the set of edges of $G$ between $V_i$ and $V_j$, and let $C_{j,i}=C_{i,j}$.

\medskip

\noindent{\bf Claim 2:} There exists a matching $M$ in $G$ such that 
    \begin{itemize}
        \item[(iii)] for any $1 \leq i < j \leq N$, $M$ contains exactly $\lfloor \frac{\sum_{e \in C_{i,j}}x(e)}{4} \rfloor$ edges in $C_{i,j}$, and
        \item[(iv)] for every $i \in [N]$, $V_i$ is incident with at most $b/200$ edges in $M$.
    \end{itemize}

\noindent{\bf Proof of Claim 2:}
We first show that the function $x$ is a fractional matching in $G$.
Let $v \in V(G)$.
Note that every path in $G^+$ between two distinct vertices in $V(G^+)-V(G)$ contains at most two edges incident with $v$.
So $\sum_{e \ni v}x(e) \leq 2 \cdot \frac{b}{100s}\sum_P \phi(P)$, where the sum is over all paths in $G^+$ between two distinct vertices in $V(G^+)-V(G)$ containing $v$ as an internal vertex.
By (ii), $\sum_{e \ni v}x(e) \leq 2 \cdot \frac{b}{100s}\sum_P \phi(P) \leq \frac{b}{50s} \leq 1$.

Hence $x$ is a fractional matching in $G$.
Since $C_{i,j}$ (for $1 \leq i < j \leq N$) are disjoint, \cref{mathcing_rainbow_fractional} implies that there exists a matching $M$ in $G$ such that $M$ contains, for any $1 \leq i < j \leq N$, exactly $\lfloor \frac{\sum_{e \in C_{i,j}}x(e)}{4} \rfloor$ edges in $C_{i,j}$.
So (iii) holds.

Recall $\sum_{e \ni u}x(e) \leq \frac{b}{50s}$ for every $u \in V(G)$.
So for every $i \in [N]$, $\sum_{j \in [N]-\{i\}}\sum_{e \in C_{i,j}} x(e) \leq \frac{b}{50s} \cdot |V_i| \leq \frac{b}{50}$, so $M$ contains at most $\sum_{j \in [N]-\{i\}}\lfloor \frac{\sum_{e \in C_{i,j}}x(e)}{4} \rfloor \leq \frac{b}{200}$ edges incident with $V_i$. 
$\Box$

\medskip

Let $Q$ be the graph obtained from $G$ by identifying each $V_i$ into a vertex $q_i$ and deleting resulting loops and parallel edges.
For each $i \in [N]$, map every vertex of $V_i$ and every vertex $v_L$ with $L \in \LL_i$ to $q_i$.
For any path $P$ in $G^+$ from $v_L$ to $v_{L'}$ for some $L \in \LL_i$ and $L' \in \LL_j$ with $1 \leq i < j \leq N$, its image under this map is a walk from $q_i$ to $q_j$ in $Q$ after deleting consecutive repeated vertices; let $P^Q$ be a path in $Q$ between $q_i$ and $q_j$ contained in this walk.
For every path $Z$ in $Q$ with distinct ends, let $\CC(Z)=\{P: P$ is a path in $G^+$ from $v_L$ to $v_{L'}$ for some $L \in \LL_i$ and $L' \in \LL_j$ with $1 \leq i < j \leq N$, such that $P^Q=Z\}$.

\medskip

\noindent{\bf Claim 3:} There exists a collection $\{S_{i,j}: 1 \leq i < j \leq N\}$ of multisets such that for every $1 \leq i < j \leq N$,
    \begin{itemize}
        \item[(v)] $|S_{i,j}| \geq \ell_i\ell_j\lceil \frac{t}{\ell} \rceil^2$, 
        \item[(vi)] every member of $S_{i,j}$ is a path in $Q$ between $q_i$ and $q_j$, and
        \item[(vii)] for every edge $q_aq_b$ of $Q$ with $a<b$, $q_aq_b$ is contained in at most $|M \cap C_{a,b}|$ members of the multiset $\bigcup_{1 \leq \alpha <\beta \leq N}S_{\alpha,\beta}$.
    \end{itemize}

\noindent{\bf Proof of Claim 3:}
Since $Q$ has $N$ vertices, we can assume that $Q$ is a subgraph of $K_N$.
For every path $Z$ in $K_N$ between two distinct vertices that is not a path in $Q$, let $\CC(Z)=\emptyset$.
For any $1 \leq i < j \leq N$, let $f_{i,j}$ be the function that maps every path $Z$ in $K_N$ between $q_i$ and $q_j$ to $f_{i,j}(Z)=\frac{b}{400s} \cdot \sum_{P \in \CC(Z)}\phi(P)$. 
For any $1 \leq i <j \leq N$, let $r_{i,j} = \sum_Zf_{i,j}(Z)$, where the sum is over all paths $Z$ in $K_N$ between $q_i$ and $q_j$.
Note that for every edge $q_iq_j$ of $K_N$ with $i<j$, we know $\sum_{1 \leq \alpha < \beta \leq N}\sum_Z f_{\alpha,\beta}(Z) = \sum_{1 \leq \alpha < \beta \leq N}\sum_Z (\frac{b}{400s} \cdot \sum_{P \in \CC(Z)}\phi(P)) \leq \frac{1}{4}\sum_{e \in C_{i,j}}x(e)$ by the definition of $x$, where the second sum is over all paths $Z$ in $K_N$ containing $q_iq_j$.
For $\ell_i\ell_j=0$, let $S_{i,j}=\emptyset$. By \cref{rounding_flows}, for every $1 \leq i < j \leq N$ with $\ell_i\ell_j>0$, there exists a multiset $S_{i,j}$ consisting of at least $r_{i,j}-N^2$ paths in $K_N$ between $q_i$ and $q_j$ such that every edge $q_aq_b$ of $K_N$, where $a<b$, belongs to at most $\lfloor \frac{1}{4}\sum_{e \in C_{a,b}}x(e) \rfloor$ paths in $\bigcup_{1 \leq \alpha < \beta \leq N}S_{\alpha,\beta}$. 
Note that $\lfloor \frac{1}{4}\sum_{e \in C_{a,b}}x(e) \rfloor = |M \cap C_{a,b}|$ by (iii), and this is zero when $q_aq_b$ is not an edge of $Q$.
Hence (vi) and (vii) hold.

Note that for every $1 \leq i < j \leq N$ with $\ell_i\ell_j>0$, there exist $\ell_i\ell_j$ pairs $\{v_L,v_{L'}\}$ of vertices in $V(G^+)-V(G)$ for $L \in \LL_i$ and $L' \in \LL_j$, so (i) implies that 
    \begin{align*}
        |S_{i,j}| \geq r_{i,j}-N^2 \geq & \ell_i\ell_j \cdot \frac{b}{400s} \cdot C_1\frac{g}{\ell\log (2\ell)}-N^2 \\
        \geq & \ell_i\ell_j \cdot \frac{b}{400s} \cdot C_1\frac{w/(3N)}{\ell\log (2\ell)}-N^2 \\
        \geq & \ell_i\ell_j \cdot \frac{b}{400s} \cdot C_1\frac{(Ct^2(\frac{s}{b})\log(2N))/(3N)}{\ell\log (2\ell)}-N^2 \\
        = & \ell_i\ell_j \cdot \frac{C_1C}{400} \cdot \frac{t^2}{3N\ell} \cdot \frac{\log(2N)}{\log(2\ell)}-N^2 \\
        \geq & \ell_i\ell_j \cdot \frac{C_1C}{400} \cdot \frac{t^2}{3\ell^2} \cdot \frac{1}{2}-t^{2/9} \\
        \geq & \ell_i\ell_j \cdot \lceil \frac{t}{\ell} \rceil^2.
    \end{align*}
The last inequality follows from the choice of $t_0$, since $\ell_i\ell_j\geq1$, $\ell\leq3N\leq3t^{1/9}$, and $\lceil t/\ell\rceil\leq t/\ell+1$.
For $\ell_i\ell_j=0$, (v) holds because $S_{i,j}=\emptyset$. So (v) holds.
$\Box$

\medskip

Let $V(M)$ be the set of ends of edges in $M$.
For any $i \in [N]$, since $G[V_i]$ is $b$-linked, we know $|V_i| \geq 2b$, so (iv) implies that $|V_i - V(M)| \geq 2b-\frac{b}{200} \geq \ell_i \lceil \frac{t}{\ell} \rceil$; let $Z_i^+$ be a subset of $V_i-V(M)$ with $|Z_i^+| = \ell_i \lceil \frac{t}{\ell} \rceil$. 
Let $Z$ be a subset of $\bigcup_{i=1}^NZ_i^+$ of size $t$.
For every $i \in [N]$, let $Z_i=Z \cap V_i$; note that $|Z_i| \leq |Z_i^+| = \ell_i \cdot \lceil \frac{t}{\ell} \rceil$.

Let $\Pi$ be the set of 2-element subsets of $Z$.
For every pair of vertices $u \in Z_i$ and $v \in Z_j$ with $i<j$, choose a separate member of $S_{i,j}$; this is possible by (v), since $|Z_i||Z_j|\leq\ell_i\ell_j\lceil t/\ell\rceil^2$.
By (vii), for each edge $q_aq_b$ of $Q$ we can assign distinct edges of $M\cap C_{a,b}$ to all chosen paths using $q_aq_b$.
For each pair $u\in Z_i$ and $v\in Z_j$ with $i<j$, follow the path in $Q$ assigned to that pair from $q_i$ to $q_j$ and join the corresponding matching edges by paths inside the graphs $G[V_a]$. Join $u$ to the endpoint in $V_i$ of the first matching edge, and $v$ to the endpoint in $V_j$ of the last.
These choices give a path in $G$ from $u$ to $v$.
For a pair in the same $Z_i$, choose a path in $G[V_i]$.
Thus there exists a set $\{P_A: A \in \Pi\}$ of paths in $G$ such that
    \begin{itemize}
        \item[(viii)] for every $A \in \Pi$, $P_A$ is a path between the two vertices in $A$,
        \item[(ix)] for every $A \in \Pi$, $E(P_A)-\bigcup_{\alpha=1}^NE(G[V_\alpha]) \subseteq M$,
        \item[(x)] for every $A=\{u,v\} \in \Pi$ with $\{u,v\} \subseteq V_i$ for some $i \in [N]$, $P_A$ is a path in $G[V_i]$, and
        \item[(xi)] every edge between distinct parts of $\{V_i: i \in [N]\}$ is contained in at most one member of $\{P_A: A \in \Pi\}$. 
    \end{itemize}
Note that (ix) and (xi) imply that $E(\bigcup_{A \in \Pi}P_A)-\bigcup_{i=1}^NE(G[V_i])$ is a matching in $G$.

For every $i \in [N]$, let $D_i = \{v \in V_i: v$ is incident with an edge of $\bigcup_{A \in \Pi}P_A$ between $V_i$ and $\bigcup_{j \in [N]-\{i\}}V_j\}$; note that $D_i \cap \bigcup_{A \in \Pi}A=\emptyset$ by (ix) and the choice of $Z$; and $|D_i| \leq b/200$ by (iv) and (ix).
For every $v \in V(G)$, let $w(v)=|\{A \in \Pi: v \in A\}|$.
For every $i \in [N]$, since $|Z_i| \leq |Z_i^+| = \ell_i \cdot \lceil \frac{t}{\ell} \rceil \leq \frac{|V_i|}{g}\lceil \frac{t}{\ell} \rceil$, we know $\sum_{v \in V_i}w(v) \leq |Z_i|t \leq \frac{2t^2|V_i|}{g\ell} \leq \frac{2t^2s}{g\ell} \leq \frac{2t^2s}{w/2} \leq \frac{b}{20}$. 
Then for every $i \in [N]$, $|D_i|+\sum_{v \in V_i}w(v) \leq \frac{b}{200}+ \frac{b}{20} \leq 2b$.
Hence by (ix), (xi) and \cref{disjoint_paths_many_linked}, there exists a set $\{P^*_A: A \in \Pi\}$ of pairwise internally disjoint paths in $G$ such that for every $A \in \Pi$, $P^*_A$ is between the two elements of $A$ and is disjoint from $\bigcup_{Y \in \Pi}Y-A$.
Therefore, $G$ contains a subdivision of $K_t$ with $Z$ the branch set, a contradiction.
\end{proof}

\section{Reduction to graphs on $t^2 \cdot \polylog (t)$ vertices} \label{sec:reduce_to_polylog}

The goal of this section is to prove \cref{reduce_to_polylog}.
We need the following analog of \cref{lem:size_large_neighbors}, which will be used later when building quasi-tree-partitions.

\begin{lemma} \label{bound_very_large_neighborhood}
There exists an integer $t_0 \geq 3$ such that for any integer $t \geq t_0$, if $G$ is a graph that does not contain a subdivision of $K_t$, then for every $X \subseteq V(G)$, $|N_G^{\ge q+1}(X)|\leq (\log^7t)|X|$, where $q=\lfloor t^2/\log^3 t \rfloor$.
\end{lemma}

\begin{proof}
Let $C \geq 2$ and $t_1 \geq 3$ be the constants $C$ and $t_0$ mentioned in \cref{small_dense}, respectively.
For every $x>0$, let $f(x) = Ct^2(1+\lplus(t^2/x))^{22}$.
Define $t_0 \geq 6+t_1$ to be an integer such that for every $x\geq t_0$, $x/\log^{64}x>1$, $\frac{1}{240000}(x^2/\log^3 x)^2/(Cx^2(1+3\log x)^{22}) \geq 2x$ and $3C \cdot 240000^2\log^6x  \cdot (1+3\log\log x)^{22}+1 \leq \log^7x$.

Let $t \geq t_0$ be an integer, and let $G$ be a graph that does not contain a subdivision of $K_t$.
Note that \cref{small_dense} implies that for every real number $d>t\log^{61}t$, every subgraph $H$ of $G$ with average degree $d$ contains a subgraph on at most $f(d)$ vertices with average degree at least $d/100$.

Let $X \subseteq V(G)$, and let $q=\lfloor t^2/\log^3 t \rfloor$.
Let $b=q+1$.
We may assume $X \neq \emptyset$, for otherwise $|N_G^{\ge q+1}(X)| = 0 = (\log^7t)|X|$ and we are done.

\medskip

\noindent{\bf Claim 1:} $|N_G^{\geq r}(U)|\leq 3t^2b^2/r^2$ for every $U \subseteq V(G)$ with $|U|=b$ and for every real number $r \geq 2t$.

\noindent{\bf Proof of Claim 1:} 
Let $U'$ be the subset of $U$ obtained by putting each vertex in $U$ into $U'$ with probability $2t/r$ independently.
Let $Z = |N_G^{\geq t}(U) \cap N_G^{\geq t}(U')|$. 

Fix $y \in N_G^{\geq r}(U)$.
Let $Y_y = |N_G(y) \cap U'|$.
Note that for every vertex $z$ in $N_G(y) \cap U$, $\PP(z \in U')=2t/r$.
So $\EE[Y_y] =\frac{2t}{r}|N_G(y) \cap U| \geq 2t$.
Hence $\PP(Y_y \leq t) \leq \PP(|Y_y-\EE[Y_y]| \geq \frac{1}{2}\EE[Y_y])$. 
Since $Y_y$ is the sum of the indicators of the events $z\in U'$ over $z\in N_G(y)\cap U$, we have 
    \begin{align*}
        \EE[|Y_y-\EE[Y_y]|^2] = & \EE[Y_y^2] - (\EE[Y_y])^2 \\
        = & (|N_G(y) \cap U| \cdot \frac{2t}{r} + |N_G(y) \cap U| \cdot (|N_G(y) \cap U|-1) (\frac{2t}{r})^2) - (\EE[Y_y])^2 \\
        = & |N_G(y) \cap U| \cdot \frac{2t}{r} - |N_G(y) \cap U| \cdot (\frac{2t}{r})^2 \\
        < & \EE[Y_y].
    \end{align*}
By Markov's inequality, $\PP(y \not \in N_G^{\geq t}(U')) \leq \PP(Y_y \leq t) \leq \PP(|Y_y-\EE[Y_y]| \geq \frac{1}{2}\EE[Y_y]) \leq \frac{\EE[|Y_y-\EE[Y_y]|^2]}{\frac{1}{4}(\EE[Y_y])^2} \leq \frac{4}{\EE[Y_y]} \leq \frac{2}{t}$.

Hence $\EE[Z] \geq (1-\frac{2}{t})|N_G^{\geq r}(U)|$.
On the other hand, by \cref{lem:size_large_neighbors}, we know $\EE[|Z|] \leq \EE[|N_G^{\geq t}(U')|] \leq \EE[\binom{|U'|}{2}] \leq \binom{|U|}{2}(\frac{2t}{r})^2 \leq \frac{2b^2t^2}{r^2}$.
Hence $(1-\frac{2}{t})|N_G^{\geq r}(U)| \leq \EE[Z] \leq \frac{2b^2t^2}{r^2}$.
Since $t \geq 6$, this claim follows.
$\Box$

\medskip

Let $\epsilon=1/240000$ and $r_0=\lceil\epsilon b^2/f(b)\rceil$.
Note that $f(b)\leq Ct^2(1+3\log t)^{22}$, so $r_0 \geq \epsilon (t^2/\log^3 t)^2/(Ct^2(1+3\log t)^{22}) \geq 2t$ by the definition of $t_0$.

For every $y \in N_G^{\geq b}(X)$, let $S_y$ be a subset of $N_G(y) \cap X$ with $|S_y|=b$.
For distinct $y,y' \in N_G^{\geq b}(X)$, let $\psi(y,y') = \max\{|S_y \cap S_{y'}|-r_0,0\}$.

\medskip

\noindent{\bf Claim 2:} For every $y \in N_G^{\geq b}(X)$, $\sum_{y' \in N_G^{\geq b}(X)-\{y\}}\psi(y,y') \leq \frac{3t^2b^2}{r_0}$.

\noindent{\bf Proof of Claim 2:}
Fix $y \in N_G^{\geq b}(X)$.
Note that $\{y' \in N_G^{\geq b}(X)-\{y\}: \psi(y,y') > 0\}$ is the disjoint union of the sets $\{y' \in N_G^{\geq b}(X)-\{y\}: |S_y \cap S_{y'}| = r\}$, denoted by $Z_r$, for $r > r_0$.
For every $r>r_0$, let $Z_r' = \{y' \in N_G^{\geq b}(X)-\{y\}: |S_y \cap S_{y'}| \geq r\}$.
So $\sum_{y'\in N_G^{\geq b}(X)-\{y\}}\psi(y,y') = \sum_{r > r_0}(r-r_0)|Z_r| =\sum_{r > r_0}|Z_r'|$.

For any $r>0$ and $y' \in N_G^{\geq b}(X)-\{y\}$, if $|S_y\cap S_{y'}|\geq r$, then $y' \in N_G^{\geq r}(S_y)$. 
Hence $\sum_{y'\in N_G^{\geq b}(X)-\{y\}}\psi(y,y') =\sum_{r > r_0}|Z_r'| \leq \sum_{r>r_0}|N_G^{\geq r}(S_y)|$.
For every $r>r_0$, since $r>r_0 \geq 2t$, Claim 1 implies that
$$
 \sum_{y'\in N_G^{\geq b}(X)-\{y\}}\psi(y,y') \leq\sum_{r>r_0}|N_G^{\geq r}(S_y)| \leq\sum_{r>r_0}\frac{3t^2b^2}{r^2}\leq \frac{3t^2b^2}{r_0},
$$
as \(\sum_{r>r_0}r^{-2}\le\sum_{r>r_0}\bigl(\frac1{r-1}-\frac1r\bigr)=\frac1{r_0}\).
$\Box$

\medskip

\noindent{\bf Claim 3:} For every $Y \subseteq N_G^{\geq b}(X)$ with $|Y| \geq |X|$, $Y$ contains a vertex $y$ with $\sum_{y'\in Y-\{y\}}\psi(y,y') \geq \epsilon b^2$.

\noindent{\bf Proof of Claim 3:}
Let $H$ be the bipartite graph with the bipartition $\{Y,X\}$ such that for every $y \in Y$, $N_H(y)=S_y$.
Note that $H$ is a subgraph of $G$.
Let $d$ be the average degree of $H$.
So $d = \frac{2b|Y|}{|Y|+|X|}$.
Since $|Y| \geq |X|$, we have $b \leq d \leq 2b$.
Since $d \geq b > t\log^{61}t$, \cref{small_dense} implies that $H$ contains a subgraph $H'$ on at most $f(d)$ vertices with average degree at least $d/100$.
Repeatedly deleting vertices of degree less than $d/200$ in $H'$ leaves a nonempty subgraph $H''$ of minimum degree at least $d/200 \geq b/200$, which has an edge and hence a vertex $y \in Y$. 
Each neighbor $x$ of $y$ in $H''$ lies in $S_y$ and has at least $b/200-1$ neighbors $y' \in Y-\{y\}$ in $H''$; note that $x\in S_y\cap S_{y'}$. 
By counting the number of paths $yxy'$ in $H''$, since $b \geq 400$, we have 
$$
 \sum_{y'\in V(H'') \cap Y-\{y\}}|S_y\cap S_{y'}| \geq \frac{b}{200}\Bigl(\frac{b}{200}-1\Bigr)\ge\frac{b^2}{80000}.
$$
Hence 
$$
 \sum_{y'\in Y-\{y\}}\psi(y,y') \geq \sum_{y'\in V(H'') \cap Y-\{y\}}(|S_y\cap S_{y'}|-r_0) \geq \frac{b^2}{80000} - r_0|V(H'')| \geq \frac{b^2}{80000} - r_0 \cdot f(d).
$$
Since $r_0 \cdot f(d) \leq r_0 \cdot f(b) \leq \epsilon b^2+ f(b) \leq 2\epsilon b^2$, we have $\sum_{y'\in Y-\{y\}}\psi(y,y') \geq \frac{b^2}{80000} - r_0f(d) \geq (\frac{1}{80000}-2\epsilon)b^2 = \epsilon b^2$.
$\Box$

\medskip

Let $k=\lfloor 3t^2/(\epsilon r_0)\rfloor+1$.
Note that $$ k\leq \frac{3t^2f(b)}{\epsilon^2 b^2}+1 \leq \frac{3C}{\epsilon^2}\log^6t \cdot (1+3\log\log t)^{22}+1 \leq \log^7t.$$
Hence it suffices to show $|N_G^{\geq b}(X)| < k|X|$ to prove this lemma.

Suppose to the contrary that $|N_G^{\geq b}(X)| \geq k|X|$.

For every partition $\CC$ of $N_G^{\geq b}(X)$, let $g(\CC)=\sum_{Y \in \CC}\sum_{\{y,y'\} \subseteq Y, y \neq y'}\psi(y,y')$.
Let $\CC$ be a partition of $N_G^{\geq b}(X)$ into $k$ parts such that $g(\CC)$ is as small as possible.
Since $|N_G^{\geq b}(X)| \geq k|X|$, there exists a part $Q_y \in \CC$ with $|Q_y| \geq |X|$; by Claim 3, $Q_y$ contains a vertex $y$ with $\sum_{y'\in Q_y-\{y\}}\psi(y,y') \geq \epsilon b^2$.

Since $N_G^{\geq b}(X)$ is nonempty, $|Q_y|\geq |X|\geq b\geq 400$.
For every $Q \in \CC-\{Q_y\}$, moving $y$ from $Q_y$ to $Q$ creates a partition $\CC'$ such that $g(\CC') = g(\CC)-\sum_{y' \in Q_y-\{y\}}\psi(y,y') + \sum_{y' \in Q}\psi(y,y')$; by the choice of $\CC$, we know $\sum_{y' \in Q_y-\{y\}}\psi(y,y') \leq \sum_{y' \in Q}\psi(y,y')$.
Hence 
    \begin{align*}
        \sum_{y' \in N_G^{\geq b}(X)-\{y\}}\psi(y,y') = & \sum_{y' \in Q_y-\{y\}}\psi(y,y') + \sum_{Q \in \CC-\{Q_y\}}\sum_{y' \in Q}\psi(y,y') \\
        \geq & \sum_{y' \in Q_y-\{y\}}\psi(y,y') + (|\CC|-1)\sum_{y' \in Q_y-\{y\}}\psi(y,y') \\
        = & k\sum_{y' \in Q_y-\{y\}}\psi(y,y').
    \end{align*}
So $\sum_{y' \in Q_y-\{y\}}\psi(y,y') \leq \frac{1}{k} \sum_{y' \in N_G^{\geq b}(X)-\{y\}}\psi(y,y') \leq \frac{3t^2b^2}{kr_0}$ by Claim 2.
But $\frac{3t^2b^2}{kr_0} < \epsilon b^2$ since $k>3t^2/(\epsilon r_0)$, contradicting the choice of $y$.
\end{proof}

\begin{lemma} \label{reduce_to_polylog}
There exist absolute constants $C \geq 1$ and $t_0 \geq 3$ such that for every integer $t \geq t_0$, if $G$ is a graph that does not contain a subdivision of $K_t$, then $\chi(G) \leq C(\chi(\G_{t, \leq t^2\log^{18}t})+\frac{t^2}{\log t})$.
\end{lemma}

\begin{proof}
Let $C_1 \geq 2$ and $t_1 \geq 3$ be the constants $C$ and $t_0$ mentioned in \cref{partition_sparser_linked}, respectively.
Let $C_2 >1$ and $t_2 \geq 3$ be the constants $C$ and $t_0$ mentioned in \cref{reduce_to_small_poly}, respectively.
Let $C_3>0$ and $t_3 \geq 3$ be the real numbers $C$ and $t_0$ mentioned in \cref{width_linked_partition} (taking $C_0=C_1$), respectively.
Let $t_4 \geq 3$ be the integer mentioned in \cref{bound_very_large_neighborhood}.
Let $C_4 = 384000C_1C_3$.
Define $C=102C_2$.
Define $t_0 \geq \max\{51,t_1+t_2+t_3+t_4+C_4\}$ to be an integer such that for every $x \geq t_0$, $x^2/\log x > x\log^{61} x$, $x^2/\log x\geq 8000$, $C_1C_3x^2\log x\geq 1$, $8000x^{0.1}\log x<x^{1/9}$, $(1+\log\log x)^{22}\leq\log x$, $\log x\geq C_4$, and $\frac{2}{\log^{18}x} \cdot C_4x^2\log^{15} x < \frac{x^2}{\log x}$.

Let $t \geq t_0$ be an integer, and let $G$ be a graph that does not contain a subdivision of $K_t$.
By \cref{reduce_to_small_poly}, $\chi(G) \leq C_2(\chi(\G_{t, \leq t^{2.1}})+\frac{t^2}{\log t})$.
So it suffices to bound $\chi(\G_{t, \leq t^{2.1}})$.

Let $G_1$ be a graph on at most $t^{2.1}$ vertices not containing a subdivision of $K_t$.
Let $d=t^2/\log t$, and let $b=\lfloor \frac{d}{4000}\rfloor$.
By \cref{partition_sparser_linked}, $V(G_1)$ is a union of $N+1$ pairwise disjoint sets $V_0,V_1,...,V_N$ for some integer $N$ with $0 \leq N \leq \frac{|V(G_1)|}{2b}$ such that
    \begin{itemize}
        \item $G_1[V_0]$ has maximum average degree less than $d$, and
        \item for every $i \in [N]$, $G_1[V_i]$ is $b$-linked and $2b \leq |V_i| \leq C_1t^2(1+\lplus(t^2/d))^{22}$.
    \end{itemize}
If $N=0$, then $\chi(G_1)\leq\lceil d\rceil$, as desired.  Hence assume $N\geq 1$.  Since $b\geq d/8000$, we have $N \leq \frac{|V(G_1)|}{2b} \leq 8000t^{0.1}\log t < t^{1/9}$.
Let $H = G_1-V_0$.
So \cref{width_linked_partition} implies that $\tw(H)+1 \leq \frac{C_3C_1t^4(1+\lplus(t^2/d))^{22}}{b} \cdot \log(2N)$.
Let $w=\frac{C_3C_1t^4(1+\lplus(t^2/d))^{22}}{b} \cdot \log(2N)$.
Hence $H$ has a tree-decomposition $(T^0,\YY^0)$ whose bags have size at most $w$, and thus whose adhesion is at most $\lfloor w\rfloor$.  Note that $w\geq 1$.

Let $k= \lfloor t^2/\log^3 t \rfloor$.
By \cref{bound_very_large_neighborhood}, for every $X \subseteq V(H)$, $|N_H^{\geq k+1}(X)| \leq (\log^7 t) |X|$.
By \cref{td_to_qtp}, applied with $\gamma=\lceil\log^7t\rceil$, $\eta=\lfloor w\rfloor$, and $S=\emptyset$, there exists a clean $k$-quasi-tree-partition $(T,(X_t: t \in V(T)))$ of $H$ such that for every $z \in V(T)$, there exists $W_z \subseteq X_z$ with $|W_z| \leq 48(\log^{14}t)w$ such that $X_z-W_z$ is a union of subsets of bags of $(T^0,\YY^0)$, where these subsets are pairwise disjoint and non-adjacent in $H$.

Note that $w = \frac{C_3C_1t^4(1+\lplus(t^2/d))^{22}}{b} \cdot \log(2N) \leq 8000C_3C_1t^2(\log t)(1+\log\log t)^{22}\log t \leq \frac{C_4}{48}t^2\log^{3}t$.  Hence $|W_z|\leq C_4t^2\log^{17}t$ for every $z\in V(T)$.
For every $z \in V(T)$, since $(\frac{k}{t^2/\log t})^{10}|W_z| \leq \frac{2}{\log^{20}t} \cdot C_4t^2\log^{17} t < \frac{t^2}{\log t}$, by \cref{forbid_color_small}, $H[W_z]$ is $(10 \cdot \max\{\chi(H[W_z]),\lceil \frac{t^2}{\log t}\rceil\}+k+\lfloor \frac{t^2}{\log t}\rfloor, -k)$-colorable; since $|W_z| \leq C_4t^2\log^{17}t$, we know $H[W_z]$ is $(12(\chi(\G_{t, \leq C_4t^2\log^{17}t}) + \lceil \frac{t^2}{\log t}\rceil), -k)$-colorable.

Note that for every $z \in V(T)$, every component of $H[X_z-W_z]$ is contained in a bag of $(T^0,\YY^0)$ and hence has at most $w \leq C_4t^2\log^{17}t$ vertices.  Applying \cref{forbid_color_small} to each component and reusing the same palette shows that $H[X_z-W_z]$ is $(12(\chi(\G_{t, \leq C_4t^2\log^{17}t}) + \lceil \frac{t^2}{\log t}\rceil), -k)$-colorable.
Hence for every $z \in V(T)$, \cref{forbid_color_partition} implies that $H[X_z]$ is $(24(\chi(\G_{t, \leq C_4t^2\log^{17}t}) + \lceil \frac{t^2}{\log t}\rceil), -k)$-colorable.
By \cref{easy_col_qt}, $\chi(H) \leq 48(\chi(\G_{t, \leq C_4t^2\log^{17}t}) + \lceil \frac{t^2}{\log t}\rceil)$.
So $\chi(G_1) \leq \chi(H)+\chi(G_1[V_0]) \leq 48(\chi(\G_{t, \leq C_4t^2\log^{17}t}) + \lceil \frac{t^2}{\log t}\rceil) + (d+1) \leq 50(\chi(\G_{t, \leq C_4t^2\log^{17}t}) + \lceil \frac{t^2}{\log t}\rceil)$ since $G_1[V_0]$ has maximum average degree at most $d$.

This shows $\chi(\G_{t, \leq t^{2.1}}) \leq 50(\chi(\G_{t, \leq C_4t^2\log^{17}t}) + \lceil \frac{t^2}{\log t}\rceil) \leq 50(\chi(\G_{t, \leq t^2\log^{18}t}) + \lceil \frac{t^2}{\log t}\rceil)$.
Therefore, $\chi(G) \leq C_2(\chi(\G_{t, \leq t^{2.1}})+\frac{t^2}{\log t}) \leq 102C_2(\chi(\G_{t, \leq t^2\log^{18}t}) + \frac{t^2}{\log t})$, since $\lceil d\rceil\leq 2d$.
\end{proof}

\section{Reducing to even smaller graphs} \label{sec:reduce_to_very_small}

In this section, we will strengthen \cref{reduce_to_polylog} to further reduce the graphs to have $t^2\log^\epsilon t$ vertices for some small $\epsilon>0$.

We will use some results about coloring small graphs.
The first one is an upper bound for graphs with no subdivision of $K_t$ in terms of the number of vertices proved by Fox, Lee and Sudakov \cite{fls}.

\begin{theorem}[{\cite[Theorem~1.1]{fls}}] \label{fls_thm}
There exists an absolute constant $C>0$ such that for any integer $n \geq 2$ and graph $G$ on $n$ vertices, $\chi(G) \leq C\frac{\sqrt{n}}{\log n} \cdot \sigma(G)$, where $\sigma(G)$ is the largest integer $t$ such that $G$ contains a subdivision of $K_t$.
\end{theorem}

\begin{theorem}[{\cite[Lemma~4.3]{fls}}]\label{thm:fls-lemma42}
Let $G$ be a graph, and let $z=|E(G)|/\binom{|V(G)|}{2}$.
If $\alpha(G) \leq |V(G)|/2$, $z<10^{-20}$ and $z\log(\frac{1}{z}) \cdot \alpha(G) \leq \frac{\log|V(G)|}{100}$, then $G$ contains a subdivision of $K_t$ for some $t \geq \frac{z^4}{50}|V(G)|^{0.5+1/(40z \cdot \alpha(G))}$.
\end{theorem}

When a graph is small, we can obtain an effective upper bound for the chromatic number by repeatedly peeling off a large stable set.
So we consider lower bounds for the largest size of a stable set.

\begin{lemma}\label{indep}
Let $t \geq 2$ be an integer.
Let $G$ be a graph on at least $10^{24}t^2$ vertices not containing a subdivision of $K_t$.
Let $d$ be a real number with $\log t \leq d \leq 10^3 t^2$.
If $G$ has average degree at most $d$, then $\alpha(G) \geq \frac{|V(G)|}{160d} \cdot \frac{\log t}{1+\log(|V(G)|/d)}$.
\end{lemma}

\begin{proof}
Suppose to the contrary that $\alpha(G) < \frac{|V(G)|}{160d} \cdot \frac{\log t}{1+\log(|V(G)|/d)}$.
So $\alpha(G) \leq \frac{|V(G)|}{160d} \cdot \frac{\log t}{1+\log(|V(G)|/d)} \leq \frac{|V(G)|}{160}$ since $d \geq \log t$.

Let $z=\frac{|E(G)|}{\binom{|V(G)|}{2}}$.
Then $z = \frac{|E(G)|}{\binom{|V(G)|}{2}} \leq \frac{d}{|V(G)|-1} \leq \frac{10^3t^2}{10^{24}t^2-1} < 10^{-20}$.

Since $y\log(1/y)$ is increasing on $(0,1/e)$ and $z<\frac{2d}{|V(G)|}<1/e$, we know $z\log(\frac{1}{z}) \leq \frac{2d}{|V(G)|}\log(\frac{|V(G)|}{2d})$. 
So
$$
 z\log(\frac{1}{z}) \cdot \alpha(G) < \frac{2d}{|V(G)|}\Bigl(1+\log\frac{|V(G)|}{d}\Bigr) \cdot \Bigl(\frac{|V(G)|}{160d} \cdot \frac{\log t}{1+\log(|V(G)|/d)} \Bigr)=\frac{\log t}{80} \leq \frac{\log|V(G)|}{160}.
$$
By \cref{thm:fls-lemma42}, $G$ contains a subdivision of $K_r$ for some $r \geq \frac{z^4}{50}|V(G)|^{0.5+1/(40z \cdot \alpha(G))}$.

Since $z\log(\frac{1}{z}) \cdot \alpha(G) < \frac{\log|V(G)|}{160}$, we know $\frac{1}{z} < |V(G)|^{1/(160z \cdot \alpha(G))}$, so $z^4|V(G)|^{1/(40z \cdot \alpha(G))} \geq 1$.
Therefore, $r \geq \frac{z^4}{50}|V(G)|^{0.5+1/(40z \cdot \alpha(G))} \geq \frac{\sqrt{|V(G)|}}{50} > t$, a contradiction.
\end{proof}

Now we can prove an upper bound for the chromatic number in terms of the number of vertices by repeatedly peeling off large stable sets.

\begin{lemma} \label{peel}
There exists an absolute constant $C>0$ such that for any integer $t \geq 2$ and real number $d>\log t$, if $G$ is a graph with maximum average degree at most $d$ not containing a subdivision of $K_t$, then $\chi(G) \leq C\bigl(\frac{d}{\log t}(1+\lplus(\frac{|V(G)|}{d}))^2+\frac{t^2}{\log t}\bigr)$.
\end{lemma}

\begin{proof}
Let $C_1>0$ be the constant $C$ mentioned in \cref{fls_thm}.
Let $C_2=10^{13}C_1+1$.
Define $C=2560C_2$.

Let $t \geq 2$ be an integer, and let $d>\log t$ be a real number.
Let $G$ be a graph with maximum average degree at most $d$ not containing a subdivision of $K_t$.
Every graph with no subdivision of $K_t$ has maximum average degree less than $40\binom t2$: otherwise \cref{tw_linked} gives a $\binom t2$-linked subgraph, which contains a subdivision of $K_t$ by \cref{disjoint_paths_single_linked}. Let $d'=\min\{d,10^3t^2\}$. Then $\log t<d'\leq 10^3t^2$, and $G$ has maximum average degree at most $d'$. For $0<u\leq v$ and $n\geq0$, a derivative calculation gives $u(1+\lplus(n/u))^2\leq 2v(1+\lplus(n/v))^2$. Thus it suffices to prove the bound with $d'$ in place of $d$ and constant $1280C_2$; we write $d$ for $d'$ in the rest of the proof.

\medskip

\noindent{\bf Claim 1:} For every $U \subseteq V(G)$ with $|U| \geq 10^{25}t^2$, there exists $U' \subseteq U$ with $|U'| \leq |U|/2$ such that $\chi(G[U-U']) \leq \frac{640d}{\log t}\log\frac{|V(G)|}{d}$.

\noindent{\bf Proof of Claim 1:} 
Fix $U \subseteq V(G)$ with $|U| \geq 10^{25}t^2$.

Let $U_0=U$.
For $i \geq 0$, if $U_i$ is defined and $|U_i| \geq |U|/2 \geq 10^{24}t^2$, use \cref{indep} to choose a stable set $S_i$ of $G[U_i]$ with $|S_i| \geq \frac{|U_i|}{160d} \cdot \frac{\log t}{1+\log(|U_i|/d)}$ and set $U_{i+1}=U_i-S_i$.
Let $i^*$ be the largest integer $i$ such that $U_i$ is defined.
Let $U'=U_{i^*}$.
By the definition of $i^*$, we know $|U'|<|U|/2$.
Since $U-U' = \bigcup_{j=0}^{i^*-1}S_j$ and we can use $i^*$ colors to color $S_0,S_1,...,S_{i^*-1}$, so it suffices to show $i^* \leq \frac{640d}{\log t}\log\frac{|V(G)|}{d}$.

Note that the function $\frac{x}{(1+\log(x/d))}$ is increasing when $x \geq d$.
So for every $0 \leq i \leq i^*-1$, $|S_i| \geq \frac{|U_i|}{160d} \cdot \frac{\log t}{1+\log(|U_i|/d)} \geq \frac{|U|/2}{160d} \cdot \frac{\log t}{1+\log(|U|/(2d))}$ since $|U_i| \geq |U|/2$.
Since $|U_{i^*-1}| \geq |U|/2$, we know $(i^*-1) \cdot \frac{|U|/2}{160d} \cdot \frac{\log t}{1+\log(|U|/(2d))} \leq \frac{|U|}{2}$.
Hence $i^* \leq \frac{160d}{\log t}(1+\log(|U|/(2d)))+1 \leq \frac{640d}{\log t}\log\frac{|V(G)|}{d}$.
$\Box$

\medskip

Let $V_0=V(G)$.
For every $i \geq 0$, if $V_i$ is defined and $|V_i| \geq 10^{25}t^2$, then Claim 1 implies that there exists $V_{i+1} \subseteq V_i$ with $|V_{i+1}| \leq |V_i|/2$ such that $\chi(G[V_i-V_{i+1}]) \leq \frac{640d}{\log t}\log\frac{|V(G)|}{d}$.
Let $i^*$ be the largest integer such that $V_{i^*}$ is defined.
So $|V_{i^*}| \leq 10^{25}t^2$.

\medskip

\noindent{\bf Claim 2:} $\chi(G[V_{i^*}]) \leq C_2\frac{t^2}{\log t}$.

\noindent{\bf Proof of Claim 2:} 
If $|V_{i^*}| \leq t$, then $\chi(G[V_{i^*}]) \leq t$ and we are done.
So we may assume $|V_{i^*}|>t$.
By \cref{fls_thm}, $\chi(G[V_{i^*}]) \leq C_1\frac{\sqrt{|V_{i^*}|}}{\log|V_{i^*}|} \cdot (t-1) \leq C_1t \cdot \frac{10^{13}t}{\log t} \leq C_2\frac{t^2}{\log t}$.
$\Box$

\medskip

By Claim 2, we know $\chi(G) \leq \frac{640d}{\log t}\log\frac{|V(G)|}{d} \cdot i^* + C_2\frac{t^2}{\log t}$.
If $i^*=0$, then $G=G[V_{i^*}]$, so $\chi(G) \leq C_2\frac{t^2}{\log t}$, and we are done.
So we may assume $i^* \geq 1$.
Hence $V_{i^*-1}$ is defined and $|V_{i^*-1}| \geq 10^{25}t^2$.
So $10^{25}t^2 \leq |V_{i^*-1}| \leq |V_0|/2^{i^*-1}$.
Hence $i^*-1 \leq 2 \log\frac{|V_0|}{10^{25}t^2} \leq 2\log\frac{|V(G)|}{d}$.
Therefore, $\chi(G) \leq \frac{640d}{\log t}\log\frac{|V(G)|}{d} \cdot 2(1+\log\frac{|V(G)|}{d}) + C_2\frac{t^2}{\log t} \leq 1280C_2(\frac{d}{\log t} \cdot (1+\log\frac{|V(G)|}{d})^2+\frac{t^2}{\log t})$.
\end{proof}
 
We now prove the key step in the final reduction to graphs on $t^2\log^\epsilon t$ vertices.

\begin{lemma} \label{reduction_final_prep}
For every $\epsilon>0$, there exist an integer $t_0 \geq 3$ and a function $f_\epsilon: {\mathbb R} \rightarrow {\mathbb R}$ such that for any integer $t \geq t_0$ and real number $\eta$ with $0< \eta \leq 18$, if $G$ is a graph on at most $t^2\log^\eta t$ vertices not containing a subdivision of $K_t$, then $\chi(G) \leq f_\epsilon(\eta) \cdot (\chi(\G_{t, \leq t^2\log^\epsilon t})+\frac{t^2}{\log t})$.
\end{lemma}

\begin{proof}
Let $\epsilon>0$.
Let $C_1\geq 2$ and $t_1 \geq 3$ be the real numbers $C$ and $t_0$ mentioned in \cref{partition_sparser_linked}, respectively.
Let $C_2>0$ and $t_2 \geq 3$ be the real numbers $C$ and $t_0$ mentioned in \cref{width_linked_partition} (taking $C_0=C_1$), respectively.
Let $C_3>0$ be the real number $C$ mentioned in \cref{peel}. 
Define $t_0 \geq t_1+t_2$ to be an integer such that for every $x\geq t_0$, $x>(\log^{61}x) \cdot (\log\log x)^2$ and $4000(\log^{18}x) (\log\log x)^2<x^{1/9}$ and $x^2/(\log\log x)^2>4000$ and $8000C_2C_1(1+2\log\log\log x)^{22} \log(8000(\log^{18}x)(\log\log x)^2) \leq (\log\log x)^2$ and $(\log\log x)^4 \leq \log^{\epsilon/2}x$, and $\log\log x\geq1$.
For every $x \leq \epsilon$, define $f_\epsilon(x)=1$; for every $x>\epsilon$, define $f_\epsilon(x) = f_\epsilon(x-\frac{\epsilon}{2})+1+500C_3$.

Let $t \geq t_0$ be an integer, and let $\eta>0$ be a real number with $\eta \leq 18$.
Let $G$ be a graph on at most $t^2\log^\eta t$ vertices not containing a subdivision of $K_t$.
We shall prove $\chi(G) \leq f_\epsilon(\eta) \cdot (\chi(\G_{t, \leq t^2\log^\epsilon t})+\frac{t^2}{\log t})$ by induction on $\lceil 2\eta/\epsilon \rceil$.

When $\eta \leq \epsilon$, we know $G \in \G_{t, \leq t^2\log^\epsilon t}$, so $\chi(G) \leq \chi(\G_{t, \leq t^2\log^\epsilon t}) \leq f_\epsilon(\eta) \cdot \chi(\G_{t, \leq t^2\log^\epsilon t})$.
So we may assume $\eta>\epsilon$, and the lemma holds when $\lceil 2\eta/\epsilon \rceil$ is smaller. 

Let $d=\frac{t^2}{(\log\log t)^2}$.
Note that $d > t\log^{61}t$.
Let $b=\lfloor \frac{d}{4000}\rfloor$, so $b\geq d/8000$.
By \cref{partition_sparser_linked}, $V(G)$ is a union of $N+1$ pairwise disjoint sets $V_0,V_1,...,V_N$ for some integer $N$ with $0 \leq N \leq \frac{|V(G)|}{2b}$ such that
    \begin{itemize}
        \item[(i)] $G[V_0]$ has maximum average degree less than $d$, and
        \item[(ii)] for every $i \in [N]$, $G[V_i]$ is $b$-linked and $2b \leq |V_i| \leq C_1t^2(1+\lplus(t^2/d))^{22}$.
    \end{itemize}
Note that $N \leq \frac{|V(G)|}{2b} \leq \frac{4000t^2 \log^\eta t}{t^2/(\log\log t)^2} \leq 4000(\log^{18}t) (\log\log t)^2<t^{1/9}$.

Let $H=G-V_0$.
If $N=0$, then $H$ is empty and the bound on $\chi(H)$ below is immediate. Suppose $N\geq 1$. Since $t^2 \geq d > t\log^{61}t$, \cref{width_linked_partition} implies $\tw(H)+1 \leq \frac{C_2C_1t^4(1+\lplus(t^2/d))^{22}}{b} \cdot \log(2N) \leq 8000C_2C_1 t^2(\log\log t)^2(1+2\log\log\log t)^{22} \log(8000(\log^{18}t)(\log\log t)^2) \leq t^2(\log\log t)^4$.

Let $w=t^2(\log\log t)^4$.
Let $(T,(X_t: t \in V(T)))$ be a tree-decomposition of $H$ with bags of size at most $w$.
Taking $k=\lceil \log^{\epsilon/2}t \rceil$ and $S=V(H)$ in \cref{easy_td_sep}, we obtain $B \subseteq V(T)$ with $|B| \leq \lceil k \rceil-1 \leq \log^{\epsilon/2}t$ such that every component of $H-\bigcup_{t \in B}X_t$ contains at most $|V(H)|/k \leq t^2 \log^{\eta-\epsilon/2}t$ vertices.

Note that $\lceil 2(\eta-\epsilon/2)/\epsilon \rceil = \lceil 2\eta/\epsilon \rceil-1$.
By the inductive hypothesis, every component of $H-\bigcup_{t \in B}X_t$ (and hence $H-\bigcup_{t \in B}X_t$) has chromatic number at most $f_\epsilon(\eta-\frac{\epsilon}{2}) \cdot (\chi(\G_{t, \leq t^2\log^\epsilon t})+\frac{t^2}{\log t})$.
Since $|\bigcup_{t \in B}X_t| \leq |B|w \leq (\log^{\epsilon/2}t) \cdot t^2(\log\log t)^4 \leq t^2\log^{\epsilon}t$, we know $\chi(H[\bigcup_{t \in B}X_t]) \leq \chi(\G_{t, \leq t^2\log^\epsilon t})$.
Hence $\chi(H) \leq f_\epsilon(\eta-\frac{\epsilon}{2}) \cdot (\chi(\G_{t, \leq t^2\log^\epsilon t})+\frac{t^2}{\log t}) + \chi(\G_{t, \leq t^2\log^\epsilon t}) \leq (1+f_\epsilon(\eta-\frac{\epsilon}{2}))\cdot (\chi(\G_{t, \leq t^2\log^\epsilon t})+\frac{t^2}{\log t})$.

By (i), \cref{peel} implies $\chi(G[V_0]) \leq C_3\bigl(\frac{d}{\log t}(1+\lplus(\frac{|V_0|}{d}))^2+\frac{t^2}{\log t}\bigr) \leq C_3\bigl(\frac{t^2}{(\log\log t)^2\log t}(1+\lplus(\frac{t^2\log^{18} t}{t^2/(\log\log t)^2}))^2+\frac{t^2}{\log t}\bigr) \leq C_3\bigl(\frac{t^2}{(\log\log t)^2\log t}(1+20\log\log t)^2+\frac{t^2}{\log t}\bigr) \leq 500C_3\cdot \frac{t^2}{\log t}$.

Therefore, $\chi(G) \leq \chi(G[V_0])+\chi(H) \leq 500C_3\cdot \frac{t^2}{\log t} + (1+f_\epsilon(\eta-\frac{\epsilon}{2}))\cdot (\chi(\G_{t, \leq t^2\log^\epsilon t})+\frac{t^2}{\log t}) \leq (500C_3+1+f_\epsilon(\eta-\frac{\epsilon}{2}))(\chi(\G_{t, \leq t^2\log^\epsilon t})+\frac{t^2}{\log t}) = f_\epsilon(\eta)\cdot (\chi(\G_{t, \leq t^2\log^\epsilon t})+\frac{t^2}{\log t})$.
\end{proof}

Finally, we prove \cref{reduction_final_outline}.

\begin{lemma} \label{reduction_final}
For every $\epsilon>0$, there exist real numbers $C \geq 2$ and $t_0 \geq 3$ such that for every integer $t \geq t_0$, if $G$ is a graph that does not contain a subdivision of $K_t$, then $\chi(G) \leq C \cdot (\chi(\G_{t, \leq t^2\log^\epsilon t})+\frac{t^2}{\log t})$.
\end{lemma}

\begin{proof}
Let $\epsilon>0$.
Let $C_1 \geq 1$ and $t_1 \geq 3$ be the real numbers $C$ and $t_0$ mentioned in \cref{reduce_to_polylog}, respectively.
Let $C_2 \geq 1$ and $t_2 \geq 3$ be the real numbers $f_\epsilon(18)$ and $t_0$ mentioned in \cref{reduction_final_prep}, respectively.
Define $C=C_1(C_2+1)$ and $t_0=t_1+t_2$.

Let $t \geq t_0$ be an integer, and let $G$ be a graph that does not contain a subdivision of $K_t$.
By \cref{reduce_to_polylog}, $\chi(G) \leq C_1(\chi(\G_{t, \leq t^2\log^{18}t})+\frac{t^2}{\log t})$.
By \cref{reduction_final_prep}, $\chi(\G_{t, \leq t^2\log^{18}t}) \leq C_2 \cdot (\chi(\G_{t, \leq t^2\log^\epsilon t})+\frac{t^2}{\log t})$.
Hence $\chi(G) \leq (C_1(C_2+1))(\chi(\G_{t, \leq t^2\log^\epsilon t})+\frac{t^2}{\log t})$.
\end{proof}

\section{Refining a partition} \label{sec:refining_partition}

The goal of this section is to prove \cref{refined_partition}, which further refines the partition given by \cref{partition_sparser_linked} when the graph is small.
Roughly speaking, it partitions each highly linked subgraph in \cref{partition_sparser_linked} into parts such that each part has a ``small'' set that includes the ``majority'' of the neighbors outside the highly linked subgraph of vertices in this part, and every large subset of a part in the partition has a large stable set.
Such a partition allows us to color the graph in the next section.

We will prove the key lemma that controls those neighbors in \cref{subsec:control_outside_neighbors}, which will be repeatedly used to prove \cref{refined_partition} in \cref{subsec:finer_partition}.

\subsection{Outside neighbors of vertices in a linked subgraph} \label{subsec:control_outside_neighbors}

The goal of this section is to prove \cref{outside_neighborhood_cover}, which roughly states that if $G$ does not contain a subdivision of $K_t$, and $H$ is a highly linked induced subgraph of $G$, then for every ``large'' $S \subseteq V(H)$, there exist $S' \subseteq S$ with $|S'|=\Omega(|S|)$ and a ``small'' set such that for each vertex $v$ in $S'$, the neighbors of $v$ outside $V(H)$ are mostly contained in this small set.

\begin{lemma} \label{linked_set_matching}
Let $t \geq 2$ be an integer, and let $G$ be a graph that does not contain a subdivision of $K_t$.
Let $b \geq t+1$ be an integer, and let $L \subseteq V(G)$ such that $G[L]$ is $b$-linked.
Let $Y \subseteq V(G)-L$, and let $T \subseteq L$ with $|T|=t$.
Let $H$ be the bipartite graph with a bipartition $\{Y,E(\overline{G[T]})\}$ such that for any $\{u,v\} \in E(\overline{G[T]})$ and $y \in Y$, $\{u,v\}$ and $y$ are adjacent in $H$ if and only if $y \in N_G(u) \cap N_G(v)$.
Then the following statements hold.
    \begin{enumerate}
        \item Let $M$ be a maximal matching in $H$, and let $W = \{\{u,v\} \in E(\overline{G[T]}): \{u,v\}$ is not saturated by $M\}$.
        Then $|W| > b/2$, and $$|\bigcup_{\{u,v\} \in W}(Y \cap N_G(u) \cap N_G(v))| \leq |E(\overline{G[T]})|.$$
        \item $|E(\overline{G[T]})| > b/2$. 
    \end{enumerate}
\end{lemma}

\begin{proof}
Since $W \subseteq E(\overline{G[T]})$, we know $|E(\overline{G[T]})| \geq |W|$.
So Statement 2 follows from Statement 1.
Hence it suffices to prove Statement 1.

For every $\{u,v\} \in W$, if there exists $y \in Y \cap N_G(u) \cap N_G(v)$ not incident with $M$, then $M \cup y\{u,v\}$ is a matching in $H$ strictly containing $M$, contradicting the maximality of $M$.
So for every $\{u,v\} \in W$, every vertex in $Y \cap N_G(u) \cap N_G(v)$ is saturated by $M$.
Hence every vertex in $\bigcup_{\{u,v\} \in W}(Y \cap N_G(u) \cap N_G(v))$ is saturated by $M$, so $|\bigcup_{\{u,v\} \in W}(Y \cap N_G(u) \cap N_G(v))| \leq |M|$.
Since $E(\overline{G[T]})$ is a part of the bipartition of $H$, we know $|M| \leq |E(\overline{G[T]})|$.
This shows $|\bigcup_{\{u,v\} \in W}(Y \cap N_G(u) \cap N_G(v))| \leq |E(\overline{G[T]})|$.

Now we show $|W|>b/2$.
Suppose to the contrary that $|W| \leq b/2$.

Let $S = \bigcup_{A \in W}A$.
Let $W'$ be a set of $\lceil \frac{|T-S|}{2} \rceil$ 2-element subsets of $T$ such that every vertex of $T-S$ belongs to at least one member of $W'$.
Let $\Pi=W \cup W'$.

For every $v \in L$, let $w(v)=|\{A \in \Pi: v \in A\}|$.
Then $\sum_{v \in L}w(v) = 2|W|+2|W'| \leq b+2\lceil \frac{|T-S|}{2} \rceil \leq b+|T-S|+1 \leq b+t+1 \leq 2b$.
Since $G[L]$ is $b$-linked and $b \geq 1$, we know that for every $A \in \Pi$, there exists a path in $G[L]$ between the two vertices in $A$.
By taking $(N,b_1,V_1,G)=(1,b,L,G[L])$ in \cref{disjoint_paths_many_linked}, we know that there exists a set $\{P^*_A: A \in \Pi\}$ of pairwise internally disjoint paths in $G[L]$ such that for every $A \in \Pi$, $P^*_A$ is between the two elements of $A$ and is disjoint from $\bigcup_{Z \in \Pi}Z-A$.
Hence there exists a subdivision of $K_t$ in $G$ with branch set $T$ such that for any distinct $u,v \in T$ with $uv \not \in E(G[T])$, the path in the subdivision between $u$ and $v$ is $P^*_{\{u,v\}}$ if $\{u,v\} \in W$, and is the path $uy_{u,v}v$ if $\{u,v\} \not \in W$, where $y_{u,v}$ is the vertex in $Y \subseteq V(G)-L$ matched to $\{u,v\}$ by $M$ in $H$.
It contradicts the assumption that $G$ does not contain a subdivision of $K_t$.
This proves Statement 1.
\end{proof}

\begin{lemma} \label{random_subgraph_density}
Let $G$ be a graph on at least $2t$ vertices for some integer $t \geq 2$, and let $\gamma>0$ be a real number with $|E(G)| \leq \frac{\gamma}{26}\binom{|V(G)|}{2}$. 
If $T$ is a uniformly random $t$-element subset of $V(G)$, then
$$
 \PP\Bigl(|E(G[T])| \geq \gamma \tbinom t2\Bigr) \leq e^{-\gamma t/3}.
$$
\end{lemma}

\begin{proof}
Let $k=\lfloor t/2\rfloor$.
We may consider a uniformly random $t$-element subset $T$ as a uniformly random sequence $x_1,\dots,x_t$ of distinct elements of $V(G)$ since the order of its elements is uniform. 
For every $i \in [k]$, let $\iota_i=1$ if $x_{2i-1}x_{2i} \in E(G)$, and let $\iota_i=0$ otherwise. 
Let $X=\iota_1+\dots+\iota_k$ and $d_T=|E(G[T])|/\binom{t}{2}$. 
Given $T$, the order of its elements is uniform, so $\EE[X| T] = \sum_{i=1}^k\EE[\iota_i|T]=kd_T$. 
By Jensen's inequality, $e^{2kd_T} \leq \EE[e^{2X}|T]$, so $\EE[e^{2kd_T}] = \EE[\EE[e^{2kd_T}]] \leq \EE[\EE[e^{2X}|T]] = \EE[e^{2X}]$.

Given $x_1,\dots,x_{2i-2}$, the pair $x_{2i-1}x_{2i}$ is uniform among the pairs of $V(G)-\{x_1,\dots,x_{2i-2}\}$, so $\PP(x_{2i-1}x_{2i} \in E(G)|x_1,\dots,x_{2i-2}) \leq \frac{|E(G)|}{\binom{|V(G)|-(2i-2)}{2}} \leq \frac{|E(G)|}{\binom{|V(G)|-t+2}{2}} \leq \frac{\frac{\gamma}{26}\binom{|V(G)|}{2}}{\binom{|V(G)|}{2}/4} = \frac{2\gamma}{13}$ since $|V(G)| \geq 2t$ and $|E(G)| \leq \frac{\gamma}{26}\binom{|V(G)|}{2}$.
Hence $\EE[e^{2\iota_i}\mid x_1,\dots,x_{2i-2}] \leq 1+2(e^2-1)\gamma/13 \leq 1+\gamma \leq e^\gamma$. 
Since $\iota_1,\dots,\iota_{i-1}$ are determined by $x_1,\dots,x_{2i-2}$, applying this bound for $i=k,k-1,\dots,1$ shows that $\EE[e^{2X}] \leq e^{\gamma k}$. 
Finally, since $k\ge t/3$, Markov's inequality implies
$$
 \PP(d_T \geq \gamma) \leq e^{-2k\gamma}\,\EE[e^{2kd_T}] \leq e^{-\gamma k} \leq e^{-\gamma t/3}.
$$
\end{proof}

\begin{lemma} \label{small_set_cover_many_neighbors}
Let $t \geq 2$ be an integer, and let $G$ be a graph that does not contain a subdivision of $K_t$.
Let $b \geq t+1$ be an integer, and let $L \subseteq V(G)$ such that $G[L]$ is $b$-linked.
Let $Y \subseteq V(G)-L$, and let $S \subseteq L$ with $|S| \geq 2t$.
If $\xi>0$ is a real number such that $\Bigl(1+\frac{4t^2}{\xi}\Bigr)\log |V(G)| \leq \frac{b}{8t}$, then there exists $B\subseteq Y$ with $|B|\leq 2\frac{|E(\overline{G[S]})|}{\binom{|S|}{2}}t^2$ such that more than $\frac{b}{26t^2}\binom{|S|}{2}$ pairs $\{x,y\} \in E(\overline{G[S]})$ satisfy $|Y \cap N_G(x) \cap N_G(y) -B| \leq \xi$.
\end{lemma}

\begin{proof}
Suppose to the contrary that this lemma does not hold.

Let $\gamma= \frac{b}{t^2}$ and $q=2\frac{|E(\overline{G[S]})|}{\binom{|S|}{2}}t^2$. 
Then $q>0$ for otherwise $G[S]$ contains $K_t$, a contradiction. 
For $Q \subseteq E(\overline{G[S]})$, let $G_Q$ be the graph with $V(G_Q)=S$ whose edges are the pairs $\{x,y\} \in E(\overline{G[S]})$ with $|Y \cap N_G(x) \cap N_G(y) - \bigcup_{\{u,v\} \in Q}(Y \cap N_G(u) \cap N_G(v))| \leq \xi$. 
Let $\CC$ be the set $\{Q \subseteq E(\overline{G[S]}): |Q| \leq q/\xi, |\bigcup_{\{u,v\} \in Q}(Y \cap N_G(u) \cap N_G(v))| \leq q\}$. 

Note that for every $Q \in \CC$, $|E(G_Q)| \leq \frac\gamma{26}\binom{|S|}{2}$, since otherwise we can take $B$ to be $\bigcup_{\{u,v\} \in Q}(Y \cap N_G(u) \cap N_G(v))$ so that the conclusion of this lemma holds.

\medskip

\noindent{\bf Claim 1:} There exists $T \subseteq S$ with $|T|=t$ such that $|E(\overline{G[T]})| \leq q$ and $|E(G_Q[T])| < \gamma\binom{t}{2}$ for every $Q \in \CC$. 

\noindent{\bf Proof of Claim 1:}
Let $T$ be a uniformly random $t$-element subset of $S$. 
Then $\EE[|E(\overline{G[T]})|] = |E(\overline{G[S]})| \cdot \frac{\binom{|S|-2}{t-2}}{\binom{|S|}{t}} = \frac{|E(\overline{G[S]})|}{\binom{|S|}{2}} \binom{t}{2} \leq \frac{q}{4}$.
So by Markov's inequality, $\PP(|E(\overline{G[T]})|>q) \leq 1/4$. 

Recall that $|E(G_Q)| \leq \frac\gamma{26}\binom{|S|}{2}$ for every $Q \in \CC$.
So \cref{random_subgraph_density} implies $\PP(|E(G_Q[T])| \geq \gamma\binom {t}{2}) \leq e^{-\gamma t/3}$ for every $Q \in \CC$. 
Since $\frac{2q}{\xi} \leq \frac{4t^2}{\xi}$ and $4\leq |S| \leq |V(G)|$, the condition $\Bigl(1+\frac{4t^2}{\xi}\Bigr)\log |V(G)| \leq \frac{b}{8t}$ of this lemma gives $(1+\frac{2q}{\xi})\log|S| \leq \frac{\gamma t}{8}$, so $|S|^{2q/\xi}e^{-\gamma t/3} \leq \frac{1}{|S|} \leq \frac{1}{4}$. 
Since every $Q \in \CC$ consists of at most $q/\xi$ members of $E(\overline{G[S]})$, we know $|\CC| \leq |S|^{2q/\xi}$. 
Therefore, by the union bound, $\PP(|E(G_Q[T])| \geq \gamma\binom {t}{2}$ for some $Q \in \CC) \leq |\CC|e^{-\gamma t/3} \leq |S|^{2q/\xi}e^{-\gamma t/3} \leq \frac{1}{4}$.

Hence, there exists $T \subseteq S$ with $|T|=t$ such that $|E(\overline{G[T]})| \leq q$ and $|E(G_Q[T])| < \gamma\binom{t}{2}$ for every $Q \in \CC$. 
$\Box$

\medskip

Let $H$ be the bipartite graph with a bipartition $\{Y,E(\overline{G[T]})\}$ such that for any $\{u,v\} \in E(\overline{G[T]})$ and $y \in Y$, $\{u,v\}$ and $y$ are adjacent in $H$ if and only if $y \in N_G(u) \cap N_G(v)$.
Let $M$ be a maximal matching in $H$, and let $W = \{\{u,v\} \in E(\overline{G[T]}): \{u,v\}$ is not saturated by $M\}$.
By \cref{linked_set_matching}, we have 
    \begin{itemize}
        \item[(i)] $|W| > b/2 > \gamma \binom{t}{2}$, and 
        \item[(ii)] $|\bigcup_{\{u,v\} \in W}(Y \cap N_G(u) \cap N_G(v))| \leq |E(\overline{G[T]})| \leq q$ (by Claim 1).
    \end{itemize}

Now we construct a set $Q$.
Start with $Q=\emptyset$.
Then whenever there exists $\{u,v\} \in W$ with $|Y \cap N_G(u) \cap N_G(v) - \bigcup_{\{u,v\} \in Q}(Y \cap N_G(u) \cap N_G(v))| > \xi$, add $\{u,v\}$ to $Q$.

Note that $|(\bigcup_{\{u,v\} \in W}(Y \cap N_G(u) \cap N_G(v))) - (\bigcup_{\{u,v\} \in Q}(Y \cap N_G(u) \cap N_G(v)))|$ decreases by at least $\xi$ whenever we add a new member into $Q$.
So (ii) implies $|Q| \leq q/\xi$.
And again by (ii), $|\bigcup_{\{u,v\} \in Q}(Y \cap N_G(u) \cap N_G(v))| \leq q$ since $\bigcup_{\{u,v\} \in Q}(Y \cap N_G(u) \cap N_G(v)) \subseteq \bigcup_{\{u,v\} \in W}(Y \cap N_G(u) \cap N_G(v))$.
Hence $Q \in \CC$.

Moreover, $W \subseteq E(G_Q[T])$ by the construction of $Q$ and $G_Q$.
So $|E(G_Q[T])| \geq |W| > \gamma \binom{t}{2}$ by (i), contradicting Claim 1.
\end{proof}

\begin{lemma} \label{large_subset_outside_bdd}
Let $t \geq 2$ be an integer, and let $G$ be a graph that does not contain a subdivision of $K_t$.
Let $\beta>0$ be a real number, and let $b \geq \max\{t+1,\beta t^2/2\}$ be an integer.
Let $L \subseteq V(G)$ such that $G[L]$ is $b$-linked.
Let $Y \subseteq V(G)-L$, and let $S \subseteq L$ with $|S| \geq 2t$.
Let $\xi_1,\xi_2>0$ be real numbers such that $(1+4t^2/\xi_2)\log|V(G)| \leq \beta t/16$.
Then there exists $S' \subseteq S$ with $|S'|\geq \beta|S|/400$ such that either
    \begin{enumerate}
        \item there exists $B \subseteq Y$ with $|B|\leq 2\frac{|E(\overline{G[S]})|}{\binom{|S|}{2}}t^2$ such that every vertex in $S'$ has at most $\xi_1$ neighbors in $Y-B$, or
        \item there exists $Y' \subseteq Y$ with $|Y'|>\xi_1$ such that every vertex in $S'$ has at most $\xi_2$ neighbors in $Y'$.
    \end{enumerate}
\end{lemma}

\begin{proof}
Let $s=|S|$ and $\gamma=b/t^2 \geq \beta/2$. 
Since $\beta t/16 \leq b/(8t)$, by \cref{small_set_cover_many_neighbors}, there exists $B \subseteq Y$ with $|B|\leq 2\frac{|E(\overline{G[S]})|}{\binom{|S|}{2}}t^2$ such that the graph $H$ with $V(H)=S$ whose edges are the pairs $\{x,y\} \in E(\overline{G[S]})$ with $|Y \cap N_G(x) \cap N_G(y)- B|\leq \xi_2$ has more than $\frac\gamma{26}\binom{s}{2}$ edges. 
Let $S_0 = \{v \in S: |N_G(v) \cap Y-B| \leq \xi_1\}$. 

If $|S_0|\geq \gamma s/200$, then Statement 1 holds with $S'=S_0$.
So we may assume $|S_0|< \gamma s/200$.
This implies that fewer than $\gamma s(s-1)/200$ edges of $H$ are incident with $S_0$.
So $H-S_0$ has more than $(\frac{1}{26}-\frac{1}{100})\gamma\binom{s}{2} > \frac{\gamma}{36}\binom{s}{2}$ edges. 
Let $v$ be the vertex in $H-S_0$ having the maximum degree in $H-S_0$.
Since $H-S_0$ has at most $s$ vertices and $s \geq 2t \geq 4$, we know that $\deg_{H-S_0}(v) \geq 2|E(H-S_0)|/s>\frac{\gamma}{36}(s-1) \geq \frac{\gamma s}{48}$. 
Let $S'= N_{H-S_0}(v)$, and let $Y'=N_G(v) \cap Y-B$. 
Then $|Y'|>\xi_1$ since $v \not\in S_0$. 
For every $x \in S'$, we know that $\{x,v\} \in E(H)$, so $N_G(x)\cap Y'= Y \cap N_G(x) \cap N_G(v)-B$ has at most $\xi_2$ elements, and Statement 2 holds. 
\end{proof}

\begin{lemma} \label{outside_neighborhood_cover}
There exists an integer $t_0 \geq 3$ such that for every integer $t \geq t_0$, the following holds.
Let $G$ be a graph on at most $t^2\log^{1/200}t$ vertices that does not contain a subdivision of $K_t$. 
Let $a=\max\{1,\frac{|V(G)|}{t^2}\}$, $\beta =\frac{1}{320(a+1)(1+\log a)^4}$, $b= \lfloor \beta t^2 \rfloor$, $h=\left\lceil\frac{2(a+1)}{\beta}\right\rceil$, $\xi_1=\frac{t^2}{2^{14}(h+1)^{8}(\lceil \log_2(16(1+\log a)^2+1) \rceil+1)}$, and $\eta = 16t^2(a+1)$.
Let $L \subseteq V(G)$ such that $G[L]$ is $b$-linked.
Let $S \subseteq L$ and $Y \subseteq V(G)-L$ with $|Y| \leq \eta$.
Let $\mu>0$ be a real number and $k \geq 1$ an integer such that $\alpha(G[S])<k$ or $\mu \geq 2t^2$.
Let $\gamma = \max\{1,\frac{4t^2}{\mu}\}$ and $\rho=\gamma^{k-1}(\frac{\beta}{400})^{-(\eta/\xi_1+1)}$.
If $|S|\geq 2t\rho$, then there exist $S'\subseteq S$ and $Y'\subseteq Y$ such that $|S'|\geq \frac{|S|}{\rho}$, $|Y'| \leq \mu$, and every vertex in $S'$ has at most $\frac{3}{2}\xi_1$ neighbors in $Y-Y'$.
\end{lemma}

\begin{proof}
Define $t_0 \geq 3$ to be an integer such that for every $x\geq t_0$ and every $1\leq z\leq\log^{1/200}x$, with $\beta_z=1/[320(z+1)(1+\log z)^4]$, we have $\lfloor \beta_z x^2\rfloor>\beta_z x^2/2$ and $\lfloor \beta_z x^2\rfloor>x+1$, and for every $x\geq t_0$, $2 \cdot 16 \cdot 2\log^{1/200}x \cdot (2^{14}(640 \cdot (1+\log^{1/200}x)^2 \cdot (1+\log(\log^{1/200}x))^4 +2)^{8}(\lceil \log_2(16(1+\log \log^{1/200}x)^2+1) \rceil+1))^2 \leq \log x$ and $640(\log^{1/200}x+1)^2(1+\log(\log^{1/200}x))^4+2 \leq \log^{1/30} x$ and $240\log^{2+1/30}x < x$.

Let $\xi_2 = \xi_1^2/(2\eta)$.
Let $S_0 \subseteq S$, $Y_0 \subseteq Y$ and $I \subseteq S-S_0$ be sets, and let $r \geq 0$ be an integer such that the following hold.
    \begin{itemize} 
        \item[(i)] $I$ is a stable set in $G[S]$ with $|I| \leq k-1$, and no vertex in $I$ is adjacent in $G$ to a vertex in $S_0$.
        \item[(ii)] $|S_0| \geq |S|\gamma^{-|I|}(\beta/400)^r$. 
        \item[(iii)] $Y-Y_0$ is the union of $r$ disjoint sets each having more than $\xi_1$ vertices.
        \item[(iv)] Every vertex in $S_0$ has at most $r\xi_2$ neighbors in $Y-Y_0$.
    \end{itemize}
Note that $(S_0,Y_0,I,r)$ exists since $(S,Y,\emptyset,0)$ is a candidate.
We choose $(S_0,Y_0,I,r)$ such that $|I|+r$ is as large as possible.

If $r \geq 1$, then (iii) implies that $\eta \geq |Y| \geq |Y-Y_0| >r\xi_1$, so $r<\eta/\xi_1$.
Note that $r<\eta/\xi_1$ also holds when $r=0$.
Since $|I| \leq k-1$ by (i) and since $\gamma \geq 1$ and $\beta<1$, we know that (ii) implies $$|S_0| \geq |S|\gamma^{-|I|}(\frac{\beta}{400})^r \geq |S|\gamma^{-(k-1)}(\frac{\beta}{400})^{\eta/\xi_1} = \frac{|S|}{\rho \beta/400} \geq \frac{|S|}{\rho},$$ and (iv) implies that every vertex in $S_0$ has at most $r\xi_2 \leq \frac{\eta}{\xi_1} \cdot \frac{\xi_1^2}{2\eta} \leq \frac{\xi_1}{2}$ neighbors in $Y-Y_0$.
Therefore, if $|Y_0| \leq \mu$, then the lemma holds by taking $S'=S_0$ and $Y'=Y_0$.

So we may assume $|Y_0|>\mu$.

We first suppose $\frac{|E(\overline{G[S_0]})|}{\binom{|S_0|}{2}}>\frac{\mu}{2t^2}$. 
Then $\mu<2t^2$ and $\gamma=4t^2/\mu$. 
Note that $\mu<2t^2$ implies that $\alpha(G[S]) \leq k-1$ by assumption of this lemma.
Since $|S_0|\geq |S|/\rho \geq 2t$, some vertex $v \in S_0$ has at least $\frac{2|E(\overline{G[S_0]})|}{|S_0|} = \frac{|E(\overline{G[S_0]})|}{\binom{|S_0|}{2}}(|S_0|-1) \geq \frac{\mu|S_0|}{4t^2} = \frac{|S_0|}{\gamma}$ nonneighbors in $S_0$. 
Let $I' = I \cup \{v\}$, and let $S_0'$ be the nonneighbors of $v$ in $S_0$.
By (i), $I'$ is a stable set in $G[S]$.
Since $\alpha(G[S]) \leq k-1$, we know $|I'| \leq k-1$.
Hence $(S_0',Y_0,I',r)$ satisfies (i). 
By (ii), $|S_0'| \geq |S_0|/\gamma \geq |S|\gamma^{-|I|-1}(\beta/400)^r = |S|\gamma^{-|I'|}(\beta/400)^r$.
So $(S_0',Y_0,I',r)$ satisfies (ii). 
Clearly $(S_0',Y_0,I',r)$ satisfies (iii) and (iv) since $S_0' \subseteq S_0$ and $(S_0,Y_0,I,r)$ satisfies (iii) and (iv). 
Hence $(S_0',Y_0,I',r)$ satisfies (i)-(iv) with $|I'|+r > |I|+r$, contradicting the choice of $(S_0,Y_0,I,r)$.

So $\frac{|E(\overline{G[S_0]})|}{\binom{|S_0|}{2}} \leq \mu/(2t^2)$.  
By the choice of $t_0$, we have $$\frac{t^2}{\xi_2} \leq \frac{2\eta t^2}{\xi_1^2} \leq 2 \cdot 16(a+1) \cdot (2^{14}(h+1)^{8}(\lceil \log_2(16(1+\log a)^2+1) \rceil+1))^2 \leq \log t,$$
and $1/\beta<h+1 \leq \log^{1/30} t$ .
So $$(1+\frac{4t^2}{\xi_2})\log |V(G)| \leq (1+4\log t) \cdot 3\log t \leq \frac{\beta t}{16}.$$
Since $|S_0|\geq |S|/\rho \geq 2t$, by \cref{large_subset_outside_bdd} (taking $(Y,S)=(Y_0,S_0)$), there exists $S_1 \subseteq S_0$ with $|S_1|\geq \beta|S_0|/400$ such that either
    \begin{itemize}
        \item there exists $B \subseteq Y_0$ with $|B|\leq 2\frac{|E(\overline{G[S_0]})|}{\binom{|S_0|}{2}}t^2$ such that every vertex in $S_1$ has at most $\xi_1$ neighbors in $Y_0-B$, or
        \item there exists $Y_1 \subseteq Y_0$ with $|Y_1|>\xi_1$ such that every vertex in $S_1$ has at most $\xi_2$ neighbors in $Y_1$.
    \end{itemize}
If the former holds, then $|B|\leq\mu$, $|S_1|\geq |S|/\rho$, and every vertex of $S_1$ has at most $\xi_1+r\xi_2\leq 3\xi_1/2$ neighbors in $Y-B$, by (iv), so the lemma holds with $S'=S_1$ and $Y'=B$.
Hence we may assume the latter holds.
Then $(S_1,Y_0-Y_1,I,r+1)$ satisfies (i)-(iv) (since $r\xi_2\leq \frac{\xi_1}{2}$).
But $|I|+(r+1) > |I|+r$, contradicting the choice of $(S_0,Y_0,I,r)$.
\end{proof}

\subsection{A finer partition} \label{subsec:finer_partition}

\begin{lemma} \label{large_set_stable}
There exists a positive integer $t_0 \geq 3$ such that for every integer $t \geq t_0$, the following statement holds.
Let $G$ be a graph on at most $t^2\log^{1/200}t$ vertices that does not contain a subdivision of $K_t$.
Let $a=\max\{1,\frac{|V(G)|}{t^2}\}$, $\beta =\frac{1}{320(a+1)(1+\log a)^4}$ and $b= \lfloor \beta t^2 \rfloor$.
Let $L \subseteq V(G)$ such that $G[L]$ is $b$-linked.
Then $\alpha(G[X]) \geq \frac{\log t}{2\log(4/\beta)}$ for every $X \subseteq L$ with $|X| \geq t^{3/2}$.
\end{lemma}

\begin{proof}
Define $t_0\geq3$ sufficiently large that for every $x\geq t_0$ and every $1\leq z\leq\log^{1/200}x$, with $\beta_z=1/[320(z+1)(1+\log z)^4]$, we have $\lfloor\beta_zx^2\rfloor>\beta_zx^2/2$ and $\lfloor\beta_zx^2\rfloor>x+1$.

\medskip

\noindent{\bf Claim 1:} For every $W \subseteq L$ with $|W| \geq t$, there exists $x \in W$ such that $x$ has more than $\frac{\beta}{4}|W|$ nonneighbors in $W$.

\noindent{\bf Proof of Claim 1:} 
By the choice of $t_0$, we know $b>t+1$.
By Statement 2 of \cref{linked_set_matching}, for every $T \subseteq L$ with $|T|=t$, we have $\frac{|E(\overline{G[T]})|}{\binom{t}{2}} > \frac{b/2}{\binom{t}{2}} \geq \frac{b}{t^2} > \frac{\beta}{2}$.
For every $W \subseteq L$ with $|W| \geq t$, since $\frac{|E(\overline{G[W]})|}{\binom{|W|}{2}}$ is the average of $\frac{|E(\overline{G[T]})|}{\binom{t}{2}}$ over all $t$-element subsets $T$ of $W$, we know that $\frac{|E(\overline{G[W]})|}{\binom{|W|}{2}} > \frac{\beta}{2}$, so some vertex in $W$ has at least $\frac{2|E(\overline{G[W]})|}{|W|} > \frac{\beta}{2}(|W|-1) \geq \frac{\beta}{4}|W|$ nonneighbors in $W$.
$\Box$

\medskip

Now we fix $X \subseteq L$ with $|X| \geq t^{3/2}$.
We shall construct a stable set in $G[X]$ greedily.

Let $X^{(0)}=X$. 
If $i \geq 0$ is an integer such that $X^{(i)}$ is defined and $|X^{(i)}| \geq t$, then Claim 1 implies that there exists $x_i \in X^{(i)}$ such that $x_i$ is non-adjacent in $G$ to more than $\frac{\beta}{4}|X^{(i)}|$ vertices in $X^{(i)}$, and let $X^{(i+1)} = X^{(i)}-N_G[x_i]$. 
Since $x_i \in X^{(i)}-X^{(i+1)}$, there exists the largest integer $i^*$ such that $X^{(i^*)}$ is defined.
Since $t>|X^{(i^*)}| \geq (\beta/4)^{i^*}|X| \geq (\beta/4)^{i^*}t^{3/2}$, we know $i^* > (\log t)/(2\log(4/\beta))$.
Note that the vertices $x_0,x_1,...,x_{i^*-1}$ are pairwise non-adjacent in $G$, so they form a stable set in $G[X]$ of size at least $i^*$.
\end{proof}

\begin{lemma} \label{refined_partition}
There exists an integer $t_0 \geq 3$ such that for every integer $t \geq t_0$, the following statement holds.
Let $G$ be a graph with $t^2 \leq |V(G)| \leq t^2\log^{1/200}t$ not containing a subdivision of $K_t$. 
Let $a=\max\{1,\frac{|V(G)|}{t^2}\}$, $\beta =\frac{1}{320(a+1)(1+\log a)^4}$, $b= \lfloor \beta t^2 \rfloor$, $h=\left\lceil\frac{2(a+1)}{\beta}\right\rceil$, and $J=\lceil \log_2(16(1+\log a)^2) \rceil$.
For every integer $j \geq 0$, let $k_j = \lfloor 2^{-12-j/2} \log t \rfloor$ and $g_j = 2^{4(j+7)k_j}$.
Let $\nu_0=t^{1.9}$ and for every integer $j \geq 0$, let $\nu_{j+1} = \nu_j/g_j^3$ and $\tau_j = g_j\nu_{j+1}$.
Then $V(G)$ is the disjoint union of sets $U_{-1},X_0,U_0,U_1,...,U_J$ such that the following hold.
    \begin{enumerate}
        \item $G[U_{-1}]$ has maximum average degree at most $t^2/(1+\log a)^2$, and $|X_0| \leq ht^{1.95} \leq t^2$.
        \item There exist pairwise disjoint subsets $L_1,L_2,...,L_N$ of $V(G)$ with $N \leq h$ and $U_0\cup\dots\cup U_J\subseteq L_1\cup\dots\cup L_N$ such that for every $i \in [N]$, $|L_i| \leq \lfloor \frac{t^2}{4(1+\log a)^2} \rfloor$ and $G[L_i]$ is $b$-linked.
        \item For every $0 \leq j \leq J$, there exists a partition $\UU_j$ of $U_j$ with $|\UU_j| \leq |V(G)|/\nu_j$ such that for every $C \in \UU_j$, there exist $L_C \in \{L_1,\dots,L_N\}$ and $Y_C \subseteq V(G)-L_C$ such that $C \subseteq L_C$, $|Y_C|\leq 16t^22^{-j}$, and every vertex in $C$ is adjacent in $G$ to at most $2^{-13}(h+1)^{-8}t^2$ vertices in $V(G)-(L_C \cup Y_C)$. 
        \item For every $0 \leq j \leq J$, if a set $S \subseteq V(G)$ is contained in some member of $\UU_j$ with $|S| \geq \tau_j$, we have $\alpha(G[S])\geq k_j$.
    \end{enumerate}
\end{lemma}

\begin{proof}
Let $t_1$ and $t_2$ be the constants $t_0$ mentioned in \cref{outside_neighborhood_cover} and \cref{large_set_stable}, respectively.
Define $t_0 \geq t_1+t_2+3$ to be an integer such that for every $x\geq t_0$, $2^{18}(1+\log^{1/200}x)^{10} \leq 0.05 \log x$ and $2^{50}(1+\log^{1/200}x)^{40} \leq 0.31 \log x$ and $2^{17}(\log^{0.31}x)\log(\log^{1/200}x) \leq \log x$. 

Let $\xi_1=\frac{t^2}{2^{14}(h+1)^{8}(\lceil \log_2(16(1+\log a)^2+1) \rceil+1)}$.
Let $\lambda = (\beta/400)^{-(16t^2(a+1)/\xi_1+1)}$.
By the choice of $t_0$, we know $\lambda < t^{0.05}$ and $\log\lambda \leq \log^{0.31}t \leq k_j$ for every $0 \leq j \leq J$.
Moreover, $\prod_{i=0}^Jg_i^3 \leq t^{0.4}$, so $\tau_j \geq \tau_J \geq t^{1.5}$ and $g_j\leq t^{0.4/3}$ for every $0 \leq j \leq J$. Thus $\tau_j\geq2tg_j$ for sufficiently large $t$.

\medskip

\noindent{\bf Claim 1:} $V(G)$ is a union of pairwise disjoint subsets $U_{-1},L_1,L_2,...,L_N$ with $N \leq h$ such that $G[U_{-1}]$ has maximum average degree at most $t^2/(1+\log a)^2$, and for every $i \in [N]$, $|L_i| \leq \lfloor \frac{t^2}{4(1+\log a)^2} \rfloor$ and $G[L_i]$ is $b$-linked.

\noindent{\bf Proof of Claim 1:}
Let $G_0=G$.
For every integer $i \geq 1$, if $G_{i-1}$ has maximum average degree at least $t^2/(1+\log a)^2$, then there exists an induced subgraph $H_i$ of $G_{i-1}$ with average degree at least $t^2/(1+\log a)^2$, and 
    \begin{itemize}
        \item if $|V(H_i)| \leq \lfloor \frac{t^2}{4(1+\log a)^2} \rfloor$, then let $L^+_i=V(H_i)$,
        \item otherwise, there exists $L^+_i \subseteq V(H_i)$ with $|L^+_i| = \lfloor \frac{t^2}{4(1+\log a)^2} \rfloor$ such that $2|E(H_i[L^+_i])|/\binom{|L^+_i|}{2} \geq 2|E(H_i)|/\binom{|V(H_i)|}{2}$ (by averaging), so $\frac{2|E(H_i[L_i^+])|}{|L_i^+|}\geq \frac{2|E(H_i)|}{|V(H_i)|} \cdot \frac{\lfloor \frac{t^2}{4(1+\log a)^2} \rfloor-1}{|V(H_i)|-1} \geq \frac{t^2}{(1+\log a)^2} \cdot \frac{t^2/(8(1+\log a)^2)}{t^2a} =\frac{t^2}{8a(1+\log a)^4} \geq 40\beta t^2\ge40b$, 
    \end{itemize}
In the first case the average degree is at least $t^2/(1+\log a)^2\geq40b$, so $H_i[L_i^+]$ has average degree at least $40b$ in either case. Hence there exists $L_i \subseteq L_i^+$ such that $G[L_i]$ is $b$-linked by \cref{tw_linked}. Let $G_i=G_{i-1}-L_i$. Stop when $G_N$ has maximum average degree below $t^2/(1+\log a)^2$. Let $U_{-1}=V(G_N)$. 
Note that each $|L_i| \geq 2b$ since $G[L_i]$ is $b$-linked.
So $N \leq |V(G)|/(2b) \leq h$.
$\Box$

\medskip

For every $i \in [N]$, we construct $\FF_{i,0}$ recursively as follows: Starting with $W=L_i$ and $\FF_{i,0}=\emptyset$, and as long as $|W| \geq t^{1.95}$, we can apply \cref{outside_neighborhood_cover} (taking $(L,S,Y,\mu,k)=(L_i,W,V(G)-L_i,16t^2,1)$, which implies that the corresponding $\rho$ in \cref{outside_neighborhood_cover} satisfies $\rho =\lambda \leq t^{0.05}$ by the choice of $t_0$), to obtain $S \subseteq W$ with $|S| \geq |W|/t^{0.05} \geq t^{1.95}/t^{0.05} =t^{1.9} = \nu_0$ and $Z \subseteq V(G)-L_i$ with $|Z|\leq 16t^2$ such that every vertex in $S$ has at most $1.5\xi_1$ neighbors in $V(G)-(L_i \cup Z)$, and we add $(S,Z)$ into $\FF_{i,0}$ and change $W$ to $W-S$.

Let $X_0 = \bigcup_{i \in [N]}(L_i-\bigcup_{(S,Z) \in \FF_{i,0}}S)$.
Note that $|L_i-\bigcup_{(S,Z) \in \FF_{i,0}}S| \leq t^{1.95}$ for each $i \in [N]$, so $|X_0| \leq N \cdot t^{1.95} \leq ht^{1.95} \leq t^2$.
Hence Statement 1 of this lemma holds.

Moreover, for any $i \in [N]$,
    \begin{itemize}
        \item[(i)] the sets $S$ in pairs $(S,Z)\in\FF_{i,0}$ are pairwise disjoint, and
        \item[(ii)] for every $(S,Z) \in \FF_{i,0}$, we know $S \subseteq L_i$, $Z \subseteq V(G)-L_i$, $|S| \geq \nu_0$, $|Z| \leq 16t^2 = 16t^22^0$ and every vertex in $S$ has at most $1.5\xi_1$ neighbors in $V(G)-(L_i \cup Z)$.
    \end{itemize}

For every $i \in [N]$ and for every integer $j$ with $0 \leq j \leq J-1$, if $\FF_{i,j}$ is defined, then we define $\FF_{i,j+1} = \bigcup_{(X,Y) \in \FF_{i,j}}\FF_{(X,Y)}$, where $\FF_{(X,Y)}$ is defined recursively as follows: Starting with $W=X$ and $\FF_{(X,Y)}=\emptyset$, and as long as there exists $S \subseteq W$ with $|S| \geq \tau_j$ and $\alpha(G[S]) < k_j$, since $\tau_j \geq 2tg_j$, we can apply \cref{outside_neighborhood_cover} (taking $(L,S,Y,\mu,k)=(L_i,S,Y,4t^22^{-j+1},k_j)$, which implies that the corresponding $\rho$ in \cref{outside_neighborhood_cover} satisfies $\rho = \max\{1,\frac{4t^2}{4t^22^{-j+1}}\}^{k_j-1} \lambda \leq 2^{\max\{j-1,0\}(k_j-1)} \lambda \leq 2^{\max\{j-1,0\}(k_j-1)}e^{k_j} \leq g_j$ by the choice of $t_0$), to obtain $S' \subseteq S$ with $|S'| \geq |S|/g_j \geq \tau_j/g_j = \nu_{j+1}$ and $Y' \subseteq Y \subseteq V(G)-L_i$ with $|Y'|\leq 4t^22^{-j+1}$ such that every vertex in $S'$ has at most $1.5\xi_1$ neighbors in $Y-Y'$, and we add $(S',Y')$ into $\FF_{(X,Y)}$ and replace $W$ by $W-S'$.
For each $(X,Y)\in\FF_{i,j}$ with $j<J$, let
$$R(X,Y)=X-\bigcup_{(X',Y')\in\FF_{(X,Y)}}X'.$$
For each $(X,Y)\in\FF_{i,J}$, let $R(X,Y)=X$. For $0\leq j\leq J$, let
$$ \UU_{i,j}=\{R(X,Y):(X,Y)\in\FF_{i,j},\ R(X,Y)\ne\emptyset\},\qquad
 \UU_j=\bigcup_{i\in[N]}\UU_{i,j},\qquad U_j=\bigcup_{C\in\UU_j}C.$$
The sets $X'$ in pairs $(X',Y')\in\FF_{(X,Y)}$ are disjoint, since each is selected in the current $W$ and removed immediately. Together with $R(X,Y)$, they partition $X$. Thus $U_{-1},X_0,U_0,\ldots,U_J$ are pairwise disjoint and cover $V(G)$.

For every $i\in[N]$, each pair $(S,Z)\in\FF_{i,0}$ satisfies $|S|\geq\nu_0$, and for every $j$ with $0\leq j<J$, each pair $(X,Y)\in\FF_{i,j+1}$ satisfies $|X|\geq\tau_j/g_j=\nu_{j+1}$. For each $j$, the sets $X$ in pairs $(X,Y)\in\bigcup_{i\in[N]}\FF_{i,j}$ are pairwise disjoint: the initial sets are disjoint, and we remove each extracted set before choosing the next. Each pair $(X,Y)$ contributes at most one member to $\UU_j$, so $\UU_j$ is a partition of $U_j$ and
$$ |\UU_j|\leq\sum_{i\in[N]}|\FF_{i,j}|\leq |V(G)|/\nu_j.$$
For any $0 \leq j \leq J$ and $C \in \UU_j$, we know that $C=R(X,C_Y)$ for some $i_C \in [N]$ and $(X,C_Y) \in \FF_{i_C,j}$ with $|C_Y| \leq 4t^22^{-j+2}=16t^22^{-j}$, so $C \subseteq L_{i_C}$ and we let $L_C=L_{i_C}$ and $Y_C = C_Y$; for every $0 \leq j' \leq j$, if we denote the member $(X,Y)$ of $\FF_{i_C,j'}$ with $X \supseteq C$ by $(X_{j'},Y_{j'})$, then for every $v \in C$, $N_G(v)-L_C$ is contained in $Y_C \cup \bigcup_{j'=0}^{j-1}(Y_{j'}-Y_{j'+1}) \cup (V(G)-(L_C \cup Y_0))$, so $v$ has at most $1.5\xi_1 \cdot (j+1) \leq 2\xi_1(J+1) \leq \frac{t^2}{2^{13}(h+1)^8}$ neighbors in $V(G)- (L_C \cup Y_C)$.
Hence Statement 3 of this lemma holds.

Now we show Statement 4.
Let $0 \leq j \leq J$, and let $S \subseteq V(G)$ be a set contained in some member of $\UU_j$ with $|S| \geq \tau_j$.
Let $W_S$ be the member of $\UU_j$ with $S \subseteq W_S$.
We shall show $\alpha(G[S])\geq k_j$.
Suppose to the contrary that $\alpha(G[S]) < k_j$.
If $j \leq J-1$, then our construction for $(X,Y)$, where $W_S=R(X,Y)$, could continue with $S$, a contradiction.
So $j=J$.
Hence $|S| \geq \tau_J$.
Recall that $\tau_J \geq t^{1.5}$.
So \cref{large_set_stable} implies that $\alpha(G[S]) \geq \frac{\log t}{2\log(4/\beta)} \geq k_J$, a contradiction.
This proves the lemma.
\end{proof}

\section{Coloring small graphs} \label{sec:color_small_graphs}

In this section we prove \cref{color_very_small_graphs_outline}, which will complete the proof of \cref{thm:main}.
We will color vertices in the sets $U_0,U_1,U_2,...,U_J$ in \cref{refined_partition} by using disjoint sets of colors, and the properties in \cref{refined_partition} allow us to find a desired coloring to prove \cref{color_very_small_graphs_outline}.

\begin{lemma} \label{stable_hit_sparse_cut}
Let $h \geq 1$ and $k \geq 4h$ be integers, and let $\tau>0$ be a real number. 
Let $G$ be a graph.
Let $W_1,\dots,W_a$, where $a\leq h$, be disjoint subsets of $V(G)$ such that for every $i \in [a]$, $|W_i|\geq 4e^{k/32}\tau$, every subset of $W_i$ with at least $\tau$ vertices contains $k$ pairwise non-adjacent vertices, and for every $j \in [a]-\{i\}$, the number of edges of $G$ between $W_i$ and $W_j$ is at most $2^{-13}(h+1)^{-3}|W_i||W_j|$. 
Then there is a stable set $I$ in $G$ with $|I\cap W_i| \geq k/2$ for every $i \in [a]$.
\end{lemma}

\begin{proof}
This lemma clearly holds when $a \leq 1$.
So we may assume $a \geq 2$.
Let $\xi=2^{-12}(h+1)^{-2}$.
For any distinct $i,j \in [a]$, let $W_{i,j}' = \{x \in W_i: |N_G(x)\cap W_j| \leq \xi|W_j|\}$; since there are at most $2^{-13}(h+1)^{-3}|W_i||W_j|$ edges between $W_i$ and $W_j$, there are at most $\frac{2^{-13}(h+1)^{-3}|W_i||W_j|}{\xi|W_j|} = \frac{|W_i|}{2(h+1)}$ vertices in $W_i-W_{i,j}'$.
For every $i \in [a]$, let $W_i' = \bigcap_{j \in [a]-\{i\}}W_{i,j}'$, so $|W_i'| \geq |W_i|-(a-1) \cdot \frac{|W_i|}{2(h+1)} \geq \frac{|W_i|}{2}$. 
Note that for any distinct $i,j \in [a]$, every vertex in $W_i'$ is adjacent to at most $\xi|W_j| \leq 2\xi|W_j'|$ vertices in $W_j'$.

Let $q_1=k$.
For every $i \geq 1$, let $q_{i+1}=\lfloor(1-\frac{1}{8(h+1)})q_i\rfloor$.

\medskip

\noindent{\bf Claim 1:} For every $i \in [a]$, there exists a stable set $I_i \subseteq \bigcup_{j=1}^iW_j'$ in $G$ such that $|I_i \cap W_j'|=q_i$ for every $j \in [i]$.

\noindent{\bf Proof of Claim 1:}
We shall prove this claim by induction on $i$.
When $i=1$, since $W_1'$ is a subset of $W_1$ with $|W_1'| \geq |W_1|/2 \geq \tau$, there exists a stable set $I_1 \subseteq W_1'$ with size $k=q_1$.
So the claim holds when $i=1$.
Now we assume that $I_i$ exists and prove the existence of $I_{i+1}$.

For every $\alpha \in [a]$, denote the set $W_\alpha'$ by $\{w_{\alpha,j}: j \in [|W_\alpha'|]\}$.
For every $j \in [i]$, since $|I_i \cap W_j'|=q_i$, we may assume that $I_i \cap W_j' = \{w_{j,\alpha}: \alpha \in [q_i]\}$.
For every $v \in W_{i+1}'$, let $Z_v = \{j \in [q_i]: N_G(v) \cap \{w_{\alpha,j}: \alpha \in [i]\} \neq \emptyset\}$.
Let $W_{i+1}'' = \{v \in W_{i+1}': |Z_v| \leq 4h\xi q_i\}$.

Since $I_i \subseteq \bigcup_{j=1}^iW_j'$ and every vertex in this union is adjacent to at most $2\xi|W_{i+1}'|$ vertices in $W_{i+1}'$, there are at most $|I_i| \cdot 2\xi|W_{i+1}'|$ edges between $I_i$ and $W_{i+1}'$.
Hence if there are more than $|W_{i+1}'|/2$ vertices $v$ in $W_{i+1}'$ satisfying $|Z_v| \geq 4h\xi q_i$, then there are more than $(|W_{i+1}'|/2) \cdot 4h\xi q_i = 2h\xi q_i|W_{i+1}'| \geq 2\xi |I_i| \cdot |W_{i+1}'|$ edges between $W_{i+1}'$ and $I_i$, a contradiction.
So there are at most $|W_{i+1}'|/2$ vertices $v$ in $W_{i+1}'$ satisfying $|Z_v| \geq 4h\xi q_i$.
That is, $|W_{i+1}''| \geq \frac{1}{2}|W_{i+1}'| \geq \frac{1}{4}|W_{i+1}|$.

Let $S$ be a subset of $[q_i]$ with $|S|=q_{i+1}$ chosen uniformly at random among all $q_{i+1}$-element subsets of $[q_i]$.
For every $v \in W_{i+1}''$, since $|Z_v| \leq 4h\xi q_i \leq (q_i-q_{i+1})/10$, we have 
    \begin{align*}
        \PP(S \cap Z_v=\emptyset) = \frac{\binom{q_i-|Z_v|}{q_{i+1}}}{\binom{q_i}{q_{i+1}}} = & \frac{\prod_{\alpha=q_{i+1}-|Z_v|}^{q_{i+1}-1}(q_i-|Z_v|-\alpha)}{\prod_{\alpha=0}^{|Z_v|-1}(q_i-\alpha)} \\
        \geq & (\frac{q_i-|Z_v|-q_{i+1}}{q_i})^{|Z_v|} \\
        \geq & (\frac{q_i-4h\xi q_i-q_{i+1}}{q_i})^{4h\xi q_i} \\
        \geq & (1-4h\xi-(1-\frac{1}{8(h+1)}))^{4h\xi q_i} \geq (\frac{1}{16(h+1)})^{4h\xi q_i}.
    \end{align*}
Note that $4h\xi q_i\log(\frac{1}{16(h+1)}) \geq -4h\xi k \cdot \log(16(h+1)) \geq -\frac{k}{2^{10}(h+1)} \cdot \log(16(h+1)) = -\frac{k}{2^6} \cdot \frac{\log(16(h+1))}{16(h+1)} \geq -\frac{k}{2^6} \cdot \frac{\log 32}{32} \geq -\frac{k}{32}$.
Hence $\PP(S \cap Z_v = \emptyset) \geq e^{-k/32}$.
So the expected number of vertices $v \in W_{i+1}''$ with $S \cap Z_v=\emptyset$ is at least $e^{-k/32}|W_{i+1}''| \geq e^{-k/32} \cdot \frac{1}{4}|W_{i+1}| \geq \tau$.

Hence there exist $S^* \subseteq [q_i]$ and $W_{i+1}''' \subseteq W_{i+1}''$ with $|S^*|=q_{i+1}$ and $|W_{i+1}'''|\geq\tau$ such that $S^* \cap Z_v = \emptyset$ for every $v \in W_{i+1}'''$.
By assumption of this lemma, there exists $W \subseteq W_{i+1}'''$ with $|W|=k$ such that $W$ is a stable set in $G$.
Let $W^*$ be a subset of $W$ with $|W^*|=q_{i+1}$.
Then $\{w_{j,\alpha}: j \in [i], \alpha \in S^*\} \cup W^*$ is a stable set in $G$ intersecting each $W_1',W_2',...,W_{i+1}'$ in exactly $q_{i+1}$ vertices.
$\Box$

\medskip

Since $q_{i+1} \geq (1-\frac{1}{8(h+1)})q_i-1$ for every $i \geq 1$, induction shows that $q_a \geq (1-\frac{h-1}{8(h+1)})k-(h-1) \geq \frac{7k}{8} - \frac{k}{4} > \frac{k}{2}$. 
Hence $I_a$ satisfies the conclusion of this lemma.
\end{proof}

We will use the following concentration inequality.

\begin{lemma}\label{concentration}
Let $X$ be a sum of independent random variables with values in $[0,1]$.
Then $\PP(X \geq x) \leq 2^{-x}$ for every $x>0$ with $x \geq 2e\EE[X]$.
\end{lemma}

\begin{proof}
Let $x$ be a real number with $x>0$ and $x \geq 2e\EE[X]$.
If $\EE[X]=0$, then since $X\geq 0$, we know $\PP(X=0)=1$, so $\PP(X \geq x)=0$. 
Hence we may assume $\EE[X]>0$.

Let $\ell=\log(x/\EE[X])$. 
Since $x \geq 2e\EE[X]$, we know $\ell \geq 1$, so the function $y\mapsto e^{\ell y}$ is convex, and hence $e^{\ell y} \leq (1-y)e^0 + ye^\ell=1+(e^\ell-1)y$ for every $0 \leq y \leq 1$.
Let $X_1,X_2,...,X_n$ be independent random variables with values in $[0,1]$ such that $X=\sum_{i=1}^nX_i$.
So for every $i \in [n]$, $$\EE[e^{\ell X_i}] \leq 1 +(e^\ell-1)\EE[X_i] \leq e^{e^\ell\EE[X_i]}.$$
Since $X_1,X_2,...,X_n$ are independent, $\EE[e^{\ell X}] \leq e^{e^\ell\EE[X]}=e^x$. 
Then Markov's inequality gives
$$
 \PP(X\geq x) = \PP(e^{\ell X} \geq e^{\ell x})\leq  e^{x-\ell x}=(e\EE[X]/x)^x \leq 2^{-x}.
$$
\end{proof}

\begin{lemma} \label{sparse_cut_coloring} 
Let $h \geq 1$ and $k\geq 4h$ be integers.
Let $s=\lfloor k/2\rfloor$, and let $\theta$ be a real number with $0<\theta\le1/2$.
Let $\tau,\mu,m>0$ be real numbers such that $\theta \mu \geq \max\{s,4e^{k/32}\tau\}$. 
Let $G$ be a graph, and let $\CC$ be a partition of $V(G)$ into non-empty sets.
Let $\Gamma$ be a graph with $V(\Gamma)=\CC$. 
If
    \begin{enumerate} 
        \item for every $S \in \CC$, $|S| \geq \mu$ and every subset of $S$ with size at least $\tau$ contains $k$ pairwise non-adjacent vertices,
        \item every stable set of $\Gamma$ has size at most $h$,
        \item for any two distinct $U,U' \in \CC=V(\Gamma)$ that are non-adjacent in $\Gamma$, the number of edges of $G$ between $U$ and $U'$ is at most $2^{-13}\theta^2(h+1)^{-3}|U||U'|$, and 
        \item $|U|+\sum_{U'\in N_\Gamma(U)}|U'|\leq m$ for every $U \in \CC=V(\Gamma)$,
\end{enumerate}
then there exists $F \subseteq V(G)$ such that $\chi(G-F) \leq \lfloor m/s\rfloor$ and $|F\cap U|<2\theta|U|$ for every $U \in \CC=V(\Gamma)$.
\end{lemma}

\begin{proof}
Let $q=\lfloor m/s\rfloor$.
For every $U \in V(\Gamma)$, let $r_U=\lfloor(1-\theta)|U|/s\rfloor$. 

By Condition 4 of this lemma, $r_U+\sum_{U'\in N_\Gamma(U)}r_{U'} \leq (1-\theta)m/s \leq m/s$.
Since $r_U+\sum_{U'\in N_\Gamma(U)}r_{U'}$ is an integer, we know $r_U+\sum_{U'\in N_\Gamma(U)}r_{U'} \leq q$. 
Hence we can greedily, for each $U \in V(\Gamma)$, choose a subset $S_U$ of $[q]$ with $|S_U|=r_U$ such that $S_{U'} \cap S_{U''}=\emptyset$ for any $U'U'' \in E(\Gamma)$.

\medskip

\noindent{\bf Claim 1:} There exist disjoint stable sets $Z_1,Z_2,...,Z_q$ in $G$ such that for every $i \in [q]$, $|Z_i \cap U| = s$ for every $U \in V(\Gamma)$ with $i \in S_U$, and $Z_i \cap U = \emptyset$ for every $U \in V(\Gamma)$ with $i \not \in S_U$.

\noindent{\bf Proof of Claim 1:}
Fix $c \in [q]$.
Assume that $Z_1,Z_2,...,Z_{c-1}$ have been constructed such that for every $i \in [c-1]$, $|Z_i \cap U| = s$ for every $U \in V(\Gamma)$ with $i \in S_U$, and $Z_i \cap U = \emptyset$ for every $U \in V(\Gamma)$ with $i \not \in S_U$.

For every $U \in V(\Gamma)$ with $c \in S_U$, let $W_U = U-\bigcup_{i=1}^{c-1}Z_i$; note that $W_U = U-\bigcup_{i \in [c-1] \cap S_U}Z_i$, so $|W_U|=|U|-s \cdot |[c-1] \cap S_U| \geq |U|-s|S_U| = |U|-sr_U \geq \theta|U| \geq \theta\mu \geq 4e^{k/32}\tau$ by Condition 1 and the assumption of this lemma.
For every $U \in V(\Gamma)$ with $c \in S_U$, Condition 1 of this lemma implies that every subset of $W_U$ with size at least $\tau$ contains $k$ pairwise non-adjacent vertices.
For any distinct $U,U' \in V(\Gamma)$ with $c \in S_U \cap S_{U'}$, the definition of $S_U$ and $S_{U'}$ implies that $UU' \not \in E(\Gamma)$, so Condition 3 of this lemma implies that there are at most $2^{-13}\theta^2(h+1)^{-3}|U||U'| \leq 2^{-13}(h+1)^{-3}|W_U||W_{U'}|$ edges of $G$ between $U$ and $U'$.
By Condition 2 of this lemma, there are at most $h$ members $U \in V(\Gamma)$ with $c \in S_U$.
Hence \cref{stable_hit_sparse_cut} implies that there exists a stable set $Z_c^+ \subseteq \bigcup_{U \in V(\Gamma), c \in S_U}W_U$ in $G$ such that $|Z_c^+ \cap U| \geq k/2 \geq s$ for every $U \in V(\Gamma)$ with $c \in S_U$.
So there exists $Z_c \subseteq Z_c^+$ intersecting each $U \in V(\Gamma)$ with $c \in S_U$ in exactly $s$ vertices.
Note that $Z_c$ is disjoint from $\bigcup_{i \in [c-1]}Z_i$.
$\Box$

\medskip

Let $F = V(G)-\bigcup_{i=1}^qZ_i$.
Then $Z_1,Z_2,...,Z_q$ give a proper $q$-coloring of $G-F$.
So $\chi(G-F) \leq q$.
For every $U \in V(\Gamma)$, by Claim 1, $|F \cap U| = |U|-|S_U|s = |U|-sr_U < |U|-s \cdot (\frac{(1-\theta)|U|}{s}-1) = \theta |U|+s \leq 2\theta |U|$.
\end{proof}

\begin{lemma} \label{color_one_part}
There exists an integer $t_0 \geq 3$ such that for every integer $t \geq t_0$, the following statement holds.
Let $n$ be an integer with $t^2 \leq n \leq t^2\log^{1/200}t$.
Let $G$ be a graph on at most $n$ vertices not containing a subdivision of $K_t$.
Let $a=\frac{n}{t^2}$, $\beta =\frac{1}{320(a+1)(1+\log a)^4}$, $h=\left\lceil\frac{2(a+1)}{\beta}\right\rceil$, and $J=\lceil \log_2(16(1+\log a)^2) \rceil$.
For every integer $j \geq 0$, let $k_j = \lfloor 2^{-12-j/2} \log t \rfloor$, $m_j=16t^22^{-j}$ and $g_j = 2^{4(j+7)k_j}$.
Let $\nu_0=t^{1.9}$ and for every integer $j \geq 0$, let $\nu_{j+1} = \nu_j/g_j^3$ and $\tau_j = g_j\nu_{j+1}$.
Fix an integer $j$ with $0 \leq j \leq J$.
If $V(G)$ is a union of disjoint sets $L_1,L_2,...,L_N$ for some positive integer $N \leq h$ such that for every $i \in [N]$, $|L_i| \leq m_j$ and there exists a partition $\LL_i$ of $L_i$ such that the following hold:
    \begin{enumerate}
        \item for any $i \in [N]$ and $C \in \LL_i$, there exists $Y_C \subseteq V(G)-L_i$ with $|Y_C|\leq m_j$ such that every vertex in $C$ is adjacent in $G$ to at most $2^{-13}(h+1)^{-8}t^2$ vertices in $V(G)-(L_i \cup Y_C)$,
        \item for any $C \in \bigcup_{i=1}^N\LL_i$ and $S \subseteq C$ with $|S| \geq \tau_j$, $\alpha(G[S])\geq k_j$, and
        \item $\sum_{i=1}^N|\LL_i| \leq n/\nu_j$,
    \end{enumerate}
then there exists $X \subseteq V(G)$ with $|X| \leq (2^{1-24(h+1)} + \frac{t^2}{(h+1)^3m_j} + \frac{2}{h+1})|V(G)| + \frac{28(h+1)^42^{7(h+1)^4}}{g_j}n$ such that $\chi(G-X) \leq 78m_j/k_j$.
\end{lemma}

\begin{proof}
Let $q_j=\lceil n/\nu_j\rceil$ and $w=\lfloor m_j/((h+1)q_j)\rfloor$.
For sufficiently large $t$, we have $q_j\leq 2n/\nu_j$, $\nu_j/g_j\geq1$, $k_j\geq4h$, and $m_j/((h+1)q_j)\geq2$. In particular,
$w\geq\frac{m_j}{2(h+1)q_j}\geq1$.
For every $C\in\bigcup_{i=1}^N\LL_i$, let $\FF_C$ be a partition of $C$ into $\lceil |C|/w\rceil\leq\lceil m_j/w\rceil$ sets of size at most $w$ such that at most one member has size smaller than $w$.

Let $\FF=\bigcup_{C\in\bigcup_{i=1}^N\LL_i}\FF_C$.
Since $|V(G)|\leq n=t^2a\leq(h+1)^3m_J/4\leq(h+1)^3m_j/4$, and all but at most $\sum_i|\LL_i|\leq n/\nu_j\leq q_j$ members of $\FF$ have size $w$, we have
\[
|\FF|\leq q_j+\frac{|V(G)|}{w}\leq q_j+\frac{(h+1)^4q_j}{2}.
\]
For each $F\in\FF$, choose $\phi(F)$ independently and uniformly from $[q_j]$.
For every $C \in \bigcup_{i=1}^N\LL_i$, let $i_C$ be the element of $[N]$ with $C \in \LL_{i_C}$, and let $L_C=L_{i_C}$ and $Y_C^+ = Y_C \cup L_C$.
For any $C \in \bigcup_{i=1}^N\LL_i$ and $\ell \in [q_j]$, let $Y_C^+(\ell) = \bigcup_{F \in \FF,\phi(F)=\ell}(Y_C^+ \cap F)$.

Let $\rho = 7(h+1)^4$.
Let $\FF_{1,1} = \{F \in \FF: |\phi^{-1}(\{\phi(F)\})| \geq \rho\}$.
Let $\FF_{1,2} = \bigcup_{C \in \bigcup_{i=1}^N\LL_i}\{F \in \FF_C: |Y^+_C(\phi(F))|>25m_j/q_j\}$.
Let $\FF_1 = \FF_{1,1} \cup \FF_{1,2}$.
That is, $\FF_{1,1}$ consists of the members $F$ of $\FF$ such that there are at least $\rho$ members of $\FF$ receiving the same $\phi$-value as $F$, and $\FF_{1,2}$ consists of the members $F$ of $\FF$ satisfying $|Y^+_C(\phi(F))|>25m_j/q_j$, where $C$ is the member of $\bigcup_{i=1}^N\LL_i$ containing $F$.
Let $X_1 = \bigcup_{F \in \FF_1}F$.

\medskip

\noindent{\bf Claim 1:} $\EE[|X_1|] \leq 2^{1-24(h+1)}|V(G)|$.

\noindent{\bf Proof of Claim 1:} 
Let $v \in V(G)$.
To prove this claim, it suffices to show $\PP(v \in \bigcup_{F \in \FF_1} F) \leq 2^{1-24(h+1)}$.

Let $F_v$ be the member of $\FF$ such that $v \in F_v$, and let $C_v$ be the member of $\bigcup_{i \in [N]}\LL_i$ such that $v \in C_v$.

Let $Z$ be the number of members $F$ of $\FF$ with $\phi(F)=\phi(F_v)$.
Note that $Z$ is a sum of $|\FF|$ independent Bernoulli random variables with $\EE[Z|\phi(F_v)]= 1+ (|\FF|-1)/q_j \leq (h+1)^4$.
By \cref{concentration}, $\PP(Z\geq7(h+1)^4\mid\phi(F_v))\leq2^{-7(h+1)^4}$, and the same bound holds unconditionally.

So $\PP(v \in \bigcup_{F \in \FF_{1,1}}F) \leq 2^{-7(h+1)^4}$.

For every $F$ of $\FF-\{F_v\}$ with $F \cap Y_{C_v}^+ \neq \emptyset$, if $\phi(F)=\phi(F_v)$, then let $Z_F = |F \cap Y_{C_v}^+|/w$, otherwise, let $Z_F=0$.
Hence $Z_F$ is a random variable with value in $[0,1]$.
Let $Z' = \sum_{F \in \FF-\{F_v\}, F \cap Y_{C_v}^+ \neq \emptyset}Z_F$.
Conditioned on $\phi(F_v)$, $Z'$ is a sum of independent random variables with values in $[0,1]$, and
\[
\EE[Z'\mid\phi(F_v)]\leq\frac{|Y_{C_v}^+|}{wq_j}\leq\frac{2m_j}{wq_j}\leq4(h+1).
\]
Hence $\PP(Z' \geq 24(h+1)\mid\phi(F_v)) \leq 2^{-24(h+1)}$ by \cref{concentration}, and the same bound holds unconditionally.
Note that when $Z'<24(h+1)$, we know $|Y_{C_v}^+(\phi(F_v))| = |F_v| + w|Z'| \leq w+24w(h+1) \leq 25w(h+1) \leq 25m_j/q_j$, so $F_v \not \in \FF_{1,2}$.

Hence $\PP(v \in \bigcup_{F \in \FF_{1,2}}F) \leq 2^{-24(h+1)}$.
Therefore, $\PP(v \in \bigcup_{F \in \FF_1}F) \leq 2^{-7(h+1)^4}+2^{-24(h+1)} \leq 2^{1-24(h+1)}$.
$\Box$

\medskip

For every $i \in [q_j]$, we say that $i$ is {\it vivid} if $\bigcup_{F \in \FF, \phi(F)=i}F-X_1 \neq \emptyset$.
For any vivid $i \in [q_j]$ and $F \in \FF$ with $\phi(F)=i$, define $\equiv_{i,F}$ to be the binary relation on $F$ such that for any $x,y \in F$, $x \equiv_{i,F} y$ if and only if for every $C \in \bigcup_{i=1}^N\LL_i$ intersecting $\bigcup_{F \in \FF, \phi(F)=i}F$, either $\{x,y\} \subseteq Y_C$ or $\{x,y\} \cap Y_C=\emptyset$.
It is clear that $\equiv_{i,F}$ is an equivalence relation on $F$, and we let $\UU_{i,F}$ be the collection of the equivalence classes of $\equiv_{i,F}$.

Note that for every vivid $i \in [q_j]$, the definition of $\FF_{1,1}$ implies that there are at most $\rho$ members $F$ of $\FF$ with $\phi(F)=i$, so $\bigcup_{F \in \FF, \phi(F)=i}F$ intersects at most $\rho$ members of $\bigcup_{i=1}^N\LL_i$.
Hence for any vivid $i \in [q_j]$ and $F \in \FF$ with $\phi(F)=i$, we know that $\equiv_{i,F}$ has at most $2^\rho$ equivalence classes, so $|\UU_{i,F}| \leq 2^\rho$.

For every vivid $i \in [q_j]$, let $\UU_i = \bigcup_{F \in \FF, \phi(F)=i}\UU_{i,F}$.
Since for every vivid $i$, there are at most $\rho$ members of $\FF$ with $\phi(F)=i$, we know $|\UU_i| \leq \rho 2^\rho$.

For every non-vivid $i \in [q_j]$, let $\UU_i=\emptyset$.
Note that each member $U$ of $\bigcup_{i \in [q_j]}\UU_i$ is a subset of some member $F_U$ of $\FF$ and some member $C_U$ of $\bigcup_{i=1}^N\LL_i$.

Let $\Gamma$ be the graph with $V(\Gamma) = \bigcup_{i \in [q_j]}\UU_i$ such that for any distinct $U,U' \in V(\Gamma) = \bigcup_{i \in [q_j]}\UU_i$, $UU' \in E(\Gamma)$ if and only if 
    \begin{itemize}
        \item $\phi(F_U)=\phi(F_{U'})$, and 
        \item either $L_{C_U}=L_{C_{U'}}$ or there are at least $2^{-13}(h+1)^{-5}|U||U'|$ edges of $G$ between $U$ and $U'$.
    \end{itemize}

\medskip

\noindent{\bf Claim 2:} For any $U,U' \in V(\Gamma)$ with $\phi(F_U)=\phi(F_{U'})$, either $U' \subseteq Y_{C_U}^+$, or $U'$ is disjoint from both $Y_{C_U}^+$ and $L_{C_U}$. 

\noindent{\bf Proof of Claim 2:}
If $U' \cap L_{C_U} \neq \emptyset$, then $U' \subseteq L_{C_U} \subseteq Y_{C_U}^+$.
So we may assume $U' \cap L_{C_U}=\emptyset$.
Hence $U' \cap Y_{C_U}^+ = U' \cap Y_{C_U}$.
Note that $U'$ is an equivalence class of $\equiv_{\phi(F_{U'}),F_{U'}}$, so any two vertices in $U'$ are either both contained in $Y_{C_U}$ or both not contained in $Y_{C_U}$.
So either $U' \subseteq Y_{C_U}$ or $U' \cap Y_{C_U}=\emptyset$.
The former implies that $U' \subseteq Y_{C_U}^+$, and the latter implies $U' \cap Y_{C_U}^+=\emptyset$.
$\Box$

\medskip

For every $U \in V(\Gamma)$, let $\out(U) = \bigcup_{U' \in N_\Gamma(U)}U'-Y_{C_U}^+$; note that Claim 2 implies that for every $U' \in N_\Gamma(U)$, either $U' \subseteq \out(U)$ or $U' \cap \out(U)=\emptyset$.
Let $X_2 = \bigcup_{U \in V(\Gamma), |\out(U)| > m_j/q_j}U$.

\medskip

\noindent{\bf Claim 3:} $\EE[|X_2|] \leq \frac{t^2|V(G)|}{(h+1)^3m_j}$.

\noindent{\bf Proof of Claim 3:} 
For every $v \in V(G)$, let $C_v$ be the member of $\bigcup_{i=1}^N\LL_i$ containing $v$, and let $F_v$ be the member of $\FF$ containing $v$.
Let $S$ be the set consisting of the ordered pairs $(x,y)$ of vertices of $G$ such that $xy \in E(G)$, $y \not \in Y_{C_x}^+$ and $\phi(F_x)=\phi(F_y)$.
Note that for every $x \in V(G)$, there are at most $2^{-13}(h+1)^{-8}t^2$ vertices $y \in V(G)$ such that $xy \in E(G)$ and $y \not \in Y_{C_x}^+$ by the assumption of this lemma; moreover, if $y \not \in Y_{C_x}^+$, then $F_x \neq F_y$, so $\PP(\phi(F_x)=\phi(F_y))=1/q_j$.
Hence $\EE[|S|] \leq |V(G)| \cdot 2^{-13}(h+1)^{-8}t^2/q_j$.

For every $U \in V(\Gamma)$ with $|\out(U)| > m_j/q_j$, and for every $U' \in V(\Gamma)$ with $U' \subseteq \out(U)$, we know $UU' \in E(\Gamma)$ and $L_{C_U} \neq L_{C_{U'}}$, so there are at least $2^{-13}(h+1)^{-5}|U||U'|$ edges of $G$ between $U$ and $U'$, and every such edge $xy$ gives a pair $(x,y)$ in $S$.
So for every $U \in V(\Gamma)$ with $|\out(U)| > m_j/q_j$, there are at least $2^{-13}(h+1)^{-5}|U||\out(U)| > 2^{-13}(h+1)^{-5}|U|m_j/q_j$ pairs in $S$ with first entry in $U$.
Hence $|S| \geq \sum_{U \in V(\Gamma),|\out(U)|>m_j/q_j}2^{-13}(h+1)^{-5}|U|m_j/q_j = 2^{-13}(h+1)^{-5}|X_2|m_j/q_j$.
Therefore, $\EE[|X_2|] \leq 2^{13}(h+1)^5\frac{q_j}{m_j}\EE[|S|] \leq |V(G)|(h+1)^{-3}t^2/m_j$.
$\Box$

\medskip

Let $X_3=\bigcup\{U \in \bigcup_{i\in[q_j]}\UU_i: |U| \leq \lceil \frac{\nu_j}{g_j} \rceil\}$. 
Then
$$|X_3| \leq \left\lceil\frac{\nu_j}{g_j}\right\rceil q_j\rho2^\rho \leq\frac{28(h+1)^4 2^{7(h+1)^4}}{g_j}\,n,$$
where we used $\nu_j/g_j\geq1$ and $q_j\leq2n/\nu_j$.

Note that for every $U \in V(\Gamma)$, either $U \subseteq X_1 \cup X_2 \cup X_3$, or $U$ is disjoint from $X_1 \cup X_2 \cup X_3$.

\medskip

\noindent{\bf Claim 4:} For every $i \in [q_j]$, there exists $Z_i \subseteq V(G)$ with $|Z_i| \leq \frac{2}{h+1}\sum_{F \in \phi^{-1}(\{i\})}|F|$ such that $\chi(G[\bigcup_{U \in \UU_i}U]-(X_1 \cup X_2 \cup X_3 \cup Z_i)) \leq \lfloor \frac{26m_j}{q_j\lfloor k_j/2 \rfloor} \rfloor$.

\noindent{\bf Proof of Claim 4:} 
Let $H = G[\bigcup_{U \in \UU_i}U]-(X_1 \cup X_2 \cup X_3)$.
We may assume $V(H) \neq \emptyset$, for otherwise we are done.
We first verify that $H$ satisfies the conditions in \cref{sparse_cut_coloring}.

Note that $k_j \geq 4h$.
Let $s=\lfloor k_j/2 \rfloor$.
Let $\theta=(h+1)^{-1}$.
Let $\mu = \lceil \frac{\nu_j}{g_j} \rceil$.
For sufficiently large $t$, we have $\theta \mu \geq \max\{s,4e^{k_j/32}\tau_j\}$.

Let $\Gamma' = \Gamma[\UU_i]-\{U \in V(\Gamma): U \subseteq X_1 \cup X_2 \cup X_3\}$.
Let $\CC= \{U \in \UU_i: U \cap (X_1 \cup X_2 \cup X_3)=\emptyset\}$.
Then $V(\Gamma')=\CC$, and $\CC$ is a partition of $V(H)$ into non-empty sets.

For every $U \in \CC$, since $U \cap X_3 = \emptyset$, we know $|U| > \mu$.
Since every member of $\CC$ is a subset of a member of $\bigcup_{\alpha=1}^N\LL_\alpha$, the assumption of this lemma implies that every subset of a member of $\CC$ with size at least $\tau_j$ contains $k_j$ pairwise non-adjacent vertices. 

Note that any two non-adjacent vertices $U,U' \in V(\Gamma') \subseteq V(\Gamma)$ satisfy $L_{C_U} \neq L_{C_{U'}}$ and there are at most $2^{-13}(h+1)^{-5}|U||U'|=2^{-13}(h+1)^{-3}\theta^2|U||U'|$ edges between $U$ and $U'$; the former implies that every stable set in $\Gamma'$ has size at most $N \leq h$.

For any $U \in V(\Gamma')$ and $U' \in N_{\Gamma'}(U)$, Claim 2 implies that either $U' \subseteq Y_{C_U}^+$, or $U' \subseteq \out(U)$.
For every $U \in V(\Gamma')$, since $U \cap X_1 = \emptyset$, we know $F_U \not \in \FF_{1,2}$, so $|U|+\sum_{U' \in N_{\Gamma'}(U), U' \subseteq Y_{C_U}^+}|U'| \leq |Y_{C_U}^+(i)| \leq 25m_j/q_j$; since $U \cap X_2=\emptyset$, we know $|\out(U)| \leq m_j/q_j$, so $\sum_{U' \in N_{\Gamma'}(U), U' \subseteq \out(U)}|U'| \leq |\out(U)| \leq m_j/q_j$.
So for every $U \in V(\Gamma')$, $|U|+\sum_{U' \in N_{\Gamma'}(U)}|U'| \leq 26m_j/q_j$.

Then by \cref{sparse_cut_coloring}, there exists $Z_i \subseteq V(H)$ such that $\chi(H-Z_i) \leq \lfloor 26m_j/(q_js) \rfloor$ and $|Z_i \cap U| \leq 2\theta|U|$ for every $U \in V(\Gamma')$.
Note that $|Z_i| = \sum_{U \in V(\Gamma')}|Z_i \cap U| \leq 2\theta |V(H)| \leq 2\theta \sum_{F \in \phi^{-1}(\{i\})}|F|$.
$\Box$

\medskip

Let $X = X_1 \cup X_2 \cup X_3 \cup \bigcup_{i \in [q_j]}Z_i$.
By Claims 1, 3 and 4 and averaging, there is a choice of $\phi$ for which
$$|X|\leq\left(2^{1-24(h+1)}+\frac{t^2}{(h+1)^3m_j}+\frac{2}{h+1}\right)|V(G)|+\frac{28(h+1)^4 2^{7(h+1)^4}}{g_j}\,n.$$

By Claim 4, $\chi(G-X) \leq q_j \cdot \lfloor \frac{26m_j}{q_j\lfloor k_j/2 \rfloor} \rfloor \leq \frac{78m_j}{k_j}$.
\end{proof}

Now we are ready to prove \cref{color_very_small_graphs_outline}.
We restate it for the convenience of the readers.

\begin{lemma} \label{color_very_small_graphs}
There exist absolute constants $C \geq 1$ and $t_0 \geq 3$ such that for every integer $t \geq t_0$, if $G$ is a graph on at most $t^2\log^{1/200}t$ vertices not containing a subdivision of $K_t$, then $\chi(G) \leq Ct^2/\log t$.
\end{lemma}

\begin{proof}
Let $t_1$ be the constant $t_0$ mentioned in \cref{refined_partition}.
Let $t_2$ be the constant $t_0$ mentioned in \cref{color_one_part}.
Choose $t_0\geq t_1+t_2$ sufficiently large that the inequalities below hold.
Let $C_1 > 0$ be the constant $C$ mentioned in \cref{peel}.
Let $C_2 = e^{e^{100}}$.
Define $C =2C_1C_2+2^{27}+17C_1$.

Let $t \geq t_0$ be a positive integer, and let $G$ be a graph on at most $t^2\log^{1/200}t$ vertices not containing a subdivision of $K_t$.

If $|V(G)| \leq C_2t^2$, then \cref{peel} (choosing $d=C_2t^2$) implies that $\chi(G) \leq C_1\bigl(\frac{C_2t^2}{\log t}+\frac{t^2}{\log t}\bigr) \leq 2C_1C_2 \frac{t^2}{\log t}$.
So we may assume $|V(G)|>C_2t^2$.

Let $a=\max\{1,\frac{|V(G)|}{t^2}\}$, $\beta =\frac{1}{320(a+1)(1+\log a)^4}$, $b= \lfloor \beta t^2 \rfloor$, $h=\left\lceil\frac{2(a+1)}{\beta}\right\rceil$, and $J=\lceil \log_2(16(1+\log a)^2) \rceil$.
For every integer $j \geq 0$, let $k_j = \lfloor 2^{-12-j/2} \log t \rfloor$, $g_j = 2^{4(j+7)k_j}$ and $m_j=16t^22^{-j}$.
Let $\nu_0=t^{1.9}$ and for every integer $j \geq 0$, let $\nu_{j+1} = \nu_j/g_j^3$ and $\tau_j = g_j\nu_{j+1}$.
By \cref{refined_partition}, $V(G)$ is the disjoint union of sets $U_{-1},X_0,U_0,U_1,...,U_J$ such that the following hold.
    \begin{itemize}
        \item[(i)] $G[U_{-1}]$ has maximum average degree at most $t^2/(1+\log a)^2$, and $|X_0| \leq t^2$.
        \item[(ii)] There exist pairwise disjoint subsets $L_1,L_2,...,L_N$ of $V(G)$ with $N \leq h$ and $U_0\cup\dots\cup U_J\subseteq L_1\cup\dots\cup L_N$ such that for every $i \in [N]$, $|L_i| \leq \lfloor \frac{t^2}{4(1+\log a)^2} \rfloor$ and $G[L_i]$ is $b$-linked.
        \item[(iii)] For every $0 \leq j \leq J$, there exists a partition $\UU_j$ of $U_j$ with $|\UU_j| \leq |V(G)|/\nu_j$ such that for every $C \in \UU_j$, there exist $L_C \in \{L_1,\dots,L_N\}$ and $Y_C \subseteq V(G)-L_C$ such that $C \subseteq L_C$, $|Y_C|\leq m_j$, and every vertex in $C$ is adjacent in $G$ to at most $2^{-13}(h+1)^{-8}t^2$ vertices in $V(G)-(L_C \cup Y_C)$. 
        \item[(iv)] For every $0 \leq j \leq J$, if a set $S \subseteq V(G)$ is contained in some member of $\UU_j$ with $|S| \geq \tau_j$, we have $\alpha(G[S])\geq k_j$.
    \end{itemize}
For every $j$ with $0 \leq j \leq J$ and $U_j\neq\emptyset$, and for every $i \in [N]$, let $\LL_{i,j} = \{C \in \UU_j: C \subseteq L_i\}$, so $\LL_{i,j}$ is a partition of $L_i \cap U_j$ and $\sum_{i \in [N]}|\LL_{i,j}| = |\UU_j| \leq |V(G)|/\nu_j$ by (iii); by (ii) and the definition of $J$,
$$|L_i\cap U_j|\leq \frac{t^2}{4(1+\log a)^2}<\frac{m_J}{2}\leq m_j.$$
For every $j$ with $0 \leq j \leq J$ and $U_j\neq\emptyset$, applying \cref{color_one_part} to $G[U_j]$ (taking $n=|V(G)|$, $L_i$ as $L_i\cap U_j$ and $Y_C$ as $Y_C\cap U_j$) gives a set $B_j\subseteq U_j$ such that $\chi(G[U_j]-B_j)\leq 78m_j/k_j$ and
\[
|B_j|\leq\left(2^{1-24(h+1)}+\frac{t^2}{(h+1)^3m_j}+\frac{2}{h+1}\right)|U_j|+\frac{28(h+1)^4 2^{7(h+1)^4}}{g_j}|V(G)|.
\]
For an empty $U_j$, let $B_j=\emptyset$.

Let $B=\bigcup_{j=0}^J B_j$.

\medskip

\noindent{\bf Claim 1:} $|B| \leq 4t^2$.

\noindent{\bf Proof of Claim 1:}
Since $|V(G)|>C_2t^2$, we know $|V(G)|=at^2$.
Moreover $2^J\leq32(1+\log a)^2$, and the sets $U_j$ are disjoint, so
$$|B| = \sum_{j=0}^J|B_j| \leq \biggl(a2^{1-24(h+1)}+\frac{2a(1+\log a)^2}{(h+1)^3}+\frac{2a}{h+1} +\frac{28a(h+1)^4 2^{7(h+1)^4}(J+1)}{\min_{0\leq j\leq J}g_j}\biggr)t^2.$$ 
Since $h+1\geq640(a+1)^2(1+\log a)^4$, each of the first three terms is at most $1$.
For the last term, since $k_j\geq2^{-13-j/2}\log t$, we have $\log_2 g_j\geq\log t/(2048(1+\log a))$.
For sufficiently large $t$, the bounds $h+1\leq\log^{1/30}t$ and $J+1=O(1+\log(1+\log a))$ imply that the last term is at most $1$.
$\Box$

\medskip

Hence $|X_0 \cup B| \leq 5t^2$, so by \cref{peel}, $\chi(G[B \cup X_0]) \leq 2C_1C_2 \frac{t^2}{\log t}$.
Moreover,
    \begin{align*}
        \chi(G-(B \cup U_{-1} \cup X_0)) \leq & \sum_{j=0}^J \chi(G[U_j]-B_j) \\
        \leq & \sum_{j=0}^J 78\frac{m_j}{k_j} \leq \sum_{j=0}^J 78\frac{16t^2 \cdot 2^{-j}}{2^{-13-j/2}\log t} \leq 2^{24}\frac{t^2}{\log t} \sum_{j=0}^J 2^{-j/2} \leq 2^{27} \frac{t^2}{\log t}.
    \end{align*}

Since $G[U_{-1}]$ has maximum average degree at most $t^2/(1+\log a)^2$, by \cref{peel}, $\chi(G[U_{-1}]) \leq C_1\bigl(\frac{t^2}{(1+\log a)^2\log t}(1+\lplus(\frac{at^2(1+\log a)^2}{t^2}))^2+\frac{t^2}{\log t}\bigr) \leq 17C_1\frac{t^2}{\log t}$.
Therefore, $\chi(G) \leq (2C_1C_2+2^{27}+17C_1)\frac{t^2}{\log t} \leq C\frac{t^2}{\log t}$.
\end{proof}

\section*{Declarations}

\paragraph{Use of generative AI.} ChatGPT Codex 6 Astra and 6.2 Astra were used to assist during the development of the proof and proofread this draft after it was completed. The authors supplied a high-level proof strategy and guided its development. The authors checked every step of every proof and wrote this draft themselves. The authors assume responsibility for all content.

\end{document}